\documentclass[11pt]{article}

\usepackage{fullpage}
\usepackage{amsmath}
\usepackage{amssymb}
\usepackage{amsthm}
\usepackage{graphicx}
\usepackage{placeins}
\usepackage{extpfeil}
\usepackage{enumerate}
\usepackage{caption}
\usepackage{subcaption}
\usepackage{hyperref}
\usepackage{xcolor}
\usepackage{pbox}
\usepackage[numbers,sort&compress]{natbib}

\usepackage{multirow}%

\newtheorem{thm}{Theorem}[section]
\newtheorem{prop}{Proposition}[section]

\newtheorem{rmk}{Remark}[section]
\newtheorem{lem}{Lemma}[section]

\newtheorem{cor}{Corollary}[section]

\numberwithin{equation}{section}

\newcommand{\be}{\begin{equation}} 
\newcommand{\ee}{\end{equation}}
\newcommand{\bee}{\begin{equation*}}
\newcommand{\eee}{\end{equation*}}

\newcommand{\dive}{{\rm div \hspace{0.05cm} }}
\newcommand{\Real}{{\rm Re \hspace{0.05cm} }}
\newcommand{\Imagine}{{\rm Im \hspace{0.05cm} }}

\newcommand{\dist}{{\rm dist \hspace{0.05cm}}}

\newcommand{\tr}{\rm tr \hspace{0.05cm}}

\newcommand*{\avint}{\mathop{\ooalign{$\int$\cr$-$}}}

\newcommand{\R}{\mathbb{R}}
\newcommand{\bS}{\mathbb{S}}
\newcommand{\C}{\mathbb{C}}
\newcommand{\Z}{\mathbb{Z}}
\newcommand{\N}{\mathbb{N}}

\newcommand{\supp}{\mathrm{supp}\hspace{0.05cm}}

\newcommand{\bmx}{\begin{bmatrix}}
\newcommand{\emx}{\end{bmatrix}}

\begin{document}

\title{Asymptotic expansions of Type II homogeneous solutions to the $3$D stationary Navier-Stokes equations near singular rays}%
\author{Xukai Yan\footnote{Department of Mathematics, Oklahoma State University, 401 Mathematical Sciences Building, Stillwater, OK 74078, USA. Email: xuyan@okstate.edu. Partially supported by NSF Career Award DMS-2441137 and Simons Foundation Travel Support for Mathematicians 962527.}}
\date{}
\maketitle

\abstract{We study local $(-1)$-homogeneous solutions $(u, p)$ of the three-dimensional incompressible stationary Navier-Stokes equations near a singular ray, without assuming axisymmetry. 
We consider such solutions in a cone centered at  the positive $x_3$-axis,  
satisfying $u=O(|x'|^{-\mu})$ for some $0<\mu<1$ as $x'\to 0$ for each fixed $x_3>0$, where $x'=(x_1, x_2)$. We first prove that $u$ 
grows at most logarithmically near the north pole $N$ on the unit sphere $\mathbb{S}$, satisfying $\limsup_{x\in\bS^2, x\to N}|u|/|\ln \text{dist}(x, N)|<\infty$. We then  establish the full asymptotic expansion of $(u, p)$ near the singular ray. 
 If in addition $p=o(|x'|^{-1})$, then the leading singular terms of $(u, p)$ agree with those of an axisymmetric solution. 
 Finally, by proving the convergence of the corresponding expansions under suitable conditions on the free parameters, we construct finite-dimensional families of local Type II $(-1)$-homogeneous solutions near a singular ray, including nonaxisymmetric ones. We also establish derivative estimates for the constructed solutions and identify the singular force generated by these solutions across the singular ray in the sense of distributions.
 }

\section{Introduction}\label{sec_1}

Consider the incompressible stationary Navier-Stokes equations in $\mathbb{R}^3$, 
\begin{equation}\label{NS}
	\left\{
	\begin{aligned}
    	& -\Delta u + ( u \cdot \nabla ) u + \nabla p = 0, \\ %
		& \dive u=0,
   \end{aligned}
   \right.
\end{equation}
where $u: \mathbb{R}^3\to\mathbb{R}^3$ is the velocity vector and $p:\mathbb{R}^3\to\mathbb{R}$ is the pressure. These equations are invariant under the scaling $u(x)\to \lambda u(\lambda x)$ and $p(x)\to \lambda^2 p(\lambda x)$ for any $\lambda>0$. We study the corresponding scaling invariant solutions, for which $u$ is $(-1)$-homogeneous and $p$ is $(-2)$-homogeneous, and we call them $(-1)$-homogeneous solutions according to the homogeneity of $u$. 

Let $x=(x_1,x_2,x_3)$, $x'=(x_1, x_2)$,  and $(r, \phi, x_3)$ denote the standard cylindrical coordinates, where $r=|x'|$, $\phi$ is the azimuthal angle about the $x_3$-axis.  A vector field $u$ can be written as $u = u^r e_r +  u^\phi e_{\phi}+u^3e_3$, where $e_r,  e_{\phi}, e_3$ are the corresponding unit vectors. We say that $u$ is \emph{axisymmetric} if $u^r$,  $u^{\phi}$ and $u^3$ are independent of $\phi$, and \emph{no-swirl} if $u^{\phi}\equiv 0$. 

In 1944, %
Landau \cite{Landau1944} discovered a three-parameter family of explicit $(-1)$-homogeneous solutions of (\ref{NS}) in $C^\infty(\mathbb{R}^3\setminus\{0\})$ (see also  \cite{Slezkin1934} and \cite{Squire1951}).
These solutions, now called \emph{Landau solutions}, are axisymmetric with no swirl and have exactly one point singularity at the origin.  
Tian and Xin  \cite{TianXin1998} proved  that every $(-1)$-homogeneous, axisymmetric nonzero solution of (\ref{NS}) in $C^\infty(\mathbb{R}^3\setminus\{0\})$ is a Landau solution.  
\v{S}ver\'{a}k  \cite{Sverak2011} proved  that every nonzero $(-1)$-homogeneous  solution of (\ref{NS}) in $C^\infty(\mathbb{R}^3\setminus\{0\})$ is a Landau solution without the axisymmetry assumption. 
  For other works on homogeneous solutions of (\ref{NS}), %
  see, e.g. \cite{CKPW2022, Goldshtik1960, Gusarov2020, JLL2021, KT2021, LZZ2023, PP1985a, PP1985b, PP1985c, Serrin1972, Slezkin1934, Squire1951, Wang1991, Yatseyev1950, ZZ2021}.

A $(-1)$-homogeneous solution  of (\ref{NS}) is determined by its trace on $\bS^2$, and (\ref{NS}) reduces to a system on $\bS^2$. %
As all such nontrivial solutions 
  in $C^2(\mathbb{S}^2)$ have been classified as Landau solutions, a  next natural problem is to study $(-1)$-homogeneous solutions of (\ref{NS}) whose traces have finitely many isolated singularities on $\bS^2$. By homogeneity, a  singular point $P\in \bS^2$ corresponds to a singular ray in $\R^3$ emanating from the origin and passing through $P$.
In a series of works, %
the author and collaborators studied global $(-1)$-homogeneous  solutions of (\ref{NS}) in $C^2(\mathbb{S}^2\setminus\{S, N\})$, where $S$ and $N$ are the south and north poles. 
These works classified all the  axisymmetric no-swirl solutions \cite{LLY2018a, LLY2018b} and established the existence and nonexistence results for  axisymmetric solutions with nonzero swirl in $C^2(\mathbb{S}^2\setminus\{S, N\})$ \cite{LLY2018a, LLY2019a}. We also studied vanishing viscosity limits \cite{LLY2019b} of the global axisymmetric no-swirl solutions,  and asymptotic stability \cite{LY2021} of the global Type II axisymmetric no-swirl solutions. %

In \cite{LLY2018a}-\cite{LLY2019a}, we obtained the asymptotic behavior of $(-1)$-homogeneous axisymmetric solutions of (\ref{NS}) near $S$ and/or $N$ on $\bS^2\setminus\{S, N\}$. In particular, the slowest possible growth rate of a $(-1)$-homogeneous axisymmetric solution near a nonremovable singularity $P$ on $\bS^2$ is of order $\ln \operatorname{dist} (x, P)$. %
In \cite{LLY2024}, we proved a sharp removable singularity result without assuming symmetry: if $(u, p)$ is a local $C^2$ $(-1)$-homogeneous solution of (\ref{NS}) in a punctured neighborhood of $P$ on $\bS^2$ and satisfies 
\[
\lim_{x\in \mathbb{S}^2, x\to P}\frac{|u(x)|}{|\ln \operatorname{dist} (x, P)|}=0,
\]
 then $(u, p)$ extends smoothly across $P$. Sharpness follows from examples in \cite{LLY2018b, LLY2024}. For any $\alpha>0$, there exist $(-1)$-homogeneous solutions in $C^{\infty}(\mathbb{S}^2\setminus\{S, N\})$ with nonremovable singularities at $S$ and $N$ such that  $\lim_{x\in \mathbb{S}^2, x\to P}|u(x)|/|\ln \operatorname{dist} (x, P)|=\alpha$, where $P=S$ or $N$.

By \cite{LLY2018a, LLY2024}, $(-1)$-homogeneous axisymmetric solutions of (\ref{NS}) fall into three mutually exclusive classes 
according to their asymptotic behavior near $S$ and $N$ on $\bS^2$: 
    \begin{enumerate}
	\item[]Type I. $\sup_{|x|=1}|u(x)|<\infty$;
	\item[]Type II.  $0<\limsup_{|x|=1,x'\to 0}|u(x)|/| \ln |x'||<\infty$;
	\item[]Type III.  $\limsup_{|x|=1,x'\to 0}|x'||u(x)|>0$.
\end{enumerate}
By \cite{LLY2024}, every $(-1)$-homogeneous  solution of (\ref{NS}) in $C^{2}(\mathbb{S}^2\setminus\{S, N\})$ with Type I behavior extends smoothly across $S$ and $N$ on $\bS^2$. By \cite{Sverak2011}, such nonzero solutions are Landau solutions.

Type II solutions exhibit logarithmic growth near the singular axis and therefore lie at the threshold of the removable singularity criterion in \cite{LLY2024}. %
The global Type II $(-1)$-homogeneous axisymmetric solutions in $C^{\infty}(\mathbb{S}^2\setminus\{S, N\})$ were classified in \cite{LLY2018b} as a two-parameter family.
 As pointed out in \cite{LLY2024}, these solutions must have no swirl and be singular at both $S$ and $N$. %
In \cite{Yan2026}, the author classified all local $(-1)$-homogeneous axisymmetric solutions of (\ref{NS}) near the positive $x_3$-axis satisfying $u=o(|x'|^{-1})$ as $x'\to 0$ for each fixed $x_3>0$. These solutions have at most Type II singular behavior and form a four-parameter family. Each solution admits a convergent series representation whose coefficients are determined recursively. In particular, this family includes local Type II solutions with nonzero swirl.

In this paper, we consider local Type II $(-1)$-homogeneous solutions of (\ref{NS}) near a singular ray without assuming axisymmetry. The classification of such solutions that are axisymmetric in \cite{Yan2026} raises several questions about nonaxisymmetric solutions. What is the asymptotic expansion of such a solution near the ray? Under what conditions do its leading singular terms  agree with those of an axisymmetric solution?
Do there exist local nonaxisymmetric Type II $(-1)$-homogeneous solutions of (\ref{NS}) near a singular ray?

By rotational invariance, we may take the singular ray to be the positive $x_3$-axis.  %
We consider $(-1)$-homogeneous solutions $(u, p)$ of (\ref{NS}) near this ray %
satisfying $u=O(|x'|^{-\mu})$ for some $0<\mu<1$ as $x'\to 0$ for each fixed $x_3>0$. We show that $u$ grows at most logarithmically and establish the full asymptotic expansion of $(u, p)$ near the singular ray.
 If in addition $p=o(|x'|^{-1})$, then the leading singular terms of $(u, p)$ agree with those of an axisymmetric solution in the family of solutions classified in \cite{Yan2026}. %
  Finally, we construct finite-dimensional families of local nonaxisymmetric Type II $(-1)$-homogeneous solutions near a singular ray by proving the convergence of the corresponding expansions under  suitable conditions on the free parameters.%

   Recall that $x'=(x_1, x_2)$ and $r=|x'|$, and let $\Delta'=\partial_1^2+\partial_2^2$. For $x_3>0$, introduce the scale-invariant variables
\[
   \rho:=\frac{r}{x_3}, \quad t=\ln\rho.
   \]
   We retain the cylindrical orthonormal frame and write $e_{\rho}:=e_{r}$. Accordingly,
$u=u^{\rho}e_{\rho}+u^{\phi}e_{\phi}+u^3e_3$ and $u'=u^1e_1+u^2e_2=u^{\rho}e_{\rho}+u^{\phi}e_{\phi}$. %
For  $R>0$, define the cone $\Omega_R$ and its punctured cross-section $\Gamma_R$ by 
\be\label{eq_Cone}
\begin{split}
& \Omega_{R}:=\{x\in \R^3\mid |x'|<R x_3, x_3>0\}=\{x\in \R^3\mid 0\le \rho< R, x_3>0\},\\
& \Gamma_R:=\{x\in \R^3\mid 0<|x'|<R, x_3=1\}.
\end{split}
\ee

Let $(u,p)$ be a $(-1)$-homogeneous solution of (\ref{NS}) in $\Omega_R\setminus\{x'=0\}$ satisfying $u=O(\rho^{-\mu})$ as $\rho\to 0$ on $\Gamma_R$ for some $0<\mu<1$. We show that for every integer $N\ge -1$,
\begin{equation*}%
 u= \sum_{n=-1}^{N}u_n+o(\rho^{N}), \quad p= \sum_{n=-1}^{N}p_n+o(\rho^{N}), \quad \textrm{ on }\Gamma_R, \quad \textrm{ as }\rho\to 0,
  \end{equation*}
where $\{(u_n, p_n)\}_{n=-1}^{\infty}$ satisfies the following structure and recursive relations:

\medskip

\noindent\textbf{(P1)} \emph{Structure of expansion terms: For each $n\ge -1$, $u_n$ is $(-1)$-homogeneous and $\dive u_n=0$, and $p_n$ is $(-2)$-homogeneous.   Moreover, the cylindrical components of $u_n$ and $p_n$ have the following form in $\Omega_{R}\setminus\{x'=0\}$, %
 \begin{equation}\label{eq1_2}
 \begin{split}
 & u^{j}_n=x_3^{-1}\rho^{n+1}\sum_{m=-n-2}^{n+2}a^{j}_{mn}(t)e^{im\phi} \textrm{ for }j=\rho, \phi,  \\ 
      &  u^{3}_n=x_3^{-1}\rho^{n}\sum_{m=-n}^{n}a^3_{mn}(t)e^{im\phi}, \  
       p_n=x_3^{-2}\rho^{n}\sum_{m=-n-2}^{n+2}c_{mn}(t)e^{im\phi}. 
       \end{split}
  \end{equation}
  In particular, $u^3_{-1}=0$. 
  The coefficients $a^j_{mn}(t)$, $j=\rho, \phi, 3$, and $c_{mn}(t)$ are polynomials in $t$ with complex constant coefficients satisfying %
  \begin{equation}\label{eq1_5}
\begin{split}
& a^j_{(-m)n}=\overline{a^j_{mn}}\ (j=\rho, \phi, 3), \quad c_{(-m)n}=\overline{c_{mn}}, \quad 
   a_{(n+1)n}^{\rho}=a_{(n+1)n}^{\phi}=c_{(n+1)n}=0. 
  \end{split}
\end{equation}
}

\medskip

\noindent \textbf{(P2)} \emph{Recursive relation: For $n\ge -1$, %
   \begin{equation}\label{eq1_3}
    \left\{
      \begin{split}
        & -\Delta' p_{n+2}=\partial_3^2p_n+\sum_{\substack{n_1+n_2=n\\ n_1, n_2\ge -1}}\dive (u_{n_1}\cdot \nabla u_{n_2})=:f_n^p,\\
         & \Delta' u'_{n+2}=-\partial_3^2u_n'+\sum_{\substack{n_1+n_2=n\\ n_1, n_2\ge -1}}u_{n_1}\cdot \nabla u_{n_2}'+\nabla' p_{n+2}=:f_n',\\
         & \Delta' u^3_{n+2}=-\partial^2_3u^3_n+\sum_{\substack{n_1+n_2=n\\ n_1, n_2\ge -1}}u_{n_1}\cdot \nabla u_{n_2}^3+\partial_3p_n=:f_n^3.
       \end{split}
    \right.
  \end{equation}
  }

For later use, we also write the Cartesian components of $u_n'$ in  the form %
 \[
   u_n^j=x_3^{-1}\rho^{n+1}\sum_{|m|\le n+3}a_{mn}^j(t)e^{im\phi}, \quad j=1, 2, \quad \textrm{ on } \{x_3=1\}, 
 \]
 where $a_{mn}^1(t), a_{mn}^2(t)$ are polynomials in $t$. 

\begin{thm}\label{thm1_1}%
   Let $R>0$, $0<\mu<1$, $(u, p)\in C^{2}(\Omega_R\setminus\{x'=0\})$ be a $(-1)$-homogeneous solution of (\ref{NS}) in $\Omega_R\setminus\{x'=0\}$ satisfying $u=O(|x'|^{-\mu})$ as $x'\to 0$ for each $x_3>0$. 
    Then $(u, p)\in C^{\infty}(\Omega_R\setminus\{x'=0\})$ and $u=O(1+|\ln\rho|)$ as $\rho\to 0$ on $\Gamma_R$. Moreover, there exists a unique sequence $\{(u_n, p_n)\}_{n=-1}^\infty$ satisfying the following properties. \\ 
   (i) The sequence $\{(u_n, p_n)\}_{n=-1}^{\infty}$ satisfies \textbf{\textup{(P1)}}-\textbf{\textup{(P2)}}.\\
   (ii) 
     For each $N\ge -1$, let $h_N, r_N$ be defined by 
   \begin{equation}\label{eqthm1_1}
      u=\sum_{n=-1}^{N}u_n+h_N, \quad p=\sum_{n=-1}^{N}p_n+r_N,\quad \textrm{ in }\Omega_R\setminus\{x'=0\}. 
       \end{equation}
      Then for any $k, l\in\N$,  $0<R'<R$, and $\epsilon>0$, there exists a constant $C>0$, depending only on $R', R, (u, p), \mu, k, l, \epsilon, N$, such that on $\Gamma_{R'}$,   
   \be\label{eqthm1_1_2}
   |\nabla^k_{x'}\partial_{x_3}^l h_N'|\le C\rho^{N+2-k-\epsilon}, \quad |\nabla^k_{x'}\partial_{x_3}^l r_N|\le C\rho^{N+1-k-\epsilon}, \quad |\nabla^k_{x'}\partial_{x_3}^l h_N^3|\le C\rho^{N+1-k-\epsilon}. 
   \ee
\end{thm}

  \begin{rmk}
    The leading terms $(u_{-1}, p_{-1})$ and $(u_0, p_0)$  are given explicitly in %
     (\ref{eqpropL_2})–(\ref{eqpropL_4}). On $\Gamma_R$, we have %
     \be\label{eqR_1}
       \begin{split}
 & p_{-1}=\rho^{-1}(c_{-1}e^{i\phi}+\bar{c}_{-1}e^{-i\phi}), \quad p_0=c_0t+d_0+\frac{1}{4}(c_{-1}^2e^{2i\phi}+\bar{c}_{-1}^2e^{-2i\phi}), \\
 &  u^3_0=a_{00}^3(t):=\alpha_0^3t+b_{00}^3,\quad  u_{-1}^j=a^j_{-1}(t)e^{i\phi}+\bar{a}^j_{-1}(t)e^{-i\phi}, \quad j=\rho, \phi. %
\end{split}
     \ee
    Here $c_{-1}\in \C, \alpha_0^3, b_{00}^3, c_0, d_0\in \R$ are constants, and $a^j_{-1}(t)$ are polynomials of $t=\ln\rho$. 
  \end{rmk}
	
	To compare the leading terms of nonaxisymmetric solutions with those of axisymmetric solutions, we  recall from \cite{Yan2026} the classification of local $(-1)$-homogeneous axisymmetric solutions of (\ref{NS}) with at most Type II singular behavior. 
	
	\begin{thm}[\cite{Yan2026}]\label{thm_ax}
  For every $\sigma=(c_0, d_0, b_{0}^{\rho}, b_{0}^{\phi})\in \R^4$, there exist $\delta_{\sigma}>0$ and 
  a unique $(-1)$-homogeneous axisymmetric solution $(u_{\sigma}, p_{\sigma})\in C^{\infty}(\Omega_{\delta_{\sigma}}\setminus\{x'=0\})$ of (\ref{NS})   such that %
   $|u_{\sigma}|=o(|x'|^{-1})$ as $x'\to 0$ for each fixed $x_3>0$ and
    \be\label{eq1_a_0}
     c_0=\lim_{\rho\to 0^+}\rho\partial_{\rho}p_{\sigma}, \ d_0=\lim_{\rho\to 0^+}(p_{\sigma}-c_0\ln\rho),\  b_{0}^{\rho}= \lim_{\rho\to 0^+}\frac{1}{\rho}(u^{\rho}_{\sigma}-\frac{1}{2}c_0\rho \ln\rho), \ b_{0}^{\phi}= \lim_{\rho\to 0^+}\frac{1}{\rho}u^{\phi}_{\sigma}, %
   \ee
    on $\{x_3=1\}$. Moreover, $
    u_{\sigma}=\sum_{n=0}^{\infty}u_{2n}$ and $p_{\sigma}=\sum_{n=0}^{\infty}p_{2n}$, 
  where 
   \begin{equation*}%
	  u^{\rho}_{2n}=x_3^{-1}\rho^{2n+1}a^{\rho}_{2n}(t), \ u^{\phi}_{2n}=x_3^{-1}\rho^{2n+1}a^{\phi}_{2n}(t), \ u^{3}_{2n}=x_3^{-1}\rho^{2n}a^3_{2n}(t), \ p_{2n}=x_3^{-2}\rho^{2n}c_{2n}(t),
  \end{equation*}
  and $a_{2n}^\rho,a_{2n}^{\phi}, a_{2n}^3,c_{2n}$ are polynomials in $t=\ln\rho$. The series are uniformly convergent in $C^2(V)$ for every compact set $V\subset\subset\Omega_{\delta_{\sigma}}\setminus\{x'=0\}$. 
    
   Conversely, let $\tilde{\delta}>0$ and $(u, p)$
    be a $C^2$ $(-1)$-homogeneous axisymmetric solution of  (\ref{NS}) in $\Omega_{\tilde{\delta}}\setminus\{x'=0\}$ satisfying $|u|=o(|x'|^{-1})$ as $x'\to 0$ for each fixed $x_3>0$. Then the limits in (\ref{eq1_a_0}) exist and determine a unique $\sigma=(c_0, d_0, b_{0}^{\rho}, b_{0}^{\phi})\in\R^4$, and  there exists $0<\delta_1\le \tilde{\delta}$ such that  $(u, p)=(u_{\sigma}, p_{\sigma})$ in $\Omega_{\delta_1}\setminus\{x'=0\}$. %
      \end{thm}

      In Theorem \ref{thm_ax}, the leading terms of  $(u_{\sigma}, p_{\sigma})$ are 
      \begin{equation}\label{eq1_a_2}
  u_0^{\rho}=x_3^{-1}\rho(\frac{1}{2}c_0t+b_{0}^{\rho}), \quad u_0^{\phi}=b_{0}^{\phi}x_3^{-1}\rho, \quad u_0^3=x_3^{-1}(c_0t+2b_{0}^{\rho}-\frac{1}{2}c_0), \quad p_0=x_3^{-2}(c_0t+d_0). %
  \end{equation}
  The higher-order terms
   $\{(u_{2n}, p_{2n})\}_{n=1}^{\infty}$ are uniquely determined by $\sigma$ through the recursive relation (\ref{eq1_3}).

  For general Type II $(-1)$-homogeneous solutions $(u, p)$ of (\ref{NS}), Theorem \ref{thm1_1} implies $p=O(\rho^{-1})$ as $\rho\to 0$ on $\Gamma_R$, and the leading orders of $(u, p)$ need not be axisymmetric. 
  If we further assume $p=o(\rho^{-1})$, then $p_{-1}=0$. In this case the leading singular terms of $(u, p)$ agree with those of an axisymmetric solution.

 \begin{cor}\label{cor1_1}
     Let $R>0$, $0<\mu<1$, $(u, p)\in C^{\infty}(\Omega_R\setminus\{x'=0\})$ be a $(-1)$-homogeneous solution of (\ref{NS}) %
      satisfying $u=O(\rho^{-\mu})$ and $p=o(\rho^{-1})$ on $\Gamma_R$. Then there exist $\sigma=(c_0, d_0, b_{0}^{\rho}, b_{0}^{\phi})\in \R^4$, $0<\delta\le \min\{R, \delta_{\sigma}\}$,  %
         $a\in\R^2$, a symmetric matrix $S\in \R^{2\times 2}$ satisfying $\tr S=0$, %
 a $(-1)$-homogeneous vector $h$ and a $(-2)$-homogeneous function $r$ in $C^{\infty}(\Omega_{\delta}\setminus\{x'=0\})$, such that 
     \be\label{eqcor1_0}
        u'=u_{\sigma}'+a+Sx'+h', \quad %
        u^3=u_{\sigma}^3+h^3, \quad p=p_{\sigma}+r,\quad \textrm{ on }\Gamma_{\delta}, %
     \ee
  and   for any $k, l\in\N$, $\epsilon>0$ and $0<\delta'<\delta$, there exists a constant $C>0$, depending only on $k, l, \epsilon, \delta', \delta, u, p$, such that
      \be\label{eqcor1_3}
       |\nabla^k_{x'}\partial_{x_3}^l r|+|\nabla^k_{x'}\partial_{x_3}^l h^3|\le C\rho^{1-k-\epsilon}, \quad |\nabla^k_{x'}\partial_{x_3}^l h'|\le C\rho^{2-k-\epsilon}, \textrm{ on }\Gamma_{\delta'}. 
   \ee
  In particular, $\sigma, a, S$ and $h, r$ on $\Omega_{\delta}\setminus\{x'=0\}$ are uniquely determined by $(u, p)$. 
  \end{cor}

  By Corollary \ref{cor1_1}, if a Type II $(-1)$-homogeneous solution $(u, p)\in C^{\infty}(\Omega_R\setminus\{x'=0\})$ of (\ref{NS}) satisfies  $p=o(\rho^{-1})$, then with the %
   $(u_\sigma,p_\sigma)$ in Corollary \ref{cor1_1},
\[
u'-u_\sigma'\to  a,\qquad
u^3-u_\sigma^3 \to 0,\qquad
p-p_\sigma\to 0
\quad\text{as }\rho\to0\text{ on }\Gamma_\delta.
\]

The next question is whether there exist local nonaxisymmetric Type II $(-1)$-homogeneous solutions of (\ref{NS}) near a singular ray.
To construct such solutions, we seek convergent series of the form given by Theorem \ref{thm1_1}. 
At each order $n\ge 1$, 
 $(u_n, p_n)$ contains free harmonic functions which are not uniquely determined by the recursive relation. 
  Thus the formal expansion given in Theorem \ref{thm1_1} contains infinitely many free parameters. 
  In Theorem \ref{thm1_S}, we establish the convergence of the series for a family of expansions with finitely many nonzero free parameters. 

Let  $J\ge 1$ be an integer.  Introduce $\alpha=(\alpha_1, ..., \alpha_J), \gamma=(\gamma_1, ..., \gamma_J)\in \C^J$, and set 
\[
  \lambda=(c_0, d_0, b_{00}^{\rho}, b_{00}^{\phi}, \alpha, \gamma)\in \R^4\times \C^{2J}. %
\]
Let $(u_{-1}, p_{-1})=0$, and $(u_0, p_0)$ be  given by
\be\label{eqS_1}%
   p_0=x_3^{-2}(c_0t+d_0), \ u_0^{\rho}=x_3^{-1}\rho (\frac{1}{2}c_0t+b_{00}^{\rho}), \  u_0^{\phi}=b_{00}^{\phi}x_3^{-1}\rho, \  u_0^3=x_3^{-1}(c_0t+2b_{00}^{\rho}-\frac{1}{2}c_0).
\ee
For $n\ge 1$, let $\{(u_n, p_n)\}_{n\ge 1}$ be the unique sequence satisfying \textbf{(P1)}--\textbf{(P2)}, and 
\be\label{eqS_0}
\begin{split}
& a_{(n+1)n}^1(0)=\alpha_n, \ a_{(n+1)n}^2(0)=-i\alpha_n, \ c_{nn}(0)=\gamma_n, \ \textrm{ if }1\le n\le J\\
& a_{(n+1)n}^1(0)=a_{(n+1)n}^2(0)=c_{nn}(0)=0, \ \textrm{ if }n>J. 
\end{split}
   \ee

   \begin{thm}\label{thm1_S}
  Let $J\ge 1$ and $K\subset \R^4\times \C^{2J}$ be compact. There exists $R>0$, depending only on $K$ and $J$, such that for every $\lambda=(c_0, d_0, b_{00}^{\rho}, b_{00}^{\phi}, \alpha, \gamma)\in K$, the series 
  \[
    u_{\lambda}:=\sum_{n=0}^{\infty}u_n, \quad p_{\lambda}:=\sum_{n=0}^{\infty}p_n,
  \]
  with %
   $(u_0, p_0)$ defined by (\ref{eqS_1}) and $\{(u_n, p_n)\}_{n=1}^{\infty}$  uniquely determined by $\lambda$ through \textbf{\textup{(P1)}}--\textbf{\textup{(P2)}} and (\ref{eqS_0}), converge to a $(-1)$-homogeneous solution $(u_{\lambda}, p_{\lambda})\in C^{\infty}(\Omega_{R}\setminus\{x'=0\})$ of (\ref{NS}). 
   For every compact set $V\subset\subset\Omega_{R}\setminus\{x'=0\}$, both series converge in $C^2(V)$ uniformly for $\lambda\in K$.  In particular, if $(\alpha,\gamma)\ne 0$, then $(u_\lambda, p_\lambda)$ is
nonaxisymmetric.  If $c_0\ne 0$, then it has Type II behavior. 
\end{thm}

For each $J$, Theorem \ref{thm1_S} constructs a finite-dimensional family  of local $(-1)$-homogeneous solutions of (\ref{NS}) with at most Type II singular behavior near a singular ray. The solution $(u_\lambda,p_\lambda)$ has Type II behavior if $c_0\neq0$ and is nonaxisymmetric if $(\alpha,\gamma)\neq 0$.

 To prove the convergence of the series, we first identify an upper bound of the highest Fourier frequency in each $(u_n, p_n)$ and then apply a majorant argument. 
With the leading terms in (\ref{eqS_1}),  the assumption $a^2_{(n+1)n}(0)=-ia_{(n+1)n}^1(0)$  in (\ref{eqS_0})  eliminates the 
Fourier modes $|m|=n+2$ from $u_n^{\rho}, u_n^{\phi}, p_n$ for every $n\ge 1$. 
Using this and the assumption that the free parameters in $(u_n, p_n)$ for $n\ge J+1$ vanish in (\ref{eqS_0}),  Lemma \ref{lemC_1} shows that the Fourier coefficients in (\ref{eq1_2}) with $|m|> Jn/(J+1)$ vanish 
  for all $n\ge J+1$. This upper bound of $|m|$ allows us to establish a majorant for $(u_n, p_n)$ and show that the series converges for sufficiently small $\rho$.

\medskip

 We also have the following derivative estimate for the solutions  in Theorem \ref{thm1_S}. %

\begin{prop}\label{propS}
   Let $J\ge 1$, $K\subset \R^4\times \C^{2J}$ be compact and $R=R(K, J)>0$ be as in Theorem \ref{thm1_S}. For each $\lambda=(c_0, d_0, b_{00}^{\rho}, b_{00}^{\phi}, \alpha, \gamma)\in K$, where $\alpha, \gamma\in \C^J$, let $(u_{\lambda}, p_{\lambda})$ be the corresponding $(-1)$-homogeneous solution of (\ref{NS}) in $\Omega_R\setminus\{x'=0\}$ given by Theorem \ref{thm1_S}. Then $(u_{\lambda}, p_{\lambda})$ depends smoothly on $\lambda$ in a neighborhood of $K$.    For every integer $L\ge 0$, there exists a constant $C>0$, depending only on $K$ and $L$ for fixed $J$,
   such that for every $\lambda\in K$, $x\in \Omega_{R}\setminus\{x'=0\}$, and  multi-index $\beta\in \mathbb{N}^{4J+4}$ and  $k, l\in \mathbb{N}$ satisfying $|\beta|+k+l\le L$, 
      \be\label{eqpropS_1}
       \begin{split}
       &  |\nabla_{x'}^k\partial_3^l\partial_{\lambda}^{\beta}u'_{\lambda}|
         \le \left\{
         \begin{array}{ll}
          Cx_3^{-k-l-1}\rho^{-k+1}(|\ln\rho|+1), &  \textrm{if }k=0\textrm{ or } k=1,\\
          Cx_3^{-k-l-1}\rho^{-k+1}, & \textrm{if }k\ge 2.
         \end{array}
         \right.\\
       &   |\nabla_{x'}^k\partial_3^l\partial_{\lambda}^{\beta}u_{\lambda}^3|
         \le \left\{
         \begin{array}{ll}
          Cx_3^{-k-l-1}(|\ln\rho|+1), & \textrm{if }k=0, \\
          Cx_3^{-k-l-1}\rho^{-k}, & \textrm{if }k\ge 1.
         \end{array}
         \right.\\
       &  |\nabla_{x'}^k\partial_3^l\partial_{\lambda}^{\beta}p_{\lambda}|
         \le \left\{
         \begin{array}{ll}
          Cx_3^{-k-l-2}(|\ln\rho|+1), &  \textrm{if }k=0, \\
          Cx_3^{-k-l-2}\rho^{-k}, &  \textrm{if }k\ge 1.
         \end{array}
         \right.
         \end{split}
         \ee
\end{prop}
In the above Proposition, $\partial_{\lambda}^{\beta}$ denotes the differentiation with respect to the real parameters $c_0, d_0, b_{00}^{\rho}, b_{00}^{\phi}$, and the real and imaginary parts of $\alpha_n, \gamma_n$, $1\le n\le J$. 

Finally, we determine the force of local Type II $(-1)$-homogeneous solutions of (\ref{NS}) in $\Omega_R\setminus\{x'=0\}$ along the positive $x_3$-axis. 

\begin{prop}\label{propF}
  Let $R>0$, $0<\mu<1$, and $(u, p)\in C^2(\Omega_R\setminus\{x'=0\})$ be a $(-1)$-homogeneous solution of (\ref{NS}) in $\Omega_R\setminus\{x'=0\}$ satisfying $u=O(|x'|^{-\mu})$ as $x'\to 0$ for each fixed $x_3>0$. Let $c_{-1}\in \C$ and $\alpha_0^3\in\R$ be the coefficients in the leading terms given by (\ref{eqR_1}). Then %
  \be\label{eqF_1}
     \left\{
       \begin{split}
         & -\Delta u+u\cdot \nabla u+\nabla p=f:=2\pi (2\Real c_{-1}e_1-2\Imagine c_{-1}e_2-\alpha_0^3 e_3)\partial_{x_3}(\ln |x_3|\delta_{x'=0}),\\%
         & \dive u=0,
       \end{split}
     \right.
  \ee
  in the sense of distributions in $\Omega_{R}$. In particular, if $(u, p)=(u_{\lambda}, p_{\lambda})$ is a solution constructed in Theorem \ref{thm1_S}, where $c_{-1}=0$ and $\alpha_0^3=c_0$, then 
  \be\label{eqF_3}
    f=-2\pi c_0\partial_{x_3}(\ln |x_3|\delta_{x'=0})e_3. 
  \ee
\end{prop}
 In Proposition \ref{propF}, $\delta_{x'=0}$ denotes the Dirac measure in the $x'$-variable, supported on the positive $x_3$-axis, where %
 \[
\big\langle\partial_3(\ln|x_3|\,\delta_{x'=0}),\varphi\big\rangle
=-\int_0^\infty\ln x_3\,\partial_3\varphi(0,0,x_3)\,dx_3
=\int_0^\infty\frac{\varphi(0,0,x_3)}{x_3}\,dx_3,
\ \forall \varphi\in C_c^\infty(\Omega_R).
\]
Note that only the line force appears here, and no point force arises since the test function satisfies $\supp \varphi\subset\subset \Omega_R$. For the nonaxisymmetric Type II solutions constructed in Theorem \ref{thm1_S}, the line force is purely axial and its coefficient is determined by \(c_0\).
The local Type II solutions may be viewed as stationary flows driven by a singular line force concentrated along the positive $x_3$-axis.

\medskip

The paper is organized as follows. In Section \ref{sec_2}, we reformulate  (\ref{NS}) for $(-1)$-homogeneous solutions on $\{x_3=1\}$ and list some preliminary lemmas for the two-dimensional Poisson equation in a punctured disk. In Section \ref{sec_3}, we establish the full asymptotic expansion in Theorem \ref{thm1_1} and compare the leading singular terms with those of an axisymmetric solution in Corollary \ref{cor1_1}. 
 In Section \ref{sec_4}, we construct the finite-dimensional families of solutions in  %
 Theorem \ref{thm1_S}, which include nonaxisymmetric Type II solutions, and prove the derivative estimates in Proposition \ref{propS}. Appendix \ref{secA_1} gives the details of the recursive construction of the expansion terms. In Appendix \ref{secA_2}, we compute the singular force of Type II solutions and prove Proposition \ref{propF}. %

\section{Preliminaries}\label{sec_2}

\subsection{Reformulation of equations}\label{sec2_1}

Fix $R>0$. We study $(-1)$-homogeneous  solutions $(u, p)$ of (\ref{NS}) in $\Omega_{R}\setminus\{x'=0\}$, where $\Omega_R$ is defined by (\ref{eq_Cone}). %
  By homogeneity, %
\[
  u(x)=\frac{1}{x_3}u(\frac{x'}{x_3}, 1), \quad p(x)=\frac{1}{x_3^2}p(\frac{x'}{x_3}, 1), \quad x\in \Omega_{R}\setminus\{x'=0\}. %
\]
Hence it suffices to study the system (\ref{NS}) on the cross section $\Gamma_R$. %
 Recall 
\[
  r=|x'|, \quad \rho=\frac{r}{x_3}, \quad t=\ln \rho. 
\]
Let $\alpha\in\R$, %
 and $f$ be a smooth $(-\alpha)$-homogeneous scalar function. Then
\be\label{eqE_0_0}
   f(x)=\frac{1}{x_3^{\alpha}}f(\frac{x'}{x_3}, 1)=\frac{1}{x_3^{\alpha}}f(\rho, \phi), \quad x_3>0.
\ee
Consequently,  %
\begin{equation}\label{eqE_0_1}
\begin{split}
 &   \partial_r f(x)=\frac{1}{x_3^{{\alpha}+1}}\partial_{\rho}f(\rho, \phi), \quad 
   \partial_3f(x) %
   =-\frac{1}{x_3^{{\alpha}+1}\rho^{{\alpha}-1}}\partial_{\rho}(\rho^{\alpha}f), \quad 
  \partial_3^2f(x)=\frac{1}{x_3^{{\alpha}+2}\rho^{\alpha}}\partial_{\rho}(\rho^2\partial_{\rho}(\rho^{\alpha}f)).
   \end{split}
\end{equation}
Throughout this paper, by a $(-\alpha)$-homogeneous function $f$ on a set $D\subset \R^2$, we mean it is the trace on $D\times \{x_3=1\}$ of a $(-\alpha)$-homogeneous function in  $\{x\in \mathbb{R}^3\mid x'/x_3\in D, x_3>0\}$. 
We use the same symbol for the trace and its homogeneous extension given by (\ref{eqE_0_0}).  %
Derivatives in $x_3$ are understood through this extension and computed using (\ref{eqE_0_1}). We write $f\in C^k(D)$ if its homogeneous extension is $C^k$ in the corresponding cone. We use $\N=\{0, 1, 2, ...\}$ to denote the set of all the natural numbers.

By (\ref{eqE_0_1}), for $x_3>0$, we have
\begin{equation}\label{eqE_0_2}
  \nabla f%
  =\frac{1}{x_3^{{\alpha}+1}}(\partial_{\rho}fe_{\rho}+\frac{1}{\rho}\partial_{\phi}fe_{\phi}-\frac{1}{\rho^{{\alpha}-1}}\partial_{\rho}(\rho^{\alpha} f)e_3),
\end{equation}
\begin{equation}\label{eqE_0_3}
  \Delta f%
  =\frac{1}{x_3^{{\alpha}+2}}(\frac{1}{\rho}\partial_{\rho}(\rho\partial_{\rho}f)+\frac{1}{\rho^2}\partial_{\phi}^2f+\frac{1}{\rho^{\alpha}}\partial_{\rho}(\rho^2\partial_{\rho}(\rho^{\alpha} f))). 
\end{equation}
It follows that, for any $k, l\in \N$, 
\be\label{eqE_0_4}
|\nabla_{x'}^k\partial_3^lf(x', 1)|\le C(k, l, \alpha)\sum_{i=0}^{l}\rho^{i}|\nabla_{x'}^{k+i}f(x', 1)|,\quad x'\in D\setminus\{0\},  %
\ee
where $C(k, l, \alpha)>0$ is a constant  depending only on $k, l$ and $\alpha$. 

Let $u, v$ be $(-1)$-homogeneous  vector fields.  On $\{x_3=1\}$, by (\ref{eqE_0_3}) with $\alpha=1$,  the scalar Laplacian of each cylindrical component $u^j$  is given by 
\begin{equation}\label{eqE_1}
\Delta u^j=\frac{1}{\rho}\partial_{\rho}(\rho\partial_{\rho}u^j)+\frac{1}{\rho^2}\partial_{\phi}^2u^j+\frac{1}{\rho}\partial_{\rho}(\rho^2\partial_{\rho}(\rho u^j)), 
  \quad j=\rho, \phi, 3.
\end{equation}
Using (\ref{eqE_0_1}), 
we also have 
\begin{equation}\label{eqE_6}
\begin{split}
   u\cdot \nabla v & =(u^{\rho}\partial_{\rho}v^{\rho}+\frac{u^{\phi}}{\rho}\partial_{\phi}v^{\rho}-u^3\partial_{\rho}(\rho v^{\rho})-\frac{u^{\phi}v^{\phi}}{\rho})e_{\rho}+(u^{\rho}\partial_{\rho}v^{\phi}+\frac{u^{\phi}}{\rho}\partial_{\phi}v^{\phi}-u^3\partial_{\rho}(\rho v^{\phi})
    +\frac{u^{\phi}v^{\rho}}{\rho})e_{\phi}\\
    & +(u^{\rho}\partial_{\rho}v^3+\frac{u^{\phi}}{\rho}\partial_{\phi}v^3-u^3\partial_{\rho}(\rho v^3))e_3, 
   \end{split}
\end{equation}
and 
\begin{equation}\label{eqE_7}
\dive u=\frac{1}{\rho}\partial_{\rho}(\rho u^{\rho})+\frac{1}{\rho}\partial_{\phi}u^{\phi}-\partial_{\rho}(\rho u^3). 
\end{equation}
Since $p$ is $(-2)$-homogeneous,  (\ref{eqE_0_2}) with $\alpha=2$ gives
\[
\nabla p=\partial_{\rho}p e_{\rho}+\frac{1}{\rho}\partial_{\phi}p e_{\phi}-\frac{1}{\rho}\partial_{\rho}(\rho^2 p) e_3, \quad \textrm{ on }\{x_3=1\}.
\] 
For $(-1)$-homogeneous solutions on $\{x_3=1\}$,   system  (\ref{NS}) reduces to %
\begin{equation}\label{eqNC_C}
   \left\{
   \begin{split}
     & -(\Delta u^{\rho}-\frac{u^{\rho}}{\rho^2}-\frac{2}{\rho^2}\partial_{\phi}u^{\phi})+(u\cdot \nabla u)\cdot e_{\rho}+\partial_{\rho}p=0,\\
      & -(\Delta u^{\phi}-\frac{u^{\phi}}{\rho^2}+\frac{2}{\rho^2}\partial_{\phi}u^{\rho})+(u\cdot \nabla u)\cdot e_{\phi}+\frac{1}{\rho}\partial_{\phi}p=0,\\
      & -\Delta u^3+(u\cdot \nabla u)\cdot e_{3}-\frac{1}{\rho}\partial_{\rho}(\rho^2p)=0,\\
      & \frac{1}{\rho}\partial_{\rho}(\rho u^{\rho})+\frac{1}{\rho}\partial_{\phi}u^{\phi}-\partial_{\rho}(\rho u^3)=0, \quad \quad \mbox{(divergence free condition),}
   \end{split}
   \right.
\end{equation}
where $\Delta u^j$ are given by (\ref{eqE_1}), $j=\rho, \phi, 3$,  and $u\cdot \nabla u$ is given by (\ref{eqE_6}).

 The horizontal components of $u$ in Cartesian and cylindrical coordinates are related by%
 \begin{equation}\label{eqL_3_12}
 \begin{split}
	& u^{\rho}%
	=\frac{e^{i\phi}+e^{-i\phi}}{2}u^1+\frac{e^{i\phi}-e^{-i\phi}}{2i}u^2, \quad u^{\phi}=-\frac{e^{i\phi}-e^{-i\phi}}{2i}u^1+\frac{e^{i\phi}+e^{-i\phi}}{2}u^2,\\  %
	& u^1=\frac{e^{i\phi}+e^{-i\phi}}{2}u^{\rho}-\frac{e^{i\phi}-e^{-i\phi}}{2i}u^{\phi}, \quad u^2=\frac{e^{i\phi}-e^{-i\phi}}{2i}u^{\rho}+\frac{e^{i\phi}+e^{-i\phi}}{2}u^{\phi}.%
	\end{split}
	\end{equation}
We  sometimes combine the first two equations in (\ref{eqNC_C}) and write them as 
\[
   -\Delta u'+u\cdot \nabla u'+\nabla_{x'}p=0, 
\]
where $\Delta u'=(\Delta u^1, \Delta u^2)$ denotes the horizontal part of the three-dimensional vector Laplacian. 
We also use $\Delta'u'=(\Delta' u^1, \Delta' u^2)$  to denote the two-dimensional vector Laplacian. %
On $\{x_3=1\}$, in polar coordinates $(\rho, \phi)$, where $\rho=|x'|$, write
$u'=u^\rho e_\rho+u^\varphi e_{\phi}$ and
$f'=f^\rho e_\rho+f^\varphi e_{\phi}$,  the equation $\Delta' u'=f'$
takes the form
\be\label{eqE_8}
  \left\{
   \begin{split}
	   & \partial_{\rho}^2u^{\rho}+\frac{1}{\rho}\partial_{\rho}u^{\rho}+\frac{1}{\rho^2}\partial_{\phi}^2u^{\rho}-\frac{u^{\rho}}{\rho^2}-\frac{2}{\rho^2}\partial_{\phi}u^{\phi}=f^{\rho}, \\%
	  & \partial_{\rho}^2 u^{\phi}+\frac{1}{\rho}\partial_{\rho}u^{\phi}+\frac{1}{\rho^2}\partial_{\phi}^2u^{\phi}-\frac{u^{\phi}}{\rho^2}+\frac{2}{\rho^2}\partial_{\phi}u^{\rho}=f^{\phi}. %
	  \end{split}
	  \right.
\ee

\subsection{Poisson equations in punctured disks}

In this subsection, we record a few basic facts about $2$D Poisson equations that will be used in the proofs of Theorem \ref{thm1_1} and Theorem \ref{thm1_S}. 
The following interior estimate follows from standard scaling and elliptic theory. %
Let $B_R=B_R(0)$ be the ball of radius $R$ centered at $0$ in $\R^n$.  %
\begin{lem}\label{lemP_1}
	  Let $n\ge 1$, $L\in\N$, $\mu\in\R$, $R>0$. %
	  Assume $u\in C^{2}(B_R\setminus\{0\}),  f\in C^{L}(B_R\setminus\{0\})$ satisfy 
	  \[
	  \Delta u=f, \quad \textrm{ in }B_R\setminus\{0\},
	  \]
	and   	  \[%
	     |u|\le C_0|x|^{\mu+2}, \quad |\nabla^kf|\le C_0|x|^{\mu-k}, \quad\textrm{ in }B_R\setminus\{0\}, \quad  \forall 0\le k\le L,  %
	   \]
	   for some positive constant $C_0>0$.  Then $u\in C_{loc}^{L+1, \alpha}(B_R\setminus\{0\})$ for any $0<\alpha<1$. Moreover, for any $0<R'<R$, 
	   there exists a constant $C>0$, depending only on $n, \mu, L, R'/R$, such that 
	  \[%
	   |\nabla^ku|\le CC_0|x|^{\mu+2-k}, \quad\forall 0\le k\le L+1, \textrm{ in }B_{R'}\setminus\{0\}. %
	  \]
	\end{lem}

	 For $R>0$, let $D_R=\{x'\in \R^2\mid |x'|<R\}$. %
	The following lemma is a basic fact about harmonic functions, which follows from the Fourier expansion of $2$D harmonic functions in a punctured disk (see e.g.  \cite{Harmonic}, Theorem 9.17). %

	\begin{lem}\label{lem3_1}
	   Let $\mu\in \R$, %
	   $R>0$, %
	   and $v$ be a real-valued harmonic function in $D_R\setminus\{0\}$ satisfying $|v|=O(|x'|^{\mu})$ as $|x'|\to 0$. %
 Then there exist $b_0, c_0\in \R$ and $b_m\in\C$ for $m\in \mathbb{Z}\setminus\{0\}$, such that 
   \begin{equation*}%
    v(x')=b_0\ln |x'|+c_0+\sum_{m\ge \lceil \mu\rceil, m\in\Z\setminus\{0\}}|x'|^m(b_me^{im\phi}+\bar{b}_me^{-im\phi}), \quad x'\in D_R\setminus\{0\}. 
     \end{equation*}
  For every $0<R_1<R_2<R$, the series converges in $C^{\infty}(\bar{D}_{R_2}\setminus D_{R_1})$. 
    In particular, $b_0=0$ if $\mu\ge 0$, and $c_0=0$ if $\mu>0$. %
	\end{lem}

We first make estimates for solutions of the Poisson equation associated with  a single Fourier mode.
 
 \begin{lem}\label{lem2_3}
Let $R>0$, $m\in \Z$,  $b_m(\rho)\in C(0, R)$, and $f(x')=b_m(\rho)e^{im\phi}$ in $D_R\setminus\{0\}$. 

\medskip

\noindent (i) Assume there exist  $C_0>0$ and $\mu\in \R\setminus\{m-2, -m-2\}$ such that  $|b_m(\rho)|\le C_0\rho^{\mu}$ in $(0, R)$. Then there exists $a_m(\rho)\in C^{2}(0, R)$, such that $u(x'):=a_m(\rho)e^{im\phi}$ satisfies 
\be\label{eq2_3_0}
\Delta' u=f,\quad \textrm{ in }D_R\setminus\{0\},  %
\ee
and, %
\be\label{eq2_3_1}
|\nabla_{x'}^ku|\le \frac{CC_0}{(|m|+1)^{2-k}}\rho^{\mu+2-k}, \quad 0\le k\le 2, \quad %
 \textrm{ in }D_R\setminus\{0\}
\ee
where $C>0$ depends only on $\mu$. %

\medskip

 \noindent (ii) Let $L\in\mathbb{N}$, $\epsilon_0>0$, $\mu>|m|-2+\epsilon_0$, %
 and $b_m(\rho)\in C^L((0, R); \C)$ satisfies  $|\partial_{\rho}^kb_m|\le C_0(\mu+2)^{k}\rho^{\mu-k}$ for $0\le k\le L$. %
    Suppose $a_m(\rho)\in C^{2}((0, R);\C)$ such that $u=a_m(\rho)e^{im\phi}$ is a solution of (\ref{eq2_3_0}) satisfying $\lim_{\rho\to 0^+}\rho^{-|m|}u=0$. %
   Then $u\in C^{L+2}(D_R\setminus\{0\})$, and %
 \be\label{eq2_3_2}
   |\nabla_{x'}^ku|\le \frac{DC_0(\mu+2)^k}{(\mu+2)^2-m^2}\rho^{\mu+2-k},  \textrm{ in }D_R\setminus\{0\},  \quad\forall 0\le k\le L+2,  %
 \ee
 where $D>0$ depends only on $L$ and $\epsilon_0$. 
 	\end{lem}
	\begin{proof}
	We only prove the results for $m\ge 0$. The case $m<0$ is proved in the same way. Let $C>0$ be a constant depending only on $\mu$ which may vary from line to line.

	\medskip
	
	\noindent (i) Let $b_m(\rho)\in C(0, R)$ and $f=b_m(\rho)e^{im\phi}$. For $u=a_m(\rho)e^{im\phi}$, the equation (\ref{eq2_3_0}) reduces to
	\be\label{eq2_3_3}
	  \partial_{\rho}^2a_m+\frac{1}{\rho}\partial_{\rho}a_m-\frac{m^2}{\rho^2}a_m=b_m(\rho). %
	\ee
	Define
	\begin{equation*}%
	   a_m(\rho):=\rho^m\int_{\rho_0}^{\rho} r^{-2m-1}\int_{r_0}^r  y^{m+1}b_m(y)dydr,  
	\end{equation*}
	where 
	 \[
	    \rho_0=\left\{
	       \begin{split}
	       & 0, \quad\textrm{ if }\mu>m-2,\\
	       &  R, \quad \textrm{ if }\mu<m-2, 
	       \end{split}
	    \right., \quad  r_0=\left\{
	       \begin{split}
	       & 0, \quad\textrm{ if }\mu>-m-2,\\
	       & R, \quad \textrm{ if }\mu<-m-2.
	       \end{split}
	    \right.
	 \]
	 Let $u(x')=a_m(\rho)e^{im\phi}$. Direct differentiation shows that $a_m\in C^2((0, R); \C)$ satisfies (\ref{eq2_3_3}). 
	 By the above integral representation and choices of $\rho_0, r_0$, we have 
	 \[
	   |a_m(\rho)|\le C_0\rho^m\left|\int_{\rho_0}^{\rho} r^{-2m-1}\int_{r_0}^r  y^{m+1+\mu}dydr\right|\le \frac{C_0}{|(\mu+2)^2-m^2|}\rho^{\mu+2}\le \frac{CC_0}{m^2+1}\rho^{\mu+2},
	 \]
	 \[
	   |a_m'(\rho)|\le m\rho^{-1}|a_m(\rho)|+C_0\rho^{-m-1}\left|\int_{r_0}^{\rho}y^{m+1+\mu}dy\right|\le \frac{CC_0(|\mu|+|m|+2)}{|(\mu+2)^2-m^2|}\rho^{\mu+1}\le \frac{CC_0}{|m|+1}\rho^{\mu+1}, 
	 \]
	 where $C$ depends on $\mu$. By (\ref{eq2_3_3}), we then have 
	 \[
	   |a_m''(\rho)|\le CC_0\rho^{\mu}. 
	 \]
	  Note 
	  \[
	  |\nabla_{x'}u| \le |a_m'|+\frac{m}{\rho}|a_m|, \quad  |\nabla_{x'}^2u| \le C\left(
|a_m''|+\frac{1+m}{\rho}|a_m'|+\frac{m+m^2}{\rho^2}|a_m|
\right).
\]
Then (\ref{eq2_3_1}) follows from the above estimates.

	 \medskip
	 
	 \noindent (ii) %
	 Let $D>0$ denote a constant depending only on $L$ and $\epsilon_0$ which may vary from line to line.  If $m=0$, then the general solution of (\ref{eq2_3_3}) is 
	\[
	  a_0(\rho)=\int_{0}^{\rho} r^{-1}\int_{0}^r  y^{1}b_0(y)dydr+C_1\ln\rho+C_2. %
	\]
	By assumption, $\lim_{\rho\to 0^+}u(\rho)=0$, so $C_1=C_2=0$. 
	
	If $m\ne 0$, the general solution of (\ref{eq2_3_3})   is 
	\[
	   a_m(\rho)=\rho^m\int_{0}^{\rho} r^{-2m-1}\int_{0}^r  y^{m+1}b_m(y)dydr+C_1\rho^{-m}+C_2\rho^m.
	\]
	If $\lim_{\rho\to 0^+}\rho^{-|m|}u=0$, then  $C_1=C_2=0$. Thus for all $m\ge 0$, we have 
	\[%
	   a_m(\rho)=\rho^m\int_{0}^{\rho} r^{-2m-1}\int_{0}^r  y^{m+1}b_m(y)dydr. 
	\]
	Then by similar computation as part (i), it can be verified that (\ref{eq2_3_2}) holds for $0\le k\le 1$. %
	 
	For higher order derivatives, differentiating (\ref{eq2_3_3}) $k$ times yields 
	  \[%
	    \partial_{\rho}^{k+2}a_m(\rho)=\sum_{i=0}^{k+1}c_i(m)\rho^{-k-2+i}\partial_{\rho}^{i}a_m+\partial_{\rho}^{k}b_m, \quad \forall 0\le k\le L,
	  \]
	  for some constants $c_i$, $0\le i\le k+1$ satisfying
	  \[
	    |c_i(m)|\le D(m+1)^{k+2-i}, \quad 0\le k\le L.
	  \]
	  Since $\mu+2>m+\epsilon_0$, we have $m+1\le D(\mu+2)$. 
	   Then   (\ref{eq2_3_2}) for $2\le k\le L+2$ follows by induction and relations between Cartesian and polar derivatives.

	\end{proof}

  We next construct a solution of the Poisson equation in a punctured disk with a prescribed growth rate near the origin. Closely related results follow from the  standard theory of elliptic operators in weighted H\"{o}lder spaces, see e.g. \cite{PR}. %
  For completeness, we give a direct proof using an elementary Fourier-series  argument, which also explicitly constructs the particular solution needed later. %
  
  \begin{lem}\label{lemP_2}
	  Let $R>0$, $0<\alpha<1$, and  $f\in C^{0, \alpha}_{loc}(D_R\setminus\{0\})$ be a real-valued function.  
	  Assume that there exist constants $C_0>0$ and $\mu\in \R\setminus \Z$ such that 
	  \begin{equation}\label{eqP_2_0_1}
	  |f(x')|\le C_0|x'|^{\mu} \quad \textrm{ in }D_R\setminus\{0\}. 
	 	  \end{equation}
	  Then there exists a real-valued solution $u\in C^{2, \alpha}_{loc}(D_R\setminus\{0\})$ of 
	  \be\label{eqP_2_0_2}
	  \Delta' u=f, \quad \textrm{ in }D_R\setminus\{0\}
	  \ee
	   such that %
	  \[%
	   |u|\le CC_0|x'|^{\mu+2}, \quad \textrm{ in }D_{R}\setminus\{0\}, %
	  \] 
	where $C>0$ depends only on $\mu$.
	  	\end{lem}
	\begin{proof}
	Let $C>0$ denote a constant  depending only on $\mu$, which may vary from line to line. 
	 For each $0<\rho<R$, let %
	 \[
	  b_m(\rho)=\frac{1}{2\pi}\int_0^{2\pi}f(\rho, \phi)e^{-im\phi}d\phi, \quad m\in\Z.
	 \]
	 Then $b_m\in C^{0, \alpha}_{loc}(0, R)$. For any $0<R_1<R_2<R$,  the corresponding Fourier series $\sum_{m=-\infty}^{\infty}b_m(\rho)e^{im\phi}$ converges to $f$ in $L^2(D_{R_2}\setminus D_{R_1})$. %
	 Since $f$ is real-valued, we have $b_{-m}=\bar{b}_m$. 
	 By (\ref{eqP_2_0_1}), for  $0<\rho<R$, we have 
	\[%
	   |b_{m}(\rho)|\le \frac{1}{2\pi}\int_0^{2\pi}|f(\rho, \phi)|d\phi\le C_0\rho^{\mu}, \quad m\in\Z.  %
	 \]
	 Since $\mu\notin \mathbb{Z}$, we have $\mu\notin \{m-2, -m-2\}$ for every $m\in\Z$. 
	 For each $m\ge 0$, by Lemma \ref{lem2_3}, there exists $a_{m}(\rho)\in C^2(0, R)$, such that $u_m(x')=a_m(\rho)e^{im\phi}$ satisfies 
	 \be\label{eqP_2_u}
	   \Delta' u_m=b_m(\rho)e^{im\phi}, \quad \textrm{ in }D_R\setminus\{0\}
	 \ee
	 and 
	 \be\label{eqP_2_C}
	   |\nabla_{x'}^ku_m|\le \frac{CC_0}{(1+|m|)^{2-k}}\rho^{\mu+2-k}, \quad 0\le k\le 2, \ 
 \textrm{ in }D_R\setminus\{0\}
	 \ee
	 Replacing $a_0$ by its real part if necessary, we may assume that $a_0$ is real-valued. For $m\ge1$, define
\[
a_{-m}:=\overline{a_m},
\qquad
u_{-m}:=a_{-m}e^{-im\phi}=\overline{u_m}.
\]
Then \eqref{eqP_2_u} and \eqref{eqP_2_C} hold for every $m\in\mathbb Z$.
	 Thus the series $u:=\sum_{m=-\infty}^{\infty}u_m$ converges locally uniformly in $D_R\setminus\{0\}$, and defines a real-valued continuous function satisfying %
	\[
	  \begin{split}
	   |u(\rho, \phi)| %
	   \le C\sum_{m=-\infty}^{\infty}|a_m| 
	    \le CC_0\rho^{\mu+2}\sum_{m=-\infty}^{\infty}\frac{1}{|m|^{2}+1}\le CC_0\rho^{\mu+2}. %
	   \end{split}
	\]
	Moreover, by the orthogonality of $\{e^{im\phi}\}_{m\in \Z}$ in $L^2[0, 2\pi]$ and (\ref{eqP_2_C}) with $k=1$, we have $\sum_{m=-\infty}^{\infty}\nabla_{x'} u_m$ converges in $L^2_{loc}(D_R\setminus\{0\})$. So $\sum_{m=-\infty}^{\infty}u_m$ converges to $u$ in $W^{1, 2}_{loc}(D_R\setminus\{0\})$, and 
	 $\nabla_{x'} u= \sum_{m=-\infty}^{\infty}\nabla_{x'}u_m$ in $L^2_{loc}(D_R\setminus\{0\})$. 
	 By this and the fact that $\sum_{m=-\infty}^{\infty}b_m(\rho)e^{im\phi}$ converges to $f$ in $L^2_{loc}(D_R\setminus\{0\})$, 
	it follows from (\ref{eqP_2_u}) that, for any  $\varphi\in C_c^{\infty}(D_R\setminus\{0\})$,  
	\[
	\begin{split}
	  & -\int_{D_R}\nabla_{x'} u\cdot \nabla_{x'}\varphi=-\sum_{m=-\infty}^{\infty}\int_{D_R}\nabla_{x'}u_m\cdot \nabla_{x'}\varphi 
	   =\sum_{m=-\infty}^{\infty}\int_{D_R}b_m(\rho)e^{im\phi}\varphi=\int_{D_R}f\varphi.
	  \end{split}
	\]
	Thus $u\in W^{1, 2}_{loc}(D_R\setminus\{0\})$ is a weak solution of (\ref{eqP_2_0_2}).  Since $f\in C^{0, \alpha}_{loc}(D_R\setminus\{0\})$, standard interior regularity theory for the Poisson equation gives $u\in C^{2, \alpha}_{loc}(D_R\setminus\{0\})$. %
	Finally, since $u_0$ is real-valued and $u_{-m}=\overline{u_m}$ for $m\ge 1$, we have $u$ is real-valued. The proof is finished.
	
\end{proof}

\begin{cor}\label{corP_1}
   Let $R>0$, $0<\alpha<1$, $\mu\in \R\setminus \mathbb{Z}$, and $\beta\le \mu+2$. Let $g\in C^{0, \alpha}_{loc}(D_R\setminus\{0\})$ and  $v\in C^{2}(D_R\setminus\{0\})$ be real-valued functions satisfying  
  \[
     \Delta' v=g, \quad \textrm{ in }D_R\setminus\{0\}.
  \]   
  Assume there is a constant $C_0>0$, such that  
  \[%
     |g|\le C_0|x'|^{\mu}\   \textrm{ and }\ |v|\le C_0|x'|^{\beta} \quad \textrm{ in }D_R\setminus\{0\}. 
  \]
  (i)  
  There exist constants $a_0, b_0\in\R$ and $b_m\in \mathbb{C}$ for $m\in\mathbb{Z}\setminus\{0\}$, and a real-valued solution $v_1\in C^2_{loc}(D_R\setminus\{0\})$ of $\Delta' v_1=g$, such that %
   \begin{equation}\label{eqcorP_1_1}
     v=v_1
     +a_0\ln |x'|+b_0+\sum_{m\in\Z\setminus\{0\}, m\ge \lceil \beta\rceil}|x'|^m(b_me^{im\phi}+\bar{b}_me^{-im\phi})\quad \textrm{ in }D_R\setminus\{0\},%
  \end{equation}
  and %
  \be\label{eqcorP_1_2}
      |v_1|\le CC_0|x'|^{\mu+2} \quad \textrm{ in }D_{R}\setminus\{0\}, %
  \ee
  where $C>0$ depends only on $\mu$. The series in (\ref{eqcorP_1_1}) converges in $C^{\infty}$ on every closed annulus contained in $D_R\setminus\{0\}$, and its sum is harmonic in $D_R\setminus\{0\}$. %
    In particular, $a_0=0$ if $\beta\ge 0$ and $b_0=0$ if $\beta>0$. %
    
    \medskip
    
\noindent (ii) Let $L\ge 1$ be an integer. Assume that $g\in C^{L}(D_R\setminus\{0\})$ satisfies 
\be\label{eqcorP_1_g}
   |\nabla^k_{x'}g|\le C_0|x'|^{\mu-k} \quad \textrm{ in }D_R\setminus\{0\}, \quad 0\le k\le L.
\ee
Then $v_1, v\in C^{L+1, \gamma}_{loc}(D_R\setminus\{0\})$ for every $0<\gamma<1$. Moreover, for any $0<R'<R$, there exists a constant $C>0$, depending only on $\mu$,  $L$ and $R'/R$,  such that %
  \begin{equation}\label{eqcorP_1_3}
    |\nabla^k_{x'}v_1|\le CC_0|x'|^{\mu+2-k} \quad \textrm{ in }D_{R'}\setminus\{0\}, \quad \forall 0\le k\le L+1. %
      \end{equation}
\end{cor}
\begin{proof}
 By Lemma \ref{lemP_2}, there exists a real-valued solution $v_1\in C^{2, \alpha}_{loc}(D_R\setminus\{0\})$ of
\[
\Delta' v_1=g\quad \textrm{ in }D_R\setminus\{0\}, %
\]
satisfying (\ref{eqcorP_1_2}). %
 Let $v_2(x'):=v-v_1$. Then 
 \[
 \Delta' v_2=0 \quad \textrm{ in }D_R\setminus\{0\}.
 \]
  Since $\beta\le \mu+2$, $v=O(|x'|^{\beta})$ and $v_1=O(|x'|^{\mu+2})$, we have $v_2=O(|x'|^{\beta})$ as $|x'|\to 0$. By Lemma \ref{lem3_1}, we have %
		\[
		v_2(x')=a_0\ln |x'|+b_0+\sum_{m\in\Z\setminus\{0\}, m\ge \lceil \beta\rceil}|x'|^m(b_me^{im\phi}+\bar{b}_me^{-im\phi}),
		\]
		which converges in $C^{\infty}(V)$ for every closed annulus $V\subset D_R\setminus \{0\}$.
		 In particular, $a_0=0$ if $\beta\ge 0$ and $b_0=0$ if $\beta>0$. 
	So (i) is proved. 
	
	Now we prove part (ii). Applying Lemma \ref{lemP_1} with $n=2$ to $v_1$, using (\ref{eqcorP_1_g}) and (\ref{eqcorP_1_2}), we have $v_1\in C^{L+1, \gamma}_{loc}(D_{R}\setminus\{0\})$ for every $0<\gamma<1$, and (\ref{eqcorP_1_3}) holds for $0\le k\le L+1$ in $D_{R'}\setminus\{0\}$, where the constant $C>0$ depends only on $\mu, L$ and $R'/R$. 
	Since $v_2$ is harmonic, we also have $v=v_1+v_2\in C^{L+1, \gamma}_{loc}(D_R\setminus\{0\})$. 
	So (ii) is proved. 
	\end{proof}

	\section{Expansion of local solutions}\label{sec_3}
	
	Let $R>0$, $0<\mu<1$, and $(u, p)\in C^2(\Omega_{R}\setminus\{x'=0\})$ be a $(-1)$-homogeneous  solution of (\ref{NS}) in $\Omega_{R}\setminus\{x'=0\}$ %
	satisfying $u=O(|x'|^{-\mu})$
  as $x'\to 0$ for each fixed $x_3>0$. By homogeneity, this is equivalent to $u=O(\rho^{-\mu})$ on $\Gamma_R$ as $\rho\to 0$. 
	In this section, we establish the local expansion of $(u, p)$ near $x'=0$ %
 and prove Theorem \ref{thm1_1}.

 Throughout this section, homogeneous functions are identified with their traces on $\{x_3=1\}$, as in Section \ref{sec2_1}; derivatives in $x_3$ are understood through the homogeneous extension and are computed using (\ref{eqE_0_1})-(\ref{eqE_0_3}).

	Set %
 \[
 W:=u\cdot \nabla u=W'+W_3e_3, \quad \textrm{ where }W':=u\cdot \nabla u'\textrm{ and }W_3:=u\cdot \nabla u^3.
 \] 

	\subsection{Leading-order profile of $(u, p)$.}
	
We first identify the leading-order terms of $(u, p)$. More precisely, we   show  that %
\[
   p=p_{-1}+p_0+r_0,\quad u=u_{-1}+u_0+h_0, \quad \textrm{ on } \Gamma_{R},
\]
where, as $\rho\to 0$,   
\[
p_{-1}=O(\rho^{-1}), \quad p_0, u_{-1}, u_0=O(|\ln \rho|+1), \quad r_0, h_0^3=O(\rho^{1-\epsilon}), \quad h_0'=O(\rho^{2-\epsilon})
\]
 for any $\epsilon>0$. The leading terms $p_{-1}, p_0, u_{-1}, u_0$ are given explicitly by (\ref{eqpropL_2})-(\ref{eqpropL_4}) and satisfy  %
\begin{equation}\label{eqpropL_1}
\left\{
\begin{split}
   & \Delta' p_{-1}=0, \quad  -\Delta'p_0=\dive (u_{-1}\cdot\nabla u_{-1}), \\
   & \Delta' u_{-1}'=\nabla' p_{-1}, \quad u_{-1}^3=0, \quad \dive u_{-1}=0,\\
   &  \Delta' u_{0}'=u_{-1}\cdot\nabla u_{-1}'+\nabla' p_{0}, \quad \Delta' u_0^3=0,\quad \dive u_{0}=0, 
   \end{split}
   \right. \quad \textrm{ on }\Gamma_{R},
\end{equation}
\begin{prop}\label{prop3_L}
Let $R>0$, $0<\mu<1$, and $(u, p)\in C^2(\Omega_{R}\setminus\{x'=0\})$ be a $(-1)$-homogeneous solution of (\ref{NS}) %
satisfying $u=O(|x'|^{-\mu})$ as $x'\to 0$ for each fixed $x_3>0$. Then $(u, p)\in C^{\infty}(\Omega_{R}\setminus\{x'=0\})$. 
There exist $(-1)$-homogeneous vector fields $u_{-1}, u_0, h_0\in C^{\infty}(\Omega_{R}\setminus\{x'=0\})$ and $(-2)$-homogeneous functions $p_{-1}, p_0, r_0\in C^{\infty}(\Omega_{R}\setminus\{x'=0\})$, such that 
\be\label{eqpropL_0_1}
  p=p_{-1}+p_0+r_0,\quad u=u_{-1}+u_0+h_0 \quad \textrm{ on }\Gamma_{R},
\ee
and the following properties hold: \\ %
(i) The functions $p_{-1}, p_0, u_{-1}, u_0$ on $\Gamma_R$ are given by (\ref{eqpropL_2})-(\ref{eqpropL_4}) and satisfy (\ref{eqpropL_1}).\\
(ii) For every $0<R'<R$, $k, l\in\mathbb{N}$ and $\epsilon>0$, there exists a constant $C>0$, depending only on $(u, p), R', R, k, l, \epsilon, \mu$, such that 
\be\label{eqpropL_0_2}
 |\nabla^k_{x'}\partial_{3}^l r_0|\le C\rho^{1-k-\epsilon}, \quad |\nabla^k_{x'}\partial_{3}^lh_0'|\le C\rho^{2-k-\epsilon}, \quad |\nabla^k_{x'} \partial_{3}^lh_0^3|\le C\rho^{1-k-\epsilon}, \textrm{ on }\Gamma_{R'}.
\ee
\end{prop}

\medskip

In Proposition \ref{prop3_L}, the leading terms $p_{-1}, p_0, u_{-1}, u_0$ on $\Gamma_{R}$ are given by
\begin{equation}\label{eqpropL_2}
\begin{split}
 & p_{-1}=\rho^{-1}(c_{-1}e^{i\phi}+\bar{c}_{-1}e^{-i\phi}), \quad p_0=c_0t+d_0+\frac{1}{4}(c_{-1}^2e^{2i\phi}+\bar{c}_{-1}^2e^{-2i\phi}), \\
 & u^3_{-1}=0, \quad u^3_0=a_{00}^3(t):=\alpha_0^3t+b_{00}^3,\\
 & u_{-1}^j=a^j_{-1}(t)e^{i\phi}+\bar{a}^j_{-1}(t)e^{-i\phi}, \quad u_0^j=\rho(a_{00}^j(t)+a^j_{20}(t)e^{2i\phi}+\bar{a}^j_{20}(t)e^{-2i\phi}),\quad j=\rho, \phi,
\end{split}
\end{equation}
where  $c_{-1}\in \C, c_0, d_0, \alpha_0^3, b_{00}^3\in\R$ are constants, and $a^j_{-1}(t), a_{00}^j(t), a^j_{20}(t)$, $j=\rho, \phi$,  are polynomials in $t=\ln\rho$, given by 
\begin{equation}\label{eqpropL_3}
\begin{split}
   & a_{-1}^{\rho}(t)=\frac{1}{4}(1-2t)c_{-1}+b_{-1}, \quad a_{-1}^{\phi}(t)=\frac{i}{4}(-1-2t)c_{-1}+ib_{-1},\\
	&   a_{00}^{\rho}=(-\frac{1}{4}|c_{-1}|^2+\frac{1}{2}c_0)t+b_{00}^{\rho}, \quad a_{00}^{\phi}=\frac{i}{2}(b_{-1}\bar{c}_{-1}-\bar{b}_{-1}c_{-1})t+b_{00}^{\phi},\\
	      	&     a_{20}^{\rho}=\frac{1}{16}c_{-1}^2t^2+(-\frac{1}{32}c_{-1}^2-\frac{1}{4}c_{-1}b_{-1})t+b_{20}^{\rho}, \quad 
	    a_{20}^{\phi}=\frac{i}{16}c_{-1}^2t^2+i(\frac{1}{32}c_{-1}^2-\frac{1}{4}c_{-1}b_{-1}) t+b_{20}^{\phi}. 
	    \end{split}
	\end{equation}
	Here $b_{-1}, b_{20}^{\rho}, b_{20}^{\phi}\in \C$ and $b_{00}^{\rho}, b_{00}^{\phi}\in \R$ are constants satisfying  
	\be\label{eqpropL_4}
	 \alpha_0^3=-\frac{1}{2}|c_{-1}|^2+c_0, \quad 2b_{00}^{\rho}-b_{00}^3=-\frac{1}{4}|c_{-1}|^2+\frac{1}{2}c_0, \quad 
	b_{20}^{\rho}+ib_{20}^{\phi}=\frac{1}{64}c_{-1}^2+\frac{1}{8}c_{-1}b_{-1}.
\ee

By a scaling argument and bootstrap argument using interior estimates for the Stokes system, similar to the proof of Lemma 2.1 in \cite{LLY2024}, adapted here to the bound $u=O(|x'|^{-\mu})$, we obtain the following estimate.  %
\begin{lem}\label{lemL_1'}
	Let $M, R>0$, $-1<\mu<1$, $a<b$ satisfying $ab>0$. Set $\Omega_{a, b, R}:=\{x\in\R^3\mid |x'|<R, a<x_3<b\}$.  Let $\lambda\in [-M, M]$ and $(u,p)\in C^{2}(\Omega_{a, b, R}\setminus\{x'=0\})$ be a solution of 
	\[ %
		 - \Delta u + \nabla p = \lambda u \cdot \nabla u, 
		\quad  \dive u=0, 
		\quad x\in\Omega_{a, b, R}\setminus\{x'=0\}, 
	\]
	satisfying %
	\[
	  |u|\le C_0|x'|^{-\mu}, \quad x\in \Omega_{a, b, R}\setminus\{x'=0\} 
	\]
	for some $C_0>0$. 
	Then $(u, p)\in C^{\infty}(\Omega_{a, b, R}\setminus\{x'=0\})$.  Moreover, for any $a<a'<b'<b$, $0<R'<R$ and  $k\in\N$, there exist constants $C>0$ and $c_p\in\R$, where $c_p$ may depend on $p$, and $C$ depends only on $M, R, R', a, b, a', b', k, \mu$ and $C_0$, such that 
	\begin{equation}\label{eqL_1_1'}
	 |\nabla^ku|\le C|x'|^{-\mu-k},  \quad  |\nabla^k (p-c_p)|\le C|x'|^{-\mu-k-1}, 
	\end{equation}
	uniformly for $x\in \Omega_{a', b', R'}\setminus\{x'=0\}$ and $\lambda\in [-M, M]$. 
\end{lem}

		\noindent\emph{Proof of Proposition \ref{prop3_L}.} %
		Let $0<R'<R$. %
		By assumption, $u=O(\rho^{-\tilde{\mu}})$ as $\rho\to 0$ on $\Gamma_R$ for every $\tilde{\mu}\in (\mu, 1)$. 
		By increasing $\mu$ slightly if necessary, we may assume without loss of generality
		 that $\mu$ is irrational. %
		 Throughout the proof, $k,l\in\mathbb N$ and $\epsilon>0$ are arbitrary and may vary from line to line.
		 Since an estimate with a smaller positive $\epsilon$ is stronger, we may assume that $0<\epsilon<1/2$ and $\epsilon$ is irrational.
Let $C>0$ denote a constant depending only on $(u, p), R', R, k, l, \mu, \epsilon$, which may vary from line to line. Set $R''=R'/2$. 

Applying Lemma \ref{lemL_1'} on compact sub-cylinders of $\Omega_{R}$ for the estimates near $\{x'=0\}$,  and using the smoothness of solutions away from $\{x'=0\}$, we have $(u, p)\in C^{\infty}(\Omega_{R}\setminus\{x'=0\})$.  
Since $C$ depends on $p$, the constant $c_p$ in (\ref{eqL_1_1'}) can be absorbed into the bound of $p$. 
 Together with (\ref{eqE_0_4}), for all $k, l\in \N$,  we obtain
	 \begin{equation}\label{eqL_2_2'}
	\begin{split}
	 &   |\nabla_{x'}^k\partial_3^lu|\le C\rho^{-\mu-k}, \quad |\nabla^k_{x'} \partial_3^l p|\le C\rho^{-\mu-k-1}, \quad %
	 \textrm{ on }\Gamma_{R'}.  
	  	   \end{split}
	\end{equation}
	
	\medskip
	
	\noindent\textbf{Step 1.} We extract the leading order terms $p_{-1}$, $u_{-1}'$ and $u_0^3$.  Under the hypotheses of Proposition \ref{prop3_L}, with the above notations, we establish the following three lemmas.

\begin{lem}\label{lemL_2}
 There exist $(-2)$-homogeneous functions  $p_{-1}, r_{-1}\in C^{\infty}(\Omega_{R}\setminus\{x'=0\})$, such that 
 \[
   p=p_{-1}+r_{-1} \textrm{ on }\Gamma_R,\ \textrm{ where }p_{-1}=\rho^{-1}(c_{-1}e^{i\phi}+\bar{c}_{-1}e^{-i\phi})
 \]
  for some constant $c_{-1}\in \C$, and 
 for any $k, l\in \N$,  %
	\begin{equation}\label{eqL_2_1'}
\begin{split}
 |\nabla^k_{x'} \partial_3^l r_{-1}|\le C\rho^{-2\mu-k} \textrm{ on }\Gamma_{R'}.  %
\end{split}
\end{equation}
\end{lem}
 \begin{proof}
	Taking the divergence of the first line in (\ref{NS}) and using $\dive u=0$, we have 
	\begin{equation}\label{eqL_2_p_1'}
	-\Delta' p=\partial_3^2p+\dive (u\cdot \nabla u)=:g_{-1}^p \quad \textrm{ on }\Gamma_{R}. 
	\end{equation}
	Recall $W=u\cdot \nabla u=W'+W_3e_3$, where $W'=u\cdot \nabla u'$ and $W_3=u\cdot \nabla u^3$.  By (\ref{eqL_2_2'}) and Leibniz rule, for every $k, l\in \N$, 
	\begin{equation}\label{eqL_2_p_w}
  |\nabla^k_{x'}\partial_3^lW| \le C\rho^{-2\mu-k-1}  %
   \ \textrm{ on }\Gamma_{R'}.
\end{equation}
		By this and  (\ref{eqL_2_2'}) for the estimate of $\nabla_{x'}^k\partial^2_3p$, for every $k\in \N$, we have 
		\[
		|\nabla_{x'}^kg_{-1}^p|\le C(|\nabla_{x'}^k\partial^2_3p|+|\nabla_{x'}^{k+1}W'|+|\nabla_{x'}^k\partial_3W^3|) %
		\le C\rho^{-2\mu-k-2}, \quad %
		\textrm{ on }\Gamma_{R'}. 
		\]
	 By  (\ref{eqL_2_2'}), $p=O(\rho^{-\mu-1})$. Since $-2<-\mu-1<-2\mu$, and $-2\mu-2\notin\Z$,  %
	 applying Corollary \ref{corP_1} %
	  with $\mu$ replaced by $-2\mu-2$ and $\beta$ replaced by $-\mu-1$, there exists $\tilde{r}_{-1}(x')\in C^{\infty}(D_{R'}\setminus\{0\})$, such that 
	 \[
	   -\Delta' \tilde{r}_{-1}(x')=g_{-1}^p(x', 1), \ \textrm{ in }D_{R'}\setminus\{0\}, 
	 \]
	 and for every $k\in\N$, 
	 \be\label{eqL_2_p_2}
	 |\nabla^k_{x'}\tilde{r}_{-1}|\le C\rho^{-2\mu-k}, \ %
	\textrm{ in } D_{R''}\setminus\{0\}.
	 \ee
	Moreover, since $\lceil-\mu-1\rceil=-1$, there exist constants $C_0, D_0\in \R$, %
	$c_{-1}\in \C$, and a harmonic function $\xi_0=O(\rho)$ in $D_{R'}$ satisfying $\xi_0(0)=0$, such that 
	\[%
	p(x', 1)=\tilde{r}_{-1}+C_0\ln \rho+D_0+\rho^{-1}(c_{-1}e^{i\phi}+\bar{c}_{-1}e^{-i\phi})+\xi_0(x'), \quad x'\in D_{R'}\setminus\{0\}. %
	 \]
	Let 
	 \[
	    p_{-1}:=\rho^{-1}(c_{-1}e^{i\phi}+\bar{c}_{-1}e^{-i\phi}), \quad r_{-1}:=p-p_{-1}, %
	    \quad x\in \Gamma_{R}, 
	 \]
	 and extend them to be $(-2)$-homogeneous in  $\Omega_{R}\setminus\{x'=0\}$. 
	 Then $p_{-1}, r_{-1}\in C^{\infty}(\Omega_{R}\setminus\{x'=0\})$. 
	 By the fact that $r_{-1}=C_0\ln \rho+D_0+\tilde{r}_{-1}+\xi_0$ in $\Gamma_{R'}$, (\ref{eqL_2_p_2}), the smoothness of $\xi_0=O(\rho)$ in $D_{R'}$, and (\ref{eqE_0_4}),  we have $|\nabla^k_{x'} \partial_3^l r_{-1}|\le C\rho^{-2\mu-k}$ on $\Gamma_{R''}$ for any $k, l\in \N$. Since $r_{-1}$ is smooth in $\{R''\le \rho\le R'\}$, the same estimate holds in $\Gamma_{R'}\setminus\Gamma_{R''}$. %
	 So (\ref{eqL_2_1'}) is proved.
	 \end{proof}

\begin{lem}\label{lemL_4}
There exist $(-1)$-homogeneous vector fields $u_{-1}', h'_{-1}\in C^{\infty}(\Omega_{R}\setminus\{x'=0\})$, such that 
$u'=u_{-1}'+h_{-1}'$ on $\Gamma_R$, where,  for $j=\rho, \phi$,
\be\label{eqL_4_4}
  u_{-1}^j=a^{j}_{-1}(t)e^{i\phi}+\overline{a^j_{-1}}(t)e^{-i\phi}, \ a_{-1}^{\rho}=\alpha_{-1}t+b_{-1}+\frac{1}{4}c_{-1},  \ a_{-1}^{\phi}=i(\alpha_{-1}t+b_{-1}-\frac{1}{4}c_{-1}), 
\ee
  for some constants $\alpha_{-1}, b_{-1}\in \C$, and 
 for all $k, l\in\N$, 
\[%
 |\nabla^k_{x'}\partial_3^l h'_{-1}|\le C\rho^{-2\mu+1-k} 
\  \textrm{ on }\Gamma_{R'}.  %
 \]
\end{lem}
\begin{proof}
Write the equation for $u'$ in (\ref{NS}) as  %
	\begin{equation}\label{eqL_4_u} %
	  \Delta' u'=-\partial_3^2u'+u\cdot \nabla u'+\nabla' p, \quad \textrm{ on }\Gamma_{R}. %
	\end{equation}
By the expression of $p_{-1}$ in Lemma \ref{lemL_2}, 
\[
  \nabla' p_{-1}=-\rho^{-2}(c_{-1}e^{i\phi}+\bar{c}_{-1}e^{-i\phi})e_{\rho}+i\rho^{-2}(c_{-1}e^{i\phi}-\bar{c}_{-1}e^{-i\phi})e_{\phi}.
\]
	Let  $w_{-1}'=w_{-1}^{\rho}e_{\rho}+w_{-1}^{\phi}e_{\phi}$, where
	\[
	  \begin{split}
	    & w^{\rho}_{-1}=\frac{1}{4}(c_{-1}e^{i\phi}+\bar{c}_{-1}e^{-i\phi}), \quad %
	     w^{\phi}_{-1}=-\frac{i}{4}(c_{-1}e^{i\phi}-\bar{c}_{-1}e^{-i\phi}). %
	  \end{split}
	\]
	Using (\ref{eqE_8}), it can be verified that %
	\[
	  \Delta' w'_{-1}=\nabla' p_{-1}.
	\]
	 Subtracting the above from (\ref{eqL_4_u}) gives the resulting equations in Cartesian coordinates %
	\[
	   \Delta' (u^{j}-w_{-1}^j)=-\partial_3^2u^{j}+u\cdot \nabla u^{j}+\partial_j r_{-1}=:g_{-1}^j, \quad j=1, 2, \textrm{ on }\Gamma_{R}.
	\]
	By  (\ref{eqL_2_2'}), (\ref{eqL_2_1'}), and (\ref{eqL_2_p_w}), for every $k\in \N$, 
	\[
	|\nabla_{x'}^kg^j_{-1}|\le C\rho^{-2\mu-k-1}, \quad  \textrm{ on }\Gamma_{R'}. 
	\]
	Since $u^{j}-w_{-1}^j=O(\rho^{-\mu})$ on $\Gamma_{R'}$, $-1<-\mu<1-2\mu$ and $-2\mu-1\notin\Z$,  %
	by Corollary \ref{corP_1} with $\mu$ replaced by $-2\mu-1$ and $\beta=-\mu$, there exists $\tilde{w}_{-1}^j\in C^{\infty}(D_{R'}\setminus\{0\})$, such that 
	\[
	  \Delta'\tilde{w}_{-1}^j(x')=g^j_{-1}(x', 1), \ \textrm{ in }D_{R'}\setminus\{0\},
	\]
	and for every $k\in \N$, 
	\be\label{eqL_4_5}
	\ |\nabla^k_{x'}\tilde{w}_{-1}^j|\le C\rho^{-2\mu+1-k},\quad %
	\textrm{ in } D_{R''}\setminus\{0\}.
	\ee
	Moreover, since $\lceil-\mu\rceil=0$, there exist constants $a_0^j, b_0^j\in \R$ and harmonic functions $v_0^j$ in $D_{R'}$ satisfying $v_0^j(0)=0$, %
	such that 
	\begin{equation*}%
	u^{j}-w_{-1}^j=a_0^jt+b_0^j+\tilde{w}^j_{-1}+v_0^j(x'), \quad \textrm{ on }\Gamma_{R'}. %
	\end{equation*}
		Let %
	\[
	    u_{-1}^j:=a_0^jt+b_0^j+w_{-1}^j,  \quad h^j_{-1}:=u^j-u_{-1}^j, %
	    \quad j=1, 2,\  \textrm{ on }\Gamma_{R},%
	\]
	and extend them  as $(-1)$-homogeneous functions in $\Omega_{R}\setminus\{x'=0\}$. 
	Then $u^{j}_{-1}, h_{-1}^j\in C^{\infty}(\Omega_{R}\setminus\{x'=0\})$. 
	Since $a_0^jt+b_0^j$ is harmonic for $\rho>0$, we have
	\be\label{eqL_4_6}
	   \Delta' u'_{-1}=\nabla'p_{-1}.
	\ee
	Using  (\ref{eqL_3_12}), we write the cylindrical components of $u_{-1}'$ as %
	$
	  u_{-1}^j=a_{-1}^j(t)e^{i\phi}+\bar{a}_{-1}^j(t)e^{-i\phi}, 
	$ for $j=\rho, \phi$, where $a_{-1}^j$ are given in (\ref{eqL_4_4}), with  $\alpha_{-1}=(a_0^1-ia_0^2)/2$ and $b_{-1}=(b_0^1-ib_0^2)/2$.
	 
	  On $\Gamma_{R'}$, $h'_{-1}=\tilde{w}_{-1}'+v_0'$. Since $v_0^j$ is smooth, harmonic and $v_0^j(0)=0$, we have $|\nabla_{x'}^kv_0^j|\le C\rho^{1-k}$ in $D_{R''}\setminus\{0\}$. By this, (\ref{eqL_4_5}),
	   and (\ref{eqE_0_4}), we have $|\nabla^k_{x'}\partial_3^lh'_{-1}|\le C\rho^{-2\mu+1-k}$ on $\Gamma_{R''}$ for all $k, l\in \N$. Since $h'_{-1}$ is smooth in $\{R''\le \rho\le R'\}$, the same estimate holds in $\Gamma_{R'}\setminus\Gamma_{R''}$. 	  %
	\end{proof}

\begin{lem}\label{lemL_3}
 There exist $(-1)$-homogeneous functions $u_0^3, h^3_{0}\in C^{\infty}(\Omega_{R}\setminus\{x'=0\})$, such that %
 \[
   u^3 =u_0^3+h_0^3 \textrm{ on }\Gamma_R,\ \textrm{ where } u_0^3=\alpha_0^3t+b_{00}^3,
 \]
  for some constants $\alpha_0^3, b_{00}^3\in\R$, and  for any $k, l\in \N$,
	 \begin{equation*}%
 |\nabla^k_{x'}\partial_{3}^l h^3_{0}|\le C\rho^{-2\mu+1-k} 
  \textrm{ on }\Gamma_{R'}. 
\end{equation*}
\end{lem}
\begin{proof}
Write the  equation for $u^3$ in (\ref{NS}) as %
	\[%
	  \Delta' u^3=-\partial_3^2u^3+u\cdot \nabla u^3+\partial_3 p=:g^3_{-1} \quad \textrm{ on }\Gamma_{R}.
	\]
	By  (\ref{eqL_2_2'}) and (\ref{eqL_2_p_w}), for all $k\in \N$, we have 
	\[
	|\nabla_{x'}^kg^3_{-1}|\le C\rho^{-2\mu-k-1}, \quad \textrm{ on }\Gamma_{R'}. %
	\]
	 Since $u^3=O(\rho^{-\mu})$, $-1<-\mu<1-2\mu$, and $-2\mu-1\notin\Z$ for irrational $\mu$,  
	 by Corollary \ref{corP_1} with $\mu$ replaced by $-2\mu-1$ and $\beta=-\mu$, there exists $\tilde{w}_{-1}^3\in C^{\infty}(D_{R'}\setminus\{0\})$, such that 
	 \[
	   \Delta'\tilde{w}_{-1}^3(x')=g^3_{-1}(x', 1)\textrm{ in }D_{R'}\setminus\{0\}, 
	 \]
	 and for every $k\in \N$, 
	\be\label{eqL_u3_w}
	|\nabla^k_{x'}\tilde{w}_{-1}^3|\le C\rho^{-2\mu+1-k}\textrm{ in }D_{R''}\setminus\{0\}. %
	\ee
	 Moreover, since $\lceil-\mu\rceil=0$,  there exist constants $\alpha_0^3, b_{00}^3\in \R$ and a harmonic function $v_0^3$ in $D_{R'}$ satisfying $v_0^3(0)=0$, such that  %
	\[%
	u^3=\alpha_0^3t+b_{00}^3+\tilde{w}^3_{-1}+v_0^3,\quad \textrm{ on }\Gamma_{R'}.  %
	\]
	Let %
	\[
	   u_0^3:=\alpha_0^3t+b_{00}^3, \quad h_0^3:=u^3-u_0^3, %
	   \quad \textrm{ on }\Gamma_{R}, 
	   	\]
	and extend them as $(-1)$-homogeneous functions in  $\Omega_{R}\setminus\{x'=0\}$. %
	Then $u^3_{0}, h_0^3\in C^{\infty}(\Omega_{R}\setminus\{x'=0\})$. 
	 Note $h_0^3=\tilde{w}^3_{-1}+v_0^3$ in $\Gamma_{R'}$.  Since $v_0^3$ is smooth, harmonic and $v_0^3(0)=0$, we have $|\nabla_{x'}^kv_0^3|\le C\rho^{1-k}$ in $D_{R''}\setminus\{0\}$.
	 By this, (\ref{eqL_u3_w}) and (\ref{eqE_0_4}), we have   $|\nabla^k_{x'}\partial_3^lh^3_{0}|\le C\rho^{-2\mu+1-k}$ on $\Gamma_{R''}$ for all $k, l\in \mathbb{N}$. Since $h_{0}^3$ is smooth in $\{R''\le \rho\le R'\}$, the same estimate holds in $\Gamma_{R'}\setminus\Gamma_{R''}$.  %
	\end{proof}
	
	\medskip

		\noindent \textbf{Step 2.} 
		Next, we prove $u=O(|\ln \rho|+1)$ on $\Gamma_{R'}$, and for any $k, l\in \N$ and $\epsilon>0$, %
		   \begin{equation}\label{eqL_6P_2}
		    |\nabla^k_{x'} \partial_3^l h'_{-1}|\le C\rho^{1-k-\epsilon}, \ |\nabla^k_{x'} \partial_{3}^lh^3_{0}|\le C\rho^{1-k-\epsilon}, \  |\nabla^k_{x'}\partial_3^l r_{-1}|\le C\rho^{-k-\epsilon}, \quad \textrm{ on }\Gamma_{R'}. %
		   \end{equation}
Consequently, %
\be\label{eqL_6_u_4}
  |\nabla_{x'}^k\partial_3^lu|\le C\rho^{-k-\epsilon}, \quad |\nabla^k_{x'}\partial_3^l p|\le C\rho^{-k-1},  \quad \textrm{ on }\Gamma_{R'}. %
\ee		
	By Lemma \ref{lemL_4} and Lemma \ref{lemL_3}, $u=O(|\ln \rho|+1)+O(\rho^{-2\mu+1})$ on $\Gamma_{R'}$. If $-2\mu+1\ge 0$, then $u=O(|\ln \rho|+1)$. Otherwise, $0<2\mu-1<1$ and $u=O(\rho^{-2\mu+1})$. 
	Applying Lemma \ref{lemL_1'} and repeating Step 1 %
	 with $2\mu-1$ in place of $\mu$, we obtain
	 $u=O(|\ln \rho|+1)+O(\rho^{-2(2\mu-1)+1})$ on $\Gamma_{R'}$. Let 
	 \[
	 B_0=\mu, \quad B_{n+1}=2B_n-1, \quad  n\ge 0.
	 \]
	 Using $B_{n+1}-1=2(B_n-1)$, we have 
	\[
	  B_n=1+2^n(\mu-1), \quad n\ge 0.
	\]
	Since $\mu<1$ and is irrational, we have $B_n$ is irrational and thus $2B_n\notin\Z$.  
	   For all $n\ge 0$ such that $0<B_n<1$, %
	   we apply Lemma \ref{lemL_1'} and repeat Step 1 with $B_n$ in place of $\mu$,  %
	    we have 
	    \[
	    u=O(|\ln \rho|+1)+O(\rho^{-B_{n+1}})
	    \]
	      on $\Gamma_{R'}$. 	      
	Since $\mu<1$, we have $B_n=1+2^n(\mu-1)\to -\infty$ as $n\to \infty$. There is a smallest integer $N\ge 1$ such that  $B_{N}<0$. Thus
	\[
	   u=O(|\ln \rho|+1)+O(\rho^{-B_N})=O(|\ln \rho|+1)=O(\rho^{-\eta}), \quad\forall \eta>0, \textrm{ on }\Gamma_{R'}. 
	\]
	For a given $\epsilon>0$, choose an irrational number $\eta\in (0, \epsilon/2)$. 
	Applying Lemma \ref{lemL_1'} and repeating Step  1%
	with $\eta$ in place of $\mu$, we obtain functions $p_{-1},r_{-1},u'_{-1},h'_{-1},u_0^3,h_0^3$ , such that 
	\[
	  |\nabla_{x'}^k\partial_3^l r_{-1}|\le C\rho^{-2\eta-k}, \quad |\nabla_{x'}^k\partial_3^l h_{-1}'|+|\nabla_{x'}^k\partial_3^l h_0^3|
\le C\rho^{1-2\eta-k}.
	\]
	Since $2\eta<\epsilon$, the above estimates imply \eqref{eqL_6P_2}. Note the coefficients in $p_{-1}, u_{-1}'$ and $u_0^3$ are independent of the choice of $\eta$ when it is sufficiently small. 
Finally, using the explicit forms of $p_{-1}, u_{-1}', u_0^3$, together with (\ref{eqE_0_4}) and \eqref{eqL_6P_2}, we obtain \eqref{eqL_6_u_4}. 
	
	\medskip
	
	\noindent \textbf{Step 3.} Set $u_{-1}^3:=0$. %
We show that $\dive u_{-1}=0$ and $a_{-1}^{\rho}, a_{-1}^{\phi}$ are given by (\ref{eqpropL_3}). 

Substitute the decomposition of $u'$ and $u^3$ in Lemma \ref{lemL_4} and Lemma \ref{lemL_3} into $\dive u=0$ on $\Gamma_{R}$, by (\ref{eqE_7}) and the expressions of $u_{-1}$ and $u_0^3$, we have, on $\Gamma_R$, that  %
	 \[
	   \begin{split}
	 & 0= \dive u  %
	 =\dive' u_{-1}'+\dive' h_{-1}'-\partial_{\rho}(\rho (u_0^3+h_0^3))\\
	   &=\frac{1}{\rho}(\partial_ta_{-1}^{\rho}+a_{-1}^{\rho}+ia^{\phi}_{-1})e^{i\phi}+\frac{1}{\rho}(\partial_t\bar{a}_{-1}^{\rho}+\bar{a}_{-1}^{\rho}-i\bar{a}^{\phi}_{-1})e^{-i\phi}+\dive' h_{-1}'\\
	   & -(\alpha_0^3+b_{00}^3+\alpha_0^3 t)-\partial_{\rho}(\rho h_0^3). %
	   \end{split}
	 \]
	 By %
	 (\ref{eqL_6P_2}), we have $\dive' h'_{-1}=O(\rho^{-\epsilon})$ and $\partial_{\rho}(\rho h_0^3)=O(\rho^{1-\epsilon})$ on $\Gamma_{R'}$ for any $\epsilon>0$. So  the above implies $\partial_t(a_{-1}^{\rho})+a_{-1}^{\rho}+ia^{\phi}_{-1}=O(\rho^{1-\epsilon})$ on $\Gamma_{R'}$. Since $a_{-1}^{\rho}$ and $a^{\phi}_{-1}$ are polynomials of $t=\ln\rho$, we must have%
	 \be\label{eqL_D_1}
	   \partial_ta_{-1}^{\rho}+a_{-1}^{\rho}+ia^{\phi}_{-1}=0. %
	 \ee
	 Substituting (\ref{eqL_4_4}) into the above identity gives $\alpha_{-1}=-\frac{1}{2}c_{-1}$. %
	 This implies $a_{-1}^{\rho}, a_{-1}^{\phi}$ are given by (\ref{eqpropL_3}), and $\dive u_{-1}=0$ as a consequence.

\medskip

\noindent\textbf{Step 4.} We further extract the next order terms $p_0$ and $u_0'$.

\begin{lem}\label{lemL_5}
 There exist  $c_0, d_0\in \R$ and $(-2)$-homogeneous functions $p_0, r_0\in C^{\infty}(\Omega_{R}\setminus\{x'=0\})$, such that 
\[
  p=p_{-1}+p_0+r_0,  \ \textrm{ where } p_0=c_0t+d_0+\frac{1}{4}(c_{-1}^2e^{2i\phi}+\overline{c_{-1}}^2e^{-2i\phi}) \textrm{ on }\Gamma_R, 
\]
and, for any $k, l\in \N$ and $\epsilon>0$, 
	\begin{equation}\label{eqL_5_1}
\begin{split}
 |\nabla^k_{x'} \partial_3^lr_{0}|\le C\rho^{1-k-\epsilon}\textrm{ on }\Gamma_{R'}. 
\end{split}
\end{equation}
Moreover, 
\begin{equation}\label{eqL_5_2}
   -\Delta'p_0=\dive (u_{-1}\cdot\nabla u_{-1}),  \quad \textrm{ on }\Gamma_R. %
\end{equation}
\end{lem}
\begin{proof}
    Denote $W_{-2}=u_{-1}\cdot \nabla u_{-1}$. We first solve $-\Delta' q_0=\dive W_{-2}$ on $\Gamma_{R}$ for some explicit solution $q_0$. Using $u_{-1}^3=0$, %
     (\ref{eqpropL_2}), (\ref{eqpropL_3}), and (\ref{eqE_6}), we have, for $x\in \Gamma_{R}$, that  %
	\begin{equation}\label{eqL_3_7}
	\begin{split}
	 & W_{-2}^{\rho}  =\frac{1}{\rho}((\frac{1}{2}c_{-1}^2t-c_{-1}b_{-1})e^{2i\phi}+(\frac{1}{2}\bar{c}_{-1}^2t-\bar{c}_{-1}\bar{b}_{-1})e^{-2i\phi}-\frac{1}{2}|c_{-1}|^2),\\
	  & W_{-2}^{\phi} =\frac{i}{\rho}(-\frac{1}{4}c_{-1}^2e^{2i\phi}+\frac{1}{4}\bar{c}_{-1}^2e^{-2i\phi}+(b_{-1}\bar{c}_{-1}-\bar{b}_{-1}c_{-1})), 
	  \end{split}
	\end{equation}
	\[
	  \begin{split}
	    \dive W_{-2} & =\frac{1}{\rho}\partial_{\rho}(\rho W^{\rho}_{-2})+\frac{1}{\rho}\partial_{\phi}W^{\phi}_{-2}
	     =\frac{1}{\rho^2}(c_{-1}^2e^{2i\phi}+\bar{c}_{-1}^2e^{-2i\phi}).
	  \end{split}
	\]
	Define
	\[
	  q_0: =\frac{1}{4}(c_{-1}^2e^{2i\phi}+\bar{c}_{-1}^2e^{-2i\phi}), \quad \tilde{r}_0=p-p_{-1}-q_0 
	  \quad \textrm{ on }\Gamma_{R}.
	\]
	It can be verified that 
	\[
	-\Delta' q_0=\dive W_{-2}, \quad \textrm{ on }\Gamma_{R}.
	\]
	 By this,  (\ref{eqL_2_p_1'}), and the fact that $\Delta' p_{-1}=0$, we have 
\[
   -\Delta'\tilde{r}_0=\partial_3^2p+\dive (W- W_{-2})=:g_0^p, \quad  \textrm{ on }\Gamma_{R}. %
   \]
Set $I_0=W-W_{-2}$. Note $u_{-1}^3=0$, we have %
\[
I_0'=u'\cdot\nabla'h_{-1}'+h_{-1}'\cdot \nabla' u_{-1}'+u^3\partial_3u', \quad I_0^3=u\cdot\nabla u^3=u'\cdot\nabla'u^3+u^3\partial_3u^3.
\] 
Note $I_0$ is $(-3)$-homogeneous. By (\ref{eqL_6P_2}) with $\epsilon$ replaced by $\epsilon/2$, the explicit form of $u'_{-1}$,  (\ref{eqL_6_u_4}),  and (\ref{eqE_0_4}), we have, for every  $k, l\in \N$ and $\epsilon>0$, %
\begin{equation}\label{eqL_3_14}
 |\nabla^k_{x'}\partial_3^lI_0'| \le C\rho^{-k-\epsilon},\quad  |\nabla^k_{x'}\partial_3^lI_0^3|\le C\rho^{-k-1-\epsilon}, \quad \textrm{ on }\Gamma_{R'}. 
\end{equation}
By this and (\ref{eqL_6_u_4}), we have %
\begin{equation*}%
|\nabla_{x'}^kg_0^p|\le C(|\nabla_{x'}^k\partial^2_3p|+|\nabla^{k+1}_{x'}I_0'|+|\nabla_{x'}^{k}\partial_3I_0^3|)\le C\rho^{-k-1-\epsilon}, \quad \textrm{ on }\Gamma_{R'}. 
\end{equation*}
 Since $\tilde{r}_0=r_{-1}-q_0=O(\rho^{-\epsilon})$, $-\epsilon\le 1-\epsilon$,  and $-1-\epsilon\notin\Z$,  %
  by Corollary \ref{corP_1} with $\mu=-1-\epsilon$ and $\beta=-\epsilon$, there exists $\hat{r}_0\in C^{\infty}(D_{R'}\setminus\{0\})$, such that 
  \[
     -\Delta'\hat{r}_0(x')=g_0^p(x', 1)\quad \textrm{ in }D_{R'}\setminus\{0\},
  \]
  and for any $k\in \N$, %
  \be\label{eqL_5_3}
    |\nabla^k_{x'}\hat{r}_0|\le C\rho^{1-k-\epsilon} \textrm{ in }D_{R''}\setminus\{0\}. %
  \ee %
 Moreover, since $\lceil-\epsilon\rceil =0$, there exist  $c_0, d_0\in \R$ and a harmonic function $\xi_0=O(\rho)$ in $D_{R'}$, %
  such that 
\[
   \tilde{r}_0=c_0t+d_0+\hat{r}_0+\xi_0(x'), \quad \textrm{ on }\Gamma_{R'}.   
   \]
Let
\begin{equation}\label{eqL_3_9}
\begin{split}
  &  p_0:=q_0+c_0t+d_0=\frac{1}{4}(c_{-1}^2e^{2i\phi}+\bar{c}_{-1}^2e^{-2i\phi})+c_0t+d_0, \quad r_0:=p-p_{-1}-p_0, %
   \quad \textrm{ on }\Gamma_{R},  %
   \end{split}
\end{equation}
and extend them as $(-2)$-homogeneous functions in $\Omega_{R}\setminus\{x'=0\}$. 
Then $p_{0}, r_0\in C^{\infty}(\Omega_{R}\setminus\{x'=0\})$ and (\ref{eqL_5_2}) holds. %
By (\ref{eqL_5_3}), the fact that $r_0=\hat{r}_0+\xi_0$ on $\Gamma_{R'}$, and (\ref{eqE_0_4}), we have $|\nabla^k_{x'}\partial_3^l r_0|\le C\rho^{1-k-\epsilon}$ in $\Gamma_{R''}$. Since $r_0$ is smooth in $\{R''\le \rho\le R'\}$, the same estimate holds in $\Gamma_{R'}\setminus\Gamma_{R''}$. %
So  (\ref{eqL_5_1}) holds. 
\end{proof}

\begin{lem}\label{lemL_6}
There exist $(-1)$-homogeneous vector fields 
  $u'_0, h'_{0}\in C^{\infty}(\Omega_{R}\setminus\{x'=0\})$, such that 
  \[
    u'=u'_{-1}+u'_{0}+h'_0, \ \textrm{ where }u^{j}_0=\rho(a_{00}^j(t)+a^j_{20}(t)e^{2i\phi}+\bar{a}^j_{20}(t)e^{-2i\phi}), \ j=\rho, \phi, \textrm{ on }\Gamma_{R},
  \] 
  with $a_{00}^j(t), a^j_{20}(t)$ given by (\ref{eqpropL_3}), 
  and for any $k, l\in \N$ and $\epsilon>0$, 
\begin{equation}\label{eqL_7_1}
|\nabla^k_{x'}\partial_3^l h'_{0}|\le C\rho^{2-k-\epsilon}\   \textrm{ on }\Gamma_{R'}. %
\end{equation}
Moreover, %
\begin{equation}\label{eqL_7_2}
\Delta' u_{0}'=u_{-1}\cdot\nabla u_{-1}'+\nabla' p_{0} \quad \textrm{ on }\Gamma_R. %
\end{equation}
\end{lem}
\begin{proof}
We first construct an explicit vector field $w_0'$ satisfying 
\begin{equation}\label{eqL_6_3}%
  \Delta' w_0'=u_{-1}\cdot\nabla u_{-1}'+\nabla_{x'}p_0=:f'_{-2}, \quad \textrm{ on }\Gamma_R.
\end{equation}
By (\ref{eqL_3_7}) and (\ref{eqL_3_9}), we have 
\[
\begin{split}
  & f_{-2}^{\rho} %
   =\rho^{-1}(A^{\rho}_{00}+A^{\rho}_{20}(t)e^{2i\phi}+\bar{A}^{\rho}_{20}(t)e^{-2i\phi}),\quad 
    f_{-2}^{\phi}  %
   =\rho^{-1}(A^{\phi}_{00}+A^{\phi}_{20}e^{2i\phi}+\bar{A}^{\phi}_{20}e^{-2i\phi}),
  \end{split}
\]
where
\[
   A^{\rho}_{00}=-\frac{1}{2}|c_{-1}|^2+c_0, \ A^{\rho}_{20}(t)=\frac{1}{2}c_{-1}^2t-c_{-1}b_{-1}, \ A^{\phi}_{00}=i(b_{-1}\bar{c}_{-1}-\bar{b}_{-1}c_{-1}), \ A^{\phi}_{20}=\frac{i}{4}c_{-1}^2.
\] 
Let %
\[
	  w_{0}^j=\rho(a_{w00}^j+a_{w20}^j(t)e^{2i\phi}+\overline{a_{w20}^j}(t)e^{-2i\phi}), \quad j=\rho, \phi,
	\]
	where 
	\[
	  a_{w00}^{\rho}=(-\frac{1}{4}|c_{-1}|^2+\frac{1}{2}c_0)t+b_{w00}^{\rho}, \quad a_{w00}^{\phi}=\frac{i}{2}(b_{-1}\bar{c}_{-1}-\bar{b}_{-1}c_{-1})t+b_{w00}^{\phi},
	\]
	for some constants $b_{w00}^\rho, b_{w00}^{\phi}\in \R$, and
	\[
	\begin{split}
	   & a_{w20}^{\rho}=\frac{1}{16}c_{-1}^2t^2+(-\frac{1}{32}c_{-1}^2-\frac{1}{4}c_{-1}b_{-1})t+b_{w20}^{\rho}, \ 
	    a_{w20}^{\phi}=\frac{i}{16}c_{-1}^2t^2+i(\frac{1}{32}c_{-1}^2-\frac{1}{4}c_{-1}b_{-1}) t+b_{w20}^{\phi}, 	   \end{split}
	\]
	for some constants $b_{w20}^{\rho}, b_{w20}^{\phi}\in\C$ satisfying 
	$
	  b_{w20}^{\rho}+ib_{w20}^{\phi}=\frac{1}{64}c_{-1}^2+\frac{1}{8}c_{-1}b_{-1}. 
	$ Then using (\ref{eqE_8}), it can be verified that $w_0'$ satisfies (\ref{eqL_6_3}). 
	
	Let $\tilde{h}'_0=u'-u_{-1}'-w_{0}'$. Subtracting (\ref{eqL_4_6}) %
	 and (\ref{eqL_6_3}) from (\ref{eqL_4_u}), we obtain 
	\[
	   \Delta' \tilde{h}_0'=-\partial_3^2u'+W'-W'_{-2}+\nabla_{x'}r_0=:g_0', \quad \textrm{ on }\Gamma_{R}.
	\]
By (\ref{eqL_6_u_4}),  (\ref{eqL_5_1}), and (\ref{eqL_3_14}), for all $k\in \N$ and $\epsilon>0$, we have 
\[
  |\nabla_{x'}^kg_0'|\le C\rho^{-k-\epsilon}, \quad %
  \textrm{ on }\Gamma_{R'}.
\]
Note $\tilde{h}'_0=h_{-1}'-w_{0}'=O(\rho^{1-\epsilon})$ %
 on $\Gamma_{R'}$. %
	Since $1-\epsilon\le 2-\epsilon$ and $-\epsilon\notin \mathbb{Z}$, by Corollary \ref{corP_1} with $\mu=-\epsilon$ and $\beta=1-\epsilon$, %
	there exist $\hat{h}_0^j(x')\in C^{\infty}(D_{R'}\setminus\{0\})$ such that 
	\[
	   \Delta' \hat{h}_0^j(x')=g_0^j(x', 1) \textrm{ in }D_{R'}\setminus\{0\},\quad j=1, 2,
	\]
	and for any $k\in \N$, %
	\be\label{eqL_7_3}
	  |\nabla_{x'}^k\hat{h}_0^j|\le C\rho^{2-k-\epsilon} \textrm{ in }D_{R''}\setminus\{0\}.  %
	\ee
	 Moreover, since $\lceil 1-\epsilon\rceil =1$, for each $j=1, 2$, there exists a harmonic function $\tilde{v}_0^j:=\sum_{m=1}^{\infty}|x'|^m(\alpha^j_me^{im\phi}+\bar{\alpha}^j_me^{-im\phi})$, with $\alpha_m^j\in \C$,  such that 
	\[
	    \tilde{h}_0^j(x', 1)=\hat{h}_0^j(x') +\tilde{v}_0^j, \quad \textrm{ in } D_{R'}\setminus\{0\}. %
	\]
	Since $\hat h_0^j=o(\rho)$, the coefficients $\alpha_1^j$ are uniquely determined by $\tilde h_0^j$.
	Let $ \alpha_m'=\alpha_m^1e_1+\alpha_m^2e_2$ for $m\ge 1$. Set 
	\[
	  v_0'= \rho(\alpha_1'e^{i\phi}+\bar{\alpha}_1'e^{-i\phi}), \quad 
	  u_0'=w_0'+v_0', \quad h_{0}'=\tilde{h}_0'-v_0' %
	  \quad \textrm{ on }\Gamma_R. 
	\]
	Then $u'=u_{-1}'+w_0'+\tilde{h}_0'=u_{-1}'+u_0'+h_{0}'$ on $\Gamma_R$. 
	Extend $u_0'$ and $h_0'$ as $(-1)$-homogeneous vector fields in $\Omega_{R}\setminus\{x'=0\}$. %
	Then $u_{0}', h_0'\in C^{\infty}(\Omega_{R}\setminus\{x'=0\})$. Since $v'_0$ is harmonic, (\ref{eqL_7_2}) follows from (\ref{eqL_6_3}). 
	Note $h_0'=\hat{h}_0'+\sum_{m=2}^{\infty}|x'|^m(\alpha'_me^{im\phi}+\bar{\alpha}'_me^{-im\phi})$ on $\Gamma_{R'}$. 
	   By (\ref{eqL_7_3}) and (\ref{eqE_0_4}), we have $|\nabla^k_{x'}\partial_3^lh'_0|\le C\rho^{2-k-\epsilon}$ on $\Gamma_{R''}$. Since $h_0'$ is smooth on $\{R''\le \rho\le R'\}$, 
	   the same estimate also holds on $\Gamma_{R'}\setminus \Gamma_{R''}$.  So (\ref{eqL_7_1}) is proved.

	Using (\ref{eqL_3_12}), we write $v_0'$ in cylindrical coordinates as
	\[
	   v_0^{\rho}=\rho(\alpha_{00}^{\rho}+\alpha_{20}^{\rho}e^{2i\phi}+\bar{\alpha}_{20}^{\rho}e^{-2i\phi}), \quad v_0^{\phi}=\rho(\alpha_{00}^{\phi}+\alpha_{20}^{\phi}e^{2i\phi}+\bar{\alpha}_{20}^{\phi}e^{-2i\phi})
	\]
	for some constants $\alpha_{00}^{\rho}, \alpha_{00}^{\phi}\in \R$ and  $\alpha_{20}^{\rho}, \alpha_{20}^{\phi}\in \C$. %
	 So $u_0'=w_0'+v_0'$ has the form %
	 (\ref{eqpropL_2}) with coefficients given by (\ref{eqpropL_3}), where $b_{n0}^j=b_{wn0}^j+\alpha_{n0}^j$, for $n=0, 2$ and $j=\rho, \phi$. 
\end{proof}

	\noindent\textbf{Step 5.} Set $u_0=u_0'+u_0^3e_3$ and $h_0=h_0'+h_0^3e_3$. 
 We show that $\dive u_0=0$ and (\ref{eqpropL_4}) holds. 
	
	 	 Substituting $u=u_{-1}+u_0+h_0$ into $\dive u=0$, using the result  $\dive u_{-1}=0$ from Step 3, we have 
	\[
	\dive u=\dive u_0+\dive h_0=0. 
	\]
By the expression of $u_0$ in (\ref{eqpropL_2}), we have %
	\begin{equation*}%
	\begin{split}
	  \dive u_0 %
	  & =(\partial_ta_{00}^{\rho}+2a_{00}^{\rho}-\partial_ta_{00}^3-a_{00}^3)+(\partial_ta_{20}^{\rho}+2a_{20}^{\rho}+2ia_{20}^{\phi})e^{2i\phi}+(\partial_t\bar{a}_{20}^{\rho}+2\bar{a}_{20}^{\rho}-2i\bar{a}_{20}^{\phi})e^{-2i\phi},
	  \end{split}
	\end{equation*}
	By (\ref{eqL_6P_2}) and (\ref{eqL_7_1}), we have  $\dive h_0=O(\rho^{1-\epsilon})$ on $\Gamma_{R'}$. %
	As $a_{m0}^{j}$, $j=\rho, \phi, 3$ and $m=0, 2$, are polynomials of $t=\ln\rho$,  we have $\dive u_0$ is a polynomial in $t=\ln\rho$ and tends to zero as $\rho\to 0$. Thus $\dive u_0=0$. Consequently, 
	\be\label{eqL_D_2}
	   \partial_ta_{00}^{\rho}+2a_{00}^{\rho}-\partial_ta_{00}^3-a_{00}^3=0, \quad \partial_ta_{20}^{\rho}+2a_{20}^{\rho}+2ia_{20}^{\phi}=0.
	\ee
	By (\ref{eqpropL_3}), this gives (\ref{eqpropL_4}). 
	By Lemma \ref{lemL_3}--\ref{lemL_6},  
	we have (\ref{eqpropL_0_1}). 
	By equations (\ref{eqL_6P_2}), (\ref{eqL_5_1}), and (\ref{eqL_7_1}), we have (\ref{eqpropL_0_2}) and Proposition \ref{prop3_L} (ii) holds. 
	 The formulas obtained in Steps 1 and 4, together with (\ref{eqL_D_1}) and (\ref{eqL_D_2}), 
	 give (\ref{eqpropL_2})–(\ref{eqpropL_4}). Finally, $\Delta' p_{-1}=0$, $\Delta' u_0^3=0$ follow from the explicit formulas of $p_{-1}, u_0^3$. By Steps 3 and 5, we have $\dive u_{-1}=\dive u_0=0$. By this,  (\ref{eqL_4_6}), (\ref{eqL_5_2}) and (\ref{eqL_7_2}), we have  %
	 (\ref{eqpropL_1}). Hence (i) also holds.
	Proposition \ref{prop3_L} is proved. 
\qed

\begin{rmk}
In Proposition \ref{prop3_L}, the leading coefficients $c_{-1}, b_{-1}, c_0, d_0, b_{00}^{\rho}, b_{00}^{\phi}, b_{20}^{\rho}$ are determined by $(u, p)$ through the following limits on $\Gamma_R$.
  \be\label{eqpropL_5}
  \begin{split}
  & c_{-1}=\lim_{\rho\to 0^+}\avint_0^{2\pi}\rho pe^{-i\phi}d\phi, \quad b_{-1}=\lim_{\rho\to 0^+}\avint_0^{2\pi}(u^{\rho}e^{-i\phi}-\frac{1}{4}(1-2t)c_{-1})d\phi\\
  & c_0=\lim_{\rho\to 0^+}\avint_0^{2\pi}\rho\partial_{\rho}pd\phi, \quad d_0=\lim_{\rho\to 0^+}\avint_0^{2\pi}(p-c_0\ln\rho)d\phi, \\
  & b_{00}^{\rho}=\lim_{\rho\to 0^+}\avint_0^{2\pi} (\rho^{-1}u^{\rho}-(-\frac{1}{4}|c_{-1}|^2+\frac{1}{2}c_0)t)d\phi, \quad b_{00}^{\phi}=\lim_{\rho\to 0^+}\avint_0^{2\pi} (\rho^{-1}u^{\phi}-\frac{i}{2}(b_{-1}\bar{c}_{-1}-\bar{b}_{-1}c_{-1})t)d\phi,\\
  & b_{20}^{\rho}=\lim_{\rho\to 0^+}\avint_0^{2\pi} (\rho^{-1}u^{\rho}e^{-2i\phi}-\frac{1}{16}c_{-1}^2t^2+(\frac{1}{32}c_{-1}^2+\frac{1}{4}c_{-1}b_{-1})t)d\phi. 
  \end{split}
\ee
The remaining coefficients are determined by (\ref{eqpropL_4}). 
\end{rmk}

\subsection{Proof of Theorem \ref{thm1_1}} %

Let $0<R'<R$. By Proposition \ref{prop3_L}, we have $(u,p)\in C^\infty(\Omega_R\setminus\{x'=0\})$. 
For $n=-1, 0$, let $(u_n, p_n)$  be the functions given by Proposition \ref{prop3_L}, and define
\[
  h_{-1}:=u-u_{-1}, \quad r_{-1}:=p-p_{-1}, \quad h_0:=u-u_{-1}-u_0, \quad r_0:=p-p_{-1}-p_0.
\]
The formulas (\ref{eqpropL_2})–(\ref{eqpropL_4}), together with (\ref{eqpropL_1}), show that $(u_n,p_n)$, $n=-1,0$, satisfy \textbf{(P1)}. Proposition \ref{prop3_L}(ii) gives (\ref{eqthm1_1_2}) for $N=0$. Since
$
h_{-1}=u_0+h_0$ and $r_{-1}=p_0+r_0$, 
the explicit formulas for $(u_0,p_0)$ and Proposition \ref{prop3_L}(ii) also give (\ref{eqthm1_1_2}) for $N=-1$. Thus the induction assertions hold for $N=-1,0$. The uniqueness of these terms follows from (\ref{eqpropL_5}) and (\ref{eqpropL_4}).

Now we prove that the conclusion holds for all $N\ge -1$ by induction. %
Let $N\ge 0$, and suppose there exist unique $u_n, p_n\in C^{\infty}(\Omega_R\setminus\{x'=0\})$, $-1\le n\le N$, and $h_M, r_M\in C^{\infty}(\Omega_R\setminus\{x'=0\})$, $-1\le M\le N$, 
such that \textbf{\textup{(P1)}} holds for $-1\le n\le N$, (\ref{eq1_3}) holds for $-1\le n\le N-2$,  (\ref{eqthm1_1}) holds in $\Omega_{R}\setminus\{x'=0\}$  and  (\ref{eqthm1_1_2}) holds on $\Gamma_{R'}$ for every  $0<R'<R$ with $N$ replaced by $M$ there.  %
 We construct unique $u_{N+1}, p_{N+1}\in C^{\infty}(\Omega_R\setminus\{x'=0\})$, such that   \textbf{\textup{(P1)}} %
  holds with $n=N+1$, (\ref{eq1_3}) holds with $n=N-1$, and
 the remainders  $h_{N+1}=u-\sum_{n=-1}^{N+1}u_n$ and $r_{N+1}=p-\sum_{n=-1}^{N+1}p_n$ 
 satisfy 
  (\ref{eqthm1_1_2}) on $\Gamma_{R'}$ for every  $0<R'<R$ with $N$ replaced by $N+1$. %

Let $0<R'<R$ be fixed. Throughout the proof,  $k, l\in\N$ and $\epsilon>0$ are arbitrary and may vary from line to line. Since an estimate with a smaller positive $\epsilon$ is stronger, we may assume that $0<\epsilon<1/2$ and $\epsilon$ is irrational. Let $C>0$ denote a constant depending only on $(u, p), k, l, \epsilon, \mu, R', R, N$, which may vary from line to line.  Set $R''=R'/2$.

  \medskip
  
 \noindent\textbf{Step 1.}  Estimation of the nonlinear term. %

  Set 
     \[
     \begin{split}
     & U_N:=\sum_{n=-1}^{N} u_n, \quad h_N:=u-U_N, \quad P_N:=\sum_{n=-1}^{N}p_n, \quad r_N:=p-P_N.\\
     & W:=u\cdot \nabla u=(U_N+h_N)\cdot \nabla (U_N+h_N)=\sum_{n=-2}^{N-1}W_n+I, %
     \end{split}
     \]
     where for $-2\le n\le N-1$, %
\begin{equation*}%
   W_n:=\sum_{\substack{n_1+n_2=n\\ -1\le n_1, n_2\le n+1}}u_{n_1}\cdot \nabla u_{n_2}, \  
   I:=\sum_{\substack{n_1+n_2\ge  N\\  -1\le n_1, n_2\le N}}u_{n_1}\cdot \nabla u_{n_2}+U_N\cdot \nabla h_N+h_N\cdot \nabla U_N+h_N\cdot \nabla h_N. 
\end{equation*}
 \begin{lem}
    \begin{equation}\label{eqI_C}
|\nabla^k_{x'} \partial_{x_3}^l I'|\le C\rho^{N+1-k-\epsilon}, \ |\nabla^k_{x'}\partial_{x_3}^l I^3|\le C\rho^{N-k-\epsilon}, \ |\nabla^k_{x'}\partial_{x_3}^l \dive I|\le C\rho^{N-k-\epsilon}, \ x\in\Gamma_{R'}. 
\end{equation}
 \end{lem}
\begin{proof}
Since $I$ is $(-3)$-homogeneous, by  (\ref{eqE_0_4}) and the fact that $\dive I=\dive 'I'+\partial_3I^3$, we only need to prove the first two estimates with $l=0$ and arbitrary $k\in \N$. 
Decompose $I=I_1+I_2+I_3$, where
\[
  I_1=\sum_{\substack{n_1+n_2\ge  N\\ -1\le n_1, n_2\le N}}u_{n_1}\cdot \nabla u_{n_2}, \quad I_2=U_N\cdot \nabla h_N+h_N\cdot \nabla U_N, \quad I_3=h_N\cdot \nabla h_N. %
\]
By \textbf{(P1)} %
 and (\ref{eqE_0_4}),  for any $-1\le n\le N$, $k, l\in \N$ and $\epsilon>0$, we have  $|\nabla_{x'}^k\partial_3^lu_n'|\le C\rho^{n+1-k-\epsilon/2}$ and $|\nabla_{x'}^k\partial_3^lu_n^3|\le C\rho^{n-k-\epsilon/2}$  on $\Gamma_{R}$. By Leibniz's rule and the fact that $n_1+n_2\ge N$ in the summation $I_1$, we obtain %
\begin{equation*}%
  |\nabla_{x'}^kI_1'|\le C\rho^{N+1-k-\epsilon}, \quad |\nabla_{x'}^kI_1^3|\le C\rho^{N-k-\epsilon}, \quad %
    x\in\Gamma_{R'}.
\end{equation*}
 Next, by the definition of $U_N$,  \textbf{\textup{(P1)}} %
 for $-1\le n\le N$, the fact that $u_{-1}^3=0$, %
 and (\ref{eqE_0_4}), we have $|\nabla^k_{x'}\partial_3^lU_{N}|\le C\rho^{-k-\epsilon/2}$. By this and the induction hypothesis (\ref{eqthm1_1_2}) for $h_N$ with $\epsilon$ replaced by $\epsilon/2$, we have 
\begin{equation*}%
  |\nabla^{k}_{x'}  I_2'|\le C\rho^{N+1-k-\epsilon}, \quad |\nabla^{k}_{x'}  I_2^3|\le C\rho^{N-k-\epsilon}, \quad %
  x\in\Gamma_{R'}. 
\end{equation*}
Similarly, since $N\ge 0$, using (\ref{eqthm1_1_2}) for $h_N$  with $\epsilon$ replaced by $\epsilon/2$, we have 
\[
  |\nabla^{k}_{x'}  I_3'|\le C\rho^{2N+3-k-\epsilon}\le C\rho^{N+1-k-\epsilon}, \quad |\nabla^{k}_{x'}  I_3^3|\le C\rho^{2N+2-k-\epsilon}\le C\rho^{N-k-\epsilon},  \quad %
  x\in\Gamma_{R'}. 
\]
Combining the estimates of $I_1, I_2, I_3$, we have 
\[
  |\nabla^k_{x'} I'|\le C\rho^{N+1-k-\epsilon}, \quad |\nabla^k_{x'} I^3|\le C\rho^{N-k-\epsilon},  \quad %
  x\in\Gamma_{R'}. 
\]
Since $I$ is $(-3)$-homogeneous, by (\ref{eqE_0_4}) we have the first two estimates in (\ref{eqI_C}). Then %
\[
  |\nabla^k_{x'} \partial_3^l\dive I|\le C(|\nabla^{k+1}_{x'} \partial_3^lI'|+|\nabla^k_{x'} \partial_3^{l+1}I^3|)\le C\rho^{N-k-\epsilon},   \quad %
  x\in\Gamma_{R'}. 
\]
So (\ref{eqI_C}) is proved. %
\end{proof}

\noindent\textbf{Step 2. } Construction of $(u_{N+1}, p_{N+1})$ and estimates of $(h_{N+1}, r_{N+1})$. %
\begin{lem}\label{lemI_p}
There exists a unique $(-2)$-homogeneous function $p_{N+1}\in C^{\infty}(\Omega_R\setminus\{x'=0\})$ of the form (\ref{eq1_2}) with $n=N+1$, such that for every  $k, l\in \N$ and $\epsilon>0$, 
\[
  r_{N+1}:=p-P_N-p_{N+1}%
\]
satisfies %
\be\label{eqI_p_0}
  |\nabla^k_{x'}\partial_{x_3}^l r_{N+1}|\le C\rho^{N+2-k-\epsilon}, \quad \textrm{ on }\Gamma_{R'}.
\ee
\end{lem}
 \begin{proof}
Taking the divergence of (\ref{NS}), using $\dive u=0$, we obtain (\ref{eqL_2_p_1'}). 
By (\ref{eqpropL_1}), 
\begin{equation}\label{eqI_p_2}
   -\Delta' p_{-1}=0, \quad -\Delta' p_0=%
   \dive (u_{-1}\cdot \nabla u_{-1})=\dive W_{-2}=:f_{-2}^p.
\end{equation}
If $N\ge 1$, then by assumption, for each $-1\le n\le N-2$, the first equation of (\ref{eq1_3}) holds, i.e. 
\begin{equation}\label{eqI_p_3}
   -\Delta'p_{n+2}=\partial_3^2p_{n}+\dive W_n=f_n^p. 
\end{equation}
Applying Lemma \ref{lemA_p} with $n=N-1$ and $\gamma_{N+1}=0$ there, 
there exist unique polynomials $c_{m(N+1)}^q(t)$ 
 for $|m|\le N+3$, such that 
 \[
 q_{N+1}:=\rho^{N+1}\sum_{m=-N-3}^{N+3}c_{m(N+1)}^q(t)e^{im\phi}
 \]
  satisfies
\begin{equation}\label{eqI_p_4}
   -\Delta' q_{N+1}(x')%
   =f_{N-1}^p(x', 1), \quad c_{(N+1)(N+1)}^q(0)=0, \quad x'\in D_R\setminus\{0\}.
\end{equation}
Moreover,  %
  \begin{equation}\label{I_p_7}
  c^q_{(-m)(N+1)}=\overline{c^q_{m(N+1)}}, \quad  c^q_{(N+2)(N+1)}=0. 
   \end{equation}
 If $N=0$, take the sum of (\ref{eqI_p_2}) and (\ref{eqI_p_4}).  If $N\ge 1$, take the sum of (\ref{eqI_p_2}), (\ref{eqI_p_3}) for $-1\le n\le N-2$ and (\ref{eqI_p_4}). We have 
\begin{equation*}%
   -\Delta' (P_N+q_{N+1})=\sum_{n=-2}^{N-1}f_n^p%
   =\partial_3^2P_{N-1}+\dive (\sum_{n=-2}^{N-1}W_n), \quad \textrm{ on }\Gamma_R.
\end{equation*}
Let $R_N=r_N-q_{N+1}$, then $p=P_N+r_N=P_N+q_{N+1}+R_N$. %
Subtracting the above from (\ref{eqL_2_p_1'}), recall $I=W-\sum_{n=-2}^{N-1}W_n$, we have 
\[
   -\Delta' R_N=\partial_3^2r_{N-1}+\dive I=:g_N^p,  \quad \textrm{ on }\Gamma_R. %
\]
By the induction assumption (\ref{eqthm1_1_2}) for $r_{N-1}$ and (\ref{eqI_C}), for any $k\in\N$ and $\epsilon>0$, we have 
\[
|\nabla^k_{x'}g_N^p|\le C\rho^{N-k-\epsilon}, \quad \textrm{ on }\Gamma_{R'}. %
\]
 By the assumption that $r_N=O(\rho^{N+1-\epsilon})$ on $\Gamma_{R'}$ and the form of $q_{N+1}$, we have $R_N=r_N-q_{N+1}=O(\rho^{N+1-\epsilon})$ on $\Gamma_{R'}$. Since $N+1-\epsilon\le (N-\epsilon)+2$ and $N-\epsilon\notin\Z$ for irrational $\epsilon$,  %
 by Corollary \ref{corP_1} with $\mu=N-\epsilon$ and $\beta=N+1-\epsilon$, there exists $\tilde{R}_N(x')\in C^{\infty}(D_{R'}\setminus\{0\})$, such that 
 \[
   -\Delta'\tilde{R}_N(x')=g_N^p(x', 1)\textrm{ in }D_{R'}\setminus\{0\},
 \]
 and for every $k\in \N$, %
 \be\label{eqI_p_8}
 |\nabla^k_{x'}\tilde{R}_N|\le C\rho^{N+2-k-\epsilon} \textrm{ in } D_{R''}\setminus\{0\}. %
 \ee
Moreover, there exists a harmonic function $\tilde{\xi}_{N+1}=\sum_{m=N+1}^{\infty}|x'|^m(\gamma_me^{im\phi}+\bar{\gamma}_me^{-im\phi})$ in $D_{R'}\setminus\{0\}$, with coefficients $\gamma_m\in \C$, such that 
 $R_N=\tilde{R}_N+\tilde{\xi}_{N+1}$ on $\Gamma_{R'}$.
      For $x\in\Gamma_{R}$, define 
     \begin{equation*}%
       \xi_{N+1}:=\rho^{N+1}(\gamma_{N+1}e^{i(N+1)\phi}+\bar{\gamma}_{N+1}e^{-i(N+1)\phi}), \ p_{N+1}:=q_{N+1}+\xi_{N+1}, \ r_{N+1}:=p-P_N-p_{N+1}, %
     \end{equation*}
     and extend these functions to be $(-2)$-homogeneous in $\Omega_R\setminus\{x'=0\}$. 
     By (\ref{I_p_7}) and  the definition of $\xi_{N+1}$, $p_{N+1}$ is in the form (\ref{eq1_2}) and the coefficients $c_{m(N+1)}(t)$ satisfy (\ref{eq1_5}). 
     Since $\Delta'\xi_{N+1}=0$, by (\ref{eqI_p_4}), $p_{N+1}$ satisfies the first equation in (\ref{eq1_3}). %
     
     By the form of $p_{N+1}$, we have $p_{N+1}\in C^{\infty}(\Omega_R\setminus\{x'=0\})$. Since $(u, p)\in C^{\infty}(\Omega_R\setminus\{x'=0\})$, we also have $r_{N+1}=p-P_N-p_{N+1}\in C^{\infty}(\Omega_R\setminus\{x'=0\})$.
     Note $r_{N+1}=\tilde{R}_N+\tilde{\xi}_{N+1}-\xi_{N+1}$ and $|\nabla_{x'}^k(\tilde{\xi}_{N+1}-\xi_{N+1})|\le C\rho^{N+2-k}$ in $D_{R''}\setminus\{0\}$, by (\ref{eqI_p_8}) and (\ref{eqE_0_4}), we have (\ref{eqI_p_0}) on $\Gamma_{R''}$. 
     Since $r_{N+1}$ is smooth in $\Gamma_{(R'+R)/2}\setminus\Gamma_{R''/2}$, %
     (\ref{eqI_p_0}) also holds in $\Gamma_{R'}\setminus\Gamma_{R''}$. 
     
     Finally, suppose there is another $\hat{p}_{N+1}$ in the form (\ref{eq1_2}), such that $\hat{r}_{N+1}:=p-P_N-\hat{p}_{N+1}$ satisfies (\ref{eqI_p_0})
     with $\hat{\epsilon}$. Let $\eta=\max\{\epsilon, \hat{\epsilon}\}$, we have
       \[
       |\rho^{-N-1}(p_{N+1}-\hat{p}_{N+1})|=|\rho^{-N-1}(r_{N+1}-\hat{r}_{N+1})|\le C\rho^{1-\eta}.
       \]
       By the form of $p_{N+1}$ and $\hat{p}_{N+1}$ in (\ref{eq1_2}), for each fixed $\phi$, $\rho^{-N-1}(p_{N+1}-\hat{p}_{N+1})$ is a polynomial in $t=\ln\rho$. By the above, $\rho^{-N-1}(p_{N+1}-\hat{p}_{N+1})\to 0$ as $\rho\to 0$ on $\Gamma_{R'}$, thus %
         $p_{N+1}-\hat{p}_{N+1}=0$. The proof is finished.
     \end{proof}
  
\begin{lem}\label{lemI_4}
  There exists a unique $(-1)$-homogeneous vector-valued function $u_{N+1}\in C^{\infty}(\Omega_R\setminus\{x'=0\})$ of the form (\ref{eq1_2}) with $n=N+1$, such that  for every $k, l\in\N$ and $\epsilon>0$, 
\[
  h_{N+1}:=u-U_N-u_{N+1}
\]
satisfies %
\be\label{eqI_4_0}
   |\nabla^k_{x'}\partial_{x_3}^l h_{N+1}'|\le C\rho^{N+3-k-\epsilon}, %
   \quad |\nabla^k_{x'}\partial_{x_3}^l h_{N+1}^3|\le C\rho^{N+2-k-\epsilon}, \quad \textrm{ on }\Gamma_{R'}. 
\ee
\end{lem}
  \begin{proof}
  The proof is similar to that of Lemma \ref{lemI_p}. We write the first equation in (\ref{NS}) as 
\begin{equation}\label{eqI_4_1}
 \Delta' u=-\partial_3^2u+u\cdot \nabla u+\nabla p.
\end{equation}
By (\ref{eqpropL_1}), we have %
\begin{equation}\label{eqI_4_2}
\begin{split}
&  \Delta' u_{-1}'=\nabla' p_{-1}=:f_{-3}',\\ 
    &  \Delta'u_0'=u_{-1}\cdot \nabla u_{-1}'+\nabla' p_0=f_{-2}',\quad 
      \Delta' u_0^3=0.
     \end{split}
\end{equation}

By Lemma \ref{lemA_u'} and Lemma \ref{lemA_u3} with $n=N-1$ and $\alpha_{N+1}^1=\alpha_{N+1}^2=\alpha_{N+1}^3=0$, %
there exist unique polynomials $a_{m(N+1)}^{wj}$, $j=1, 2, 3$, such that the Cartesian components %
\[
 w_{N+1}^{j}:=\rho^{N+2}\sum_{m=-N-4}^{N+4}a^{wj}_{m(N+1)}(t)e^{im\phi},  (j=1, 2),
   w_{N+1}^3:=\rho^{N+1}\sum_{m=-N-1}^{N+1}a^{w3}_{m(N+1)}(t)e^{im\phi}
\]
 satisfy, for $x'\in D_R\setminus\{0\}$, 
\begin{equation}\label{eqI_4_4}
\left\{
\begin{split}
& \Delta' w_{N+1}'(x')= f_{N-1}'(x', 1), \quad a^{w1}_{(N+2)(N+1)}(0)=a^{w2}_{(N+2)(N+1)}(0)=0,\\%
  &  \Delta' w_{N+1}^3(x')%
  =f_{N-1}^3(x', 1), \quad a_{(N+1)(N+1)}^{w3}(0)=0.
   \end{split}
   \right.
\end{equation}
The corresponding cylindrical coefficients satisfy 
\be\label{eqI_d_1}
a_{(-m)(N+1)}^{wj}=\overline{a^{wj}_{m(N+1)}}, \quad a_{(N+2)(N+1)}^{wj}=0, \quad j=\rho, \phi, 3.
\ee %

For each $j=1, 2, 3$, taking the sum of the equations of $u_n^j$ in (\ref{eqI_4_2}) over $n=-1, 0$, the equation for $w_{N+1}^j$ in (\ref{eqI_4_4}), and, when $N\ge 1$, the equation of $u_{n+2}^j$ in (\ref{eq1_3}) for $-1\le n\le N-2$, we obtain %
\begin{equation}\label{eqI_4_5}
\left\{
\begin{split}
& \Delta' (U_N'+w_{N+1}')=\sum_{n=-3}^{N-1}f_n'=-\partial_3^2U_{N-1}'+\sum_{n=-2}^{N-1}W_n'+\nabla' P_{N+1}, \\%
& \Delta' (U_N^3+w_{N+1}^3)=\sum_{n=-1}^{N-1}f_n^3=-\partial_3^2U_{N-1}^3+\sum_{n=-2}^{N-1}W_n^3+\partial_3P_{N-1},  
     \end{split}
     \right.
     \quad \textrm{ on }\Gamma_R.
\end{equation}
Let $H_N:=u-U_N-w_{N+1}=h_N-w_{N+1}$. 
 Subtracting (\ref{eqI_4_5}) from (\ref{eqI_4_1}), we obtain 
\[
\left\{
\begin{split}
  &  \Delta' H_N'=-\partial_3^2h'_{N-1}%
  +I'+\nabla' r_{N+1}=:g_N', \\%
  & \Delta' H_N^3=-\partial_3^2h_{N-1}^3+I^3+\partial_3 r_{N-1}=:g_N^3. 
   \end{split}
   \right.\quad  \textrm{ on }\Gamma_R.
\]
By the induction assumption, Lemma \ref{lemI_p},  and (\ref{eqI_C}), %
 for every $k\in\N$ and $\epsilon>0$, we have 
\[
|\nabla^k_{x'}g_N'|\le C\rho^{N+1-k-\epsilon}, \quad |\nabla^k_{x'}g_N^3|\le C\rho^{N-k-\epsilon}, \quad \textrm{ on }\Gamma_{R'}. %
\] 
For $x\in \Gamma_{R'}$, by the induction assumption that $h_N'=O(\rho^{N+2-\epsilon})$ and $h_N^3=O(\rho^{N+1-\epsilon})$,  and the form of $w_{N+1}$, we have $H_N'=h_N'-w_{N+1}'=O(\rho^{N+2-\epsilon})$ and $H_N^3=h_N^3-w_{N+1}^3=O(\rho^{N+1-\epsilon})$. %
Note $N-\epsilon\notin\Z$ for irrational $\epsilon$. 
Applying Corollary \ref{corP_1} with $(\mu, \beta)=(N+1-\epsilon, N+2-\epsilon)$ for $j=1, 2$, and $(\mu, \beta)=(N-\epsilon, N+1-\epsilon)$ for $j=3$, 
 we obtain $\tilde{H}^j_N(x')\in C^{\infty}(D_{R'}\setminus\{0\})$ such that 
 \[
     \Delta' \tilde{H}_N^j(x')=g_N^j(x', 1), \quad x'\in D_{R'}\setminus\{0\},  \quad j=1, 2, 3, 
 \]
 and for every $k\in\N$, 
 \be\label{eqI_4_7}
 |\nabla^k_{x'}\tilde{H}'_N|\le C\rho^{N+3-k-\epsilon}, \quad |\nabla^k_{x'}\tilde{H}^3_N|\le C\rho^{N+2-k-\epsilon}, \quad x'\in D_{R''}\setminus\{0\}. %
 \ee
  Moreover, since $0<\epsilon<1/2$, %
    there exist harmonic functions  
  \[
  \tilde{v}_{N+1}^j=\sum_{m=N+2}^{\infty}|x'|^m(\alpha^j_me^{im\phi}+\bar{\alpha}^j_me^{-im\phi}), \ (j=1, 2), \ %
    \tilde{v}_{N+1}^3=\sum_{m=N+1}^{\infty}|x'|^m(\alpha^3_me^{im\phi}+\bar{\alpha}^3_me^{-im\phi})
  \]
   in $D_{R'}\setminus\{0\}$, with $\alpha^j_m\in \C$, such that $H_N^j=\tilde{H}^j_N+\tilde{v}_{N+1}^j$ on $\Gamma_{R'}$, $j=1, 2, 3$. 
       For $x\in\Gamma_R$, define 
     \[
     \begin{split}
      & v_{N+1}^j:=\rho^{N+2}(\alpha^j_{N+2}e^{i(N+2)\phi}+\bar{\alpha}^j_{N+2}e^{-i(N+2)\phi}),  \quad j=1, 2,\\
     & v_{N+1}^3:=\rho^{N+1}(\alpha^3_{N+1}e^{i(N+1)\phi}+\bar{\alpha}^3_{N+1}e^{-i(N+1)\phi}). 
       \end{split}
     \]
     Set
     \[
     u_{N+1}=w_{N+1}+v_{N+1}, \quad h_{N+1}=H_N-v_{N+1}
         \]
 and extend them to be $(-1)$-homogeneous in $\Omega_R\setminus\{x'=0\}$. 
     By (\ref{eqL_3_12}), %
     the cylindrical components $v_{N+1}^{\rho}, v_{N+1}^{\phi}$ 
     contain only terms of the form $\rho^{N+2}\alpha^j_{m(N+1)}e^{im\phi}$, $j=\rho, \phi$, for $m=\pm (N+1)$ and $m=\pm (N+3)$.  By this,  (\ref{eqI_d_1}),  the bounds $|m|\le N+3$ for $w_{N+1}^{\rho},w_{N+1}^{\phi}$ and $|m|\le N+1$ for $w_{N+1}^{3}$
      given by Lemma \ref{lemA_u'} and Lemma \ref{lemA_u3}, we have that $u_{N+1}$ is in the form (\ref{eq1_2}) with coefficients satisfying (\ref{eq1_5}) with $n=N+1$. %
   Since $\Delta'v_{N+1}=0$, (\ref{eqI_4_4}) implies that the second and third equations in (\ref{eq1_3}) hold with $n=N-1$. 
    
     By the expression of $u_{N+1}$, we have $u_{N+1}\in C^{\infty}(\Omega_R\setminus\{x'=0\})$. Since $(u, p)\in C^{\infty}(\Omega_R\setminus\{x'=0\})$, we also have $h_{N+1}=u-U_N-u_{N+1}\in C^{\infty}(\Omega_R\setminus\{x'=0\})$. 
     By the definitions of $v_{N+1}$ and $\tilde{v}_{N+1}$, we have %
     \[
     |\nabla_{x'}^k(\tilde{v}'_{N+1}-v'_{N+1})|\le C\rho^{N+3-k}, \quad |\nabla_{x'}^k(\tilde{v}^3_{N+1}-v^3_{N+1})|\le C\rho^{N+2-k}, \  \textrm{ in }D_{R''}\setminus\{0\}. 
     \] 
      Note $h_{N+1}=\tilde{H}_N+\tilde{v}_{N+1}-v_{N+1}$, by the above, %
      (\ref{eqI_4_7}) and (\ref{eqE_0_4}), we have (\ref{eqI_4_0}) on $\Gamma_{R''}$. 
       Since $h_{N+1}$ is smooth on $\Gamma_{(R'+R)/2}\setminus\Gamma_{R''/2}$, (\ref{eqI_4_0}) also holds in $\Gamma_{R'}\setminus\Gamma_{R''}$.
       
       Finally, suppose there is another $\hat{u}_{N+1}$ in the form (\ref{eq1_2}), such that $\hat{h}_{N+1}:=u-U_N-\hat{u}_{N+1}$ satisfies (\ref{eqI_4_0}) with $\hat{\epsilon}$. Let $\eta=\max\{\epsilon, \hat{\epsilon}\}$, we have
       \[
       \begin{split}
         & |\rho^{-N-2}(u'_{N+1}-\hat{u}'_{N+1})|=|\rho^{-N-2}(h'_{N+1}-\hat{h}'_{N+1})|\le C\rho^{1-\eta}, \\
         &  |\rho^{-N-1}(u^3_{N+1}-\hat{u}^3_{N+1})|=|\rho^{-N-1}(h^3_{N+1}-\hat{h}^3_{N+1})|\le C\rho^{1-\eta}.
         \end{split}
       \]
       By the form of $u_{N+1}$ and $\hat{u}_{N+1}$ in (\ref{eq1_2}), for each fixed $\phi$, both $\rho^{-N-2}(u'_{N+1}-\hat{u}'_{N+1})$ and $\rho^{-N-1}(u^3_{N+1}-\hat{u}^3_{N+1})$ are polynomials in $t=\ln\rho$. 
       The above implies these polynomials tend to zero as $\rho\to 0$ on $\Gamma_{R'}$. Thus $u_{N+1}-\hat{u}_{N+1}=0$. 
       The proof is finished.
       \end{proof}
 By Lemma \ref{lemI_p} and \ref{lemI_4}, Step 2 is proved.
  
\medskip

 \noindent\textbf{Step 3.} %
  Finally, %
    we show that $\dive u_{N+1}=0$. %
    
     Since $\dive u=0$ %
     and  $\dive u_n=0$ for $-1\le n\le N$, we have 
     \[
       0=\dive u=\dive U_N+\dive u_{N+1}+\dive h_{N+1}=\dive u_{N+1}+\dive h_{N+1}.
     \]
     By (\ref{eqI_4_0}), %
      $\dive h_{N+1}=\nabla_{x'}\cdot h_{N+1}'+\partial_3h_{N+1}^3=O(\rho^{N+2-\epsilon})$ on $\Gamma_{R'}$.  Since $u_{N+1}$ is in the form (\ref{eq1_2}), by (\ref{eqE_7}), there exist polynomials $D_m(t)$, $|m|\le N+3$, such that 
      \[
        \dive u_{N+1}=\rho^{N+1}\sum_{m=-N-3}^{N+3}D_m(t)e^{im\phi}, \quad \textrm{ on }\Gamma_R.
      \]
     Since $\dive u_{N+1}=-\dive h_{N+1}=O(\rho^{N+2-\epsilon})$, it  follows that $|D_m(t)|\le C\rho^{1-\epsilon}$ for all $|m|\le N+3$. So $D_m(t)$ is a polynomial of $t=\ln\rho$ and tends to zero as $\rho\to 0$, which implies $D_m(t)=0$ for all $m$. Thus $\dive u_{N+1}=0$ on $\Gamma_R$. By homogeneity, we have $\dive u_{N+1}=0$ on $\Omega_R\setminus\{x'=0\}$. The proof is finished. 
      \qed

\begin{rmk}
The divergence free condition $\dive u_n=0$, for any $n\ge -1$,  implies 
\begin{equation}\label{eqU_W_5}
   \begin{split}
      & \partial_ta_{mn}^{\rho}+(n+2)a_{mn}^{\rho}+ima_{mn}^{\phi}-\partial_ta_{mn}^{3}-(n+1)a_{mn}^{3}=0, \quad 0\le m\le n\\
      & \partial_ta_{mn}^{\rho}+(n+2)a_{mn}^{\rho}+ima_{mn}^{\phi}=0, \quad m=n+1, n+2.
   \end{split}
\end{equation}
For $n=-1, 0$, the coefficients  $a_{mn}, c_{mn}$ are determined through (\ref{eqpropL_2})-(\ref{eqpropL_4}) and (\ref{eqpropL_5}). 
For  $n\ge 1$, let $q_n$ and $w_n$ be the functions constructed in the proofs of Lemma \ref{lemI_p} and Lemma \ref{lemI_4}. %
The values $a_{(n+1)n}^1(0), a_{(n+1)n}^2(0), c_{nn}(0)$ are determined by $(u,p)$ through the following relations.  %
\[
   \begin{split}
    & a_{(n+1)n}^{j}(0)=\lim_{\rho\to 0^+}\rho^{-n-1}\avint_0^{2\pi}(u^{j}-\sum_{k=-1}^{n-1}u_k^{j}-w_n^{j})e^{-i(n+1)\phi}d\phi, \quad j=1, 2, \\
     & c_{nn}(0)=\lim_{\rho\to 0^+}\rho^{-n}\avint_0^{2\pi}(p-\sum_{k=-1}^{n-1}p_k-q_n)e^{-in\phi}d\phi.
   \end{split}
\]
The value $a_{nn}^3(0)$ is determined by the first equation in (\ref{eqU_W_5}) with $m=n$. With the above values fixed, all coefficients in $a_{mn}^j(t), c_{mn}(t)$ are determined by the induction relation (\ref{eq1_3}). 

\end{rmk}

  \medskip
  
   \noindent\emph{Proof of Corollary \ref{cor1_1}}: By Proposition \ref{prop3_L}, there exist 
    $(-1)$-homogeneous functions $u_{-1}, u_0\in C^{\infty}(\Omega_{R}\setminus\{x'=0\})$ and $(-2)$-homogeneous functions $p_{-1}, p_0\in C^{\infty}(\Omega_{R}\setminus\{x'=0\})$ in the form (\ref{eqpropL_2})-(\ref{eqpropL_4}), such that the remainders $h_0=u-u_{-1}-u_0$ and $r_0=p-p_{-1}-p_0$ satisfy (\ref{eqpropL_0_2}). 
    Since $p=o(|x'|^{-1})$, %
 (\ref{eqpropL_5}) gives  $c_{-1}=0$. 
Then (\ref{eqpropL_2})-(\ref{eqpropL_4}) give
 \be\label{eqcor1_6}
     \begin{split}
 &  p_{-1}=0, \quad p_0=c_0t+d_0, \quad 
  u^3_{-1}=0, \quad u^3_0=c_0t+2b_{00}^{\rho}-\frac{1}{2}c_0, \\
 & u_{-1}^{\rho}=b_{-1}e^{i\phi}+\bar{b}_{-1}e^{-i\phi},  \quad u_{-1}^{\phi}=i(b_{-1}e^{i\phi}-\bar{b}_{-1}e^{-i\phi}),\\
 &  u_0^{\rho}=\rho(\frac{1}{2}c_0t+b_{00}^{\rho}+b_{20}e^{2i\phi}+\bar{b}_{20}e^{-2i\phi}),\quad u_0^{\phi}=\rho(b_{00}^{\phi}+ib_{20}e^{2i\phi}-i\bar{b}_{20}e^{-2i\phi}),
  \end{split}
  \ee
  where $b_{20}=b_{20}^{\rho}$, and $c_0, d_0, b_{-1}, b_{20}, b_{00}^{\rho}, b_{00}^{\phi}$ are constants uniquely determined by $(u, p)$. 
  
  Let %
  $\sigma=(c_0, d_0, b_{00}^{\rho}, b_{00}^{\phi})$ and $(u_{\sigma}, p_{\sigma})$ be the $(-1)$-homogeneous axisymmetric solution of (\ref{NS}) given by Theorem \ref{thm_ax}. %
Set $\delta=\min\{R,\delta_\sigma\}$. We have
 \[
    u_{\sigma}=u_{\sigma 0}+h_{\sigma 0}, \quad p_{\sigma}=p_{\sigma 0}+r_{\sigma 0}
 \]
where $(u_{\sigma 0}, p_{\sigma 0})$ is given by (\ref{eq1_a_2}), and  $h_{\sigma 0}$ and $r_{\sigma 0}$ satisfy (\ref{eqpropL_0_2}) on $\Gamma_{\delta'}$ for every $0<\delta'<\delta$. 
Comparing (\ref{eqcor1_6}) with (\ref{eq1_a_2}), we have 
\[
u_0^3=u_{\sigma0}^3,\qquad
p_0=p_{\sigma0},\qquad
u_{-1}'+u_0'-u_{\sigma0}'=a+Sx'
\quad\text{on }\Gamma_\delta,
\]
where
\[
a=2[ \Real  b_{-1}, -\Imagine b_{-1}]^T, \quad 
S=2\bmx
  \Real b_{20} & -\Imagine b_{20}\\
  -\Imagine b_{20} & - \Real b_{20}
\emx.
\]
    Let $h=h_0-h_{\sigma 0}$ and $r=r_0-r_{\sigma 0}$ in $\Omega_{\delta}\setminus\{x'=0\}$. Then (\ref{eqcor1_0}) holds. Note $(h_0, r_0)$ and $(h_{\sigma 0}, r_{\sigma 0})$ satisfy (\ref{eqpropL_0_2}) on $\Gamma_{\delta'}$ for every $0<\delta'<\delta$.  %
    So $h, r$ satisfy (\ref{eqcor1_3}). The uniqueness of $\sigma, a, S, h, r$ follows by the leading coefficients in the expansion of $(u, p)$ in Theorem \ref{thm1_1}. 
  The proof is finished.
  \qed

\section{Existence of nonaxisymmetric solutions}\label{sec_4}

It is natural to ask  whether there exist local nonaxisymmetric Type II  $(-1)$-homogeneous solutions of (\ref{NS}) in $\Omega_{R}\setminus\{x'=0\}$ for some $R>0$, whose asymptotic expansions have the form described in Theorem \ref{thm1_1}. In this section, we construct such solutions. %
We first formally construct sequences $\{(u_n, p_n)\}_{n=-1}^{\infty}$ satisfying \textbf{\textup{(P1)}}-\textbf{\textup{(P2)}}.  Under suitable conditions on the free parameters, we prove that  $u=\sum_{n=-1}^{\infty}u_n$ and $p=\sum_{n=-1}^{\infty}p_n$ converge in $C^2_{loc}(\Omega_{R}\setminus\{x'=0\})$ and define a solution of (\ref{NS}). %
After fixing the leading terms $(u_{-1}, p_{-1}), (u_0, p_0)$ as in (\ref{eqpropL_2})-(\ref{eqpropL_4}),  the remaining free parameters  are the constant terms of the polynomial coefficients of 
 the $2$D harmonic functions $\rho^{n+1}e^{i(n+1)\phi}$ in $u_n^1, u_n^2$ and $\rho^{n}e^{in\phi}$ in $p_n$ on $\Gamma_R$, $n\ge 1$. With the leading terms and these parameters fixed, all other polynomial coefficients are uniquely determined by the recursive relation (\ref{eq1_3}) and divergence free condition $\dive u_n=0$. %

  For convenience, denote %
  \[
  \Gamma=\{x_3=1, x'\ne 0\}.
  \] 
  
\begin{lem}\label{lemC_0}
Let $c_{-1}, b_{-1}, b_{20}^{\rho}\in\C$, $c_0, d_0, b_{00}^{\rho}, b_{00}^{\phi}\in\R$, and $u_{-1}, u_0$ be $(-1)$-homogeneous and $p_{-1}, p_0$ be $(-2)$-homogeneous functions in $\{x_3>0, x'\ne 0\}$ %
  defined by (\ref{eqpropL_2}) on $\{x_3=1, x'\ne 0\}$, with coefficients given by (\ref{eqpropL_3}) and (\ref{eqpropL_4}). 
Let $\alpha_n^1, \alpha_n^2, \gamma_n\in \C$ for $n\ge 1$. %
Then there exists a unique sequence $\{(u_n, p_n)\}_{n=-1}^{\infty}$ in the form (\ref{eq1_2}) satisfying (\ref{eq1_3}) and $\dive u_n=0$ for all $n\ge -1$, such that the polynomial coefficients in $(u_n, p_n)$ satisfy %
\be\label{eqC_0_1}
   a_{(n+1)n}^j(0)=\alpha_n^j, \ a_{(-n-1)n}^j(0)=\overline{\alpha_n^j}, \ j=1, 2, \  
   c_{nn}(0)=\gamma_n, \ c_{(-n)n}(0)=\overline{\gamma_n}, \quad \forall n\ge 1.
\ee
Moreover, the coefficients in $(u_n, p_n)$ satisfy (\ref{eq1_5}). 

In particular, if $c_{-1}=b_{-1}=b_{20}^{\rho}=0$, and %
\be\label{eqC_0_2}
  \alpha_n^1-i\alpha_n^2=0, \quad \forall n\ge 1,
\ee
 then $a_{(n+2)n}^{\rho}=a_{(n+2)n}^{\phi}=c_{(n+2)n}=0$ for all $n\ge 0$. 
\end{lem}
\begin{proof}
  By (\ref{eqpropL_2})-(\ref{eqpropL_4}), $(u_{-1}, p_{-1}), (u_0, p_0)$ satisfy \textbf{(P1)}. %
  Let $n\ge -1$, suppose that $(u_l, p_l)$ have been constructed and satisfy  \textbf{\textup{(P1)}} for $-1\le l\le n+1$, %
   (\ref{eqC_0_1}) holds for $1\le l\le n+1$, and  (\ref{eq1_3}) holds for $-1\le l\le n-1$. 
  We show there exists a unique $(u_{n+2}, p_{n+2})$ satisfying  \textbf{\textup{(P1)}}, %
   (\ref{eq1_3}) at index $n$, and   
  (\ref{eqC_0_1}) at index $n+2$. %

  Let $f_n^p$ be defined as in (\ref{eq1_3}) and $\gamma_{n+2}\in \C$. By Lemma \ref{lemA_p}, there exist unique  polynomials $c_{m(n+2)}(t)$, $|m|\le n+4$, such that $p_{n+2}=\rho^{n+2}\sum_{|m|\le n+4}c_{m(n+2)}(t)e^{im\phi}$ satisfies 
\begin{equation*}%
 -\Delta' p_{n+2}=f_n^p, \quad \textrm{ on }\Gamma, %
 \quad c_{(n+2)(n+2)}(0)=\gamma_{n+2}, \ c_{(-n-2)(n+2)}(0)=\overline{\gamma_{n+2}}. %
\end{equation*}
Moreover, $c_{m(n+2)}(t)$ satisfies (\ref{eq1_5}).  Extend $p_{n+2}$ as a $(-2)$-homogeneous function in $\{x_3>0, x'\ne 0\}$. 

Next, let $f_n'$ be defined as in (\ref{eq1_3}) with $p_{n+2}$ given by the above. Let $\alpha_{n+2}^1, \alpha_{n+2}^2\in \C$.
By Lemma \ref{lemA_u'}, there exist unique polynomials $a_{m(n+2)}^1$, $a_{m(n+2)}^2$, $|m|\le n+5$, such that $u_{n+2}'(x')=u_{n+2}^{1}(x')e_{1}+u_{n+2}^{2}(x')e_{2}$, where $u_{n+2}^{j}(x')=\rho^{n+3}\sum_{m=-n-5}^{n+5}a_{m(n+2)}^{j}(t)e^{im\phi}$ for $j=1, 2$, satisfies %
\begin{equation*}%
\begin{split}
 & \Delta' u'_{n+2}=f_n',  \quad \textrm{ on }\Gamma, \quad 
  a_{(n+3)(n+2)}^j(0)=\alpha_{n+2}^j, \ a_{(-n-3)(n+2)}^j(0)=\overline{\alpha_{n+2}^j}, \quad j=1, 2. %
\end{split}
\end{equation*}
Moreover, the corresponding cylindrical components satisfy (\ref{eq1_2}) and (\ref{eq1_5}). %

Let $f_n^3$ be defined as in (\ref{eq1_3}). By Lemma \ref{lemA_u3} with $\alpha^3_{n+2}=0$, there exist unique polynomials $a_{m(n+2)}^{w3}(t)$, $|m|\le n+2$, such that $w_{n+2}^3=\rho^{n+2}\sum_{|m|\le n+2}a_{m(n+2)}^{w3}(t)e^{im\phi}$ satisfies 
\begin{equation*}%
\Delta' w^3_{n+2}=f_n^3, \quad \textrm{ on }\Gamma, %
 \quad a^{w3}_{(n+2)(n+2)}(0)=a^{w3}_{(-n-2)(n+2)}(0)=0.
\end{equation*}
Moreover, $a_{m(n+2)}^{w3}(t)$ satisfies  (\ref{eq1_5}). Extend $u_{n+2}'$ and $w_{n+2}^3$ as $(-1)$-homogeneous functions in $\{x_3>0, x'\ne 0\}$. 
By Lemma \ref{lemA_D}, there exists  $\beta_{n+2}\in \C$, such that 
\[
  \dive' u_{n+2}'+\partial_3w_{n+2}^3=\rho^{n+2}(\beta_{n+2}e^{i(n+2)\phi}+\bar{\beta}_{n+2}e^{-i(n+2)\phi}), \quad \textrm{ on }\Gamma.
\]
Let 
\[
  \alpha_{n+2}^3:=\frac{1}{n+3}\beta_{n+2},  \quad v_{n+2}^3=x_3^{-1}\rho^{n+2}(\alpha_{n+2}^3e^{i(n+2)\phi}+\overline{\alpha_{n+2}^3}e^{-i(n+2)\phi}).
\]
Set 
$
  u_{n+2}^3:=w_{n+2}^3+v_{n+2}^3$ and $u_{n+2}=u_{n+2}'+u_{n+2}^3e_3.  %
$
Then $u_{n+2}^3$ is in the form (\ref{eq1_2}). Since $\Delta' v_{n+2}^3=0$,$u_{n+2}^3$  satisfies the third equation in (\ref{eq1_3}). Its coefficients $a^3_{m(n+2)}$ satisfy (\ref{eq1_5}). By the choice of $\alpha_{n+2}^3$ and (\ref{eqE_0_1}), we have, for $x\in\Gamma$,  
\[
  \dive u_{n+2}=\dive' u_{n+2}'+\partial_3w_{n+2}^3+\partial_3v_{n+2}^3=\rho^{n+2}(\beta_{n+2}e^{i(n+2)\phi}+\bar{\beta}_{n+2}e^{-i(n+2)\phi})-\partial_{\rho}(\rho v_{n+2}^3)=0.
\]
By homogeneity, we also have $\dive u_{n+2}=0$ in $\{x_3>0, x'\ne 0\}$. By construction, $p_{n+2}, u_{n+2}'$ and $w_{n+2}^3$ are uniquely determined by $f_n^p, f_n', f_n^3, \gamma_{n+2}, \alpha_{n+2}^1, \alpha_{n+2}^2$.  %
So $\beta_{n+2}$ is unique, and thus $\alpha_{n+2}^3$ is unique, which implies $u_{n+2}^3$ is also unique. %

Now assume $c_{-1}=b_{-1}=b_{20}^{\rho}=0$ and (\ref{eqC_0_2}) holds. Then $(u_{-1}, p_{-1})=0$, and,  by (\ref{eqpropL_2})-(\ref{eqpropL_4}), $a_{20}^{\rho}=a_{20}^{\phi}=c_{20}=0$. 
Suppose $a_{(k+2)k}^{\rho}(t)=a_{(k+2)k}^{\phi}(t)=c_{(k+2)k}(t)=0$ for $-1\le k\le n+1$. By Lemma \ref{lemA_p}, we have $c_{(n+4)(n+2)}(t)=0$. 
By Lemma \ref{lemA_u'}, (\ref{eqL_3_12}) and (\ref{eqC_0_2}), we have 
\[
   a_{(n+4)(n+2)}^{\rho}=\frac{1}{2}(\alpha^1_{n+2}-i\alpha^2_{n+2})=0, \quad  a_{(n+4)(n+2)}^{\phi}=\frac{i}{2}(\alpha^1_{n+2}-i\alpha^2_{n+2})=0. 
\]
The proof is finished.
\end{proof}

Consider a sequence $\{(u_n, p_n)\}_{n=-1}^{\infty}$ satisfying \textbf{\textup{(P1)}}-\textbf{\textup{(P2)}} constructed in Lemma \ref{lemC_0}. Assume $(u_{-1}, p_{-1})=0$, $b_{20}^{\rho}=0$, (\ref{eqC_0_2}) holds for all $n$, and  $\alpha_n^1, \alpha_n^2, \gamma_n$ vanish for $n$ sufficiently large. We will show that there exists $R>0$, such that 
 $\sum_{n=-1}^{\infty}u_n$ and $\sum_{n=-1}^{\infty}p_n$ converge in  $C^2_{loc}(\Omega_R\setminus\{x'=0\})$ and define a solution of (\ref{NS}).

Under the above assumptions, (\ref{eqpropL_2})-(\ref{eqpropL_4}) give%
\be\label{eqC_0_3}
   p_0=c_0t+d_0, \quad u_0^{\rho}=\rho (\frac{1}{2}c_0t+b_{00}^{\rho}), \quad u_0^{\phi}=b_{00}^{\phi}\rho, \quad u_0^3=c_0t+2b_{00}^{\rho}-\frac{1}{2}c_0, \quad \textrm{ on }\Gamma.
\ee
 By (\ref{eqC_0_2}), we write $\alpha_n^1=\alpha_n$ and $\alpha_n^2=-i\alpha_n$. Let $J\ge 1$ be fixed and take $\alpha_n=\gamma_n=0$ for $n>J$. Introduce $\alpha=(\alpha_1, ..., \alpha_J), \gamma=(\gamma_1, ..., \gamma_J)\in \C^J$, and set 
\[
  \lambda=(c_0, d_0, b_{00}^{\rho}, b_{00}^{\phi}, \alpha, \gamma)\in \R^4\times \C^{2J}. 
\]
The sequence $\{(u_n, p_n)\}_{n=1}^{\infty}$ constructed in Lemma \ref{lemC_0}  is uniquely determined by $\lambda$.
\begin{prop}\label{prop_C}
Let $J\ge 1$ be an integer, and $K\subset \R^4\times \C^{2J}$ be compact. For each $\lambda=(c_0, d_0, b_{00}^{\rho}, b_{00}^{\phi}, \alpha, \gamma)$ in $K$, where $\alpha, \gamma\in \C^J$, let $(u_{-1}, p_{-1})=0$, and $(u_0, p_0)$ be defined by (\ref{eqC_0_3}) on $\{x_3=1, x'\ne 0\}$ and extended to $\{x_3>0, x'\ne 0\}$ so that $u_0$ is $(-1)$-homogeneous and $p_0$ is $(-2)$-homogeneous. Let $\{(u_n, p_n)\}_{n=1}^{\infty}$ be the unique sequence constructed in Lemma \ref{lemC_0} satisfying \textbf{(P1)}-\textbf{(P2)} and (\ref{eqC_0_1}), where %
\[
\alpha_n^1=\alpha_n,\ \alpha_n^2=-i\alpha_n\textrm{ for }1\le n\le J,\ \textrm{ and }\alpha_n^1=\alpha_n^2=\gamma_n=0\textrm{ for }n\ge J+1.
\] 
There exists $R>0$, depending only on $K$ and $J$, such that the following hold.

\noindent (i) 
For any compact subset $V\subset\subset \Omega_{R}\setminus\{x'=0\}$, the series 
\[
  u_{\lambda}=\sum_{n=0}^{\infty}u_n, \quad p_{\lambda}=\sum_{n=-1}^{\infty}p_n, 
\]
converge in $C^2(V)$ %
 uniformly for $\lambda\in K$,  and define a $(-1)$-homogeneous solution of (\ref{NS}) in $\Omega_{R}\setminus\{x'=0\}$. 

\medskip
 \noindent (ii) Let $L\ge 2$ be an integer and $U:=\{\lambda\in \R^4\times \C^{2J}\mid \dist (\lambda, K)<1\}$. There exists a constant $C>0$, depending only on $K, L, J$, such that the map $(\lambda, x)\mapsto (u_{\lambda}, p_{\lambda})$ is in $C^L(U\times (\Omega_{R}\setminus\{x'=0\}))$, and the following hold 
      for any multi-index $\beta\in \mathbb{N}^{4J+4}$  and $k\in\N$ satisfying $|\beta|+k\le L$, %
     any $\lambda\in K$, and any $x\in \Gamma_{R}$,        
      \be\label{eqprop4_3}
         |\nabla_{x'}^k\partial_{\lambda}^{\beta}u'_{\lambda}| %
         \le \left\{
         \begin{array}{ll}
          C\rho^{-k+1}(|\ln\rho|+1), &  \textrm{if }k=0, 1, \\
          C\rho^{-k+1}, & \textrm{if }k\ge 2, 
         \end{array}
         \right.
       \ee
       \be\label{eqprop4_2}
         |\nabla_{x'}^k\partial_{\lambda}^{\beta}u^3_{\lambda}|+|\nabla_{x'}^k\partial_{\lambda}^{\beta}p_{\lambda}|
         \le \left\{
         \begin{array}{ll}
          C(|\ln\rho|+1), &  \textrm{if }k=0, \\
          C\rho^{-k}, & \textrm{if }k\ge 1. 
         \end{array}
         \right.
       \ee

\end{prop}

In Proposition \ref{prop_C}(ii), the derivatives $\partial_{\lambda}^{\beta}$ are taken with respect to $c_0, d_0, b_{00}^{\rho}, b_{00}^{\phi}$ and the real and imaginary parts of $\alpha_n, \gamma_n$, $1\le n\le J$.

To prove Proposition \ref{prop_C}, we first investigate the Fourier frequencies occurring in $(u_n, p_n)$. 
For each $n\ge 0$ and $j=\rho, \phi, 3$, let $M^j_n$ be the smallest integer $M\ge -1$ such that $a^j_{mn}(t)\equiv 0$ for all $|m|>M$ and $\lambda\in U$, and $M_n^p$ be  the smallest integer $M\ge -1$ such that $c_{mn}(t)\equiv 0$ for all $|m|>M$ and $\lambda\in U$. Set
\[%
M_n: =\max\{M_n^{\rho}, M_n^{\phi}, M_n^3, M_n^p\}. %
\]
Here we suppress the dependence on $\lambda$ and write, on $\Gamma$,%
\be\label{eqC_1_0}
\begin{split}
 &  u^{j}_n=\rho^{n+1}\sum_{|m|\le M_n^j}a^{j}_{mn}(t)e^{im\phi}, j=\rho, \phi,  %
      \   u^{3}_n=\rho^{n}\sum_{|m|\le M_n^3}a^3_{mn}(t)e^{im\phi}, \ 
       p_n=\rho^{n}\sum_{|m|\le M_n^p}c_{mn}(t)e^{im\phi},
       \end{split}
\ee
where $a_{mn}^j(t), c_{mn}(t)$ are polynomials of $t$, and $(u_n, p_n)$ satisfy \textbf{(P1)}-\textbf{(P2)}. %
\begin{lem}\label{lemC_1}
  Under the conditions of Proposition \ref{prop_C}, 
  \[%
    M_n\le \frac{Jn}{J+1}, \quad \forall n\ge J+1. 
  \]
\end{lem}
\begin{proof}
Note $(u_{-1}, p_{-1})=0$.  
For $n\ge 0$, by (\ref{eq1_2}), we have $M_n^{\rho}, M_n^{\phi}, M_n^p\le n+2$ and $M_n^3\le n$.  By (\ref{eq1_5}) and Lemma \ref{lemC_0}, under the assumptions of Proposition \ref{prop_C}, we have $a_{mn}^{\rho}=a_{mn}^{\phi}=c_{mn}=0$ for $|m|=n+1, n+2$.  So
\be\label{eqC_1_8}
  M_n^j\le n, \quad j=\rho, \phi, 3, p, \quad n\ge 0.
\ee
For $n\ge J+1$, we have $\alpha_n^1=\alpha_n^2=\gamma_n=0$. %
By Lemma \ref{lemA_p} %
and Lemma \ref{lemA_u'}, for $n\ge J+1$,  
\be\label{eqC_1_10}
   M_{n}^{p}\le \max\{M_{n-2}^p,\  \max_{\substack{n_1+n_2=n-2\\ n_1, n_2\ge 0}}(M_{n_1}+M_{n_2})\}, %
   \ee 
   \be\label{eqC_1_11}
    M_{n}^{\rho}, M_{n}^{\phi}\le \max\{M_{n-2}, \ M_{n}^p, \ \max_{\substack{n_1+n_2=n-2\\ n_1, n_2\ge 0}}(M_{n_1}+M_{n_2})\}.  %
\ee
For $|m|>\max\{M_{n}^{\rho}, M_{n}^{\phi}\}$, the divergence free condition  (\ref{eqU_W_5}) gives 
\[
  \partial_ta_{mn}^3+(n+1)a_{mn}^3=0
\]
Since $a_{mn}^3(t)$ is a polynomial and $n+1>0$, this implies $a_{mn}^3=0$ for $|m|>\max\{M_{n}^{\rho}, M_{n}^{\phi}\}$. So $M_n^3\le \max\{M_{n}^{\rho}, M_{n}^{\phi}\}$. By this, (\ref{eqC_1_10}) and (\ref{eqC_1_11}), we have 
\be\label{eqC_1_7}
M_n\le
\max\left\{M_{n-2},\
\max_{\substack{n_1+n_2=n-2\\ n_1,n_2\ge0}}
(M_{n_1}+M_{n_2})\right\},
\qquad n\ge J+1.
\ee
Let $q=\frac{J}{J+1}$. By (\ref{eqC_1_8}), we have $M_k\le k\le q(k+1)$ for $0\le k\le J$. Now let $n\ge J+1$ and assume $M_k\le q(k+1)$ for all $0\le k<n$. Then 
\[
M_{n-2}\le q(n-1),\qquad
M_{n_1}+M_{n_2}\le q(n_1+n_2+2)=qn
\quad\text{if }n_1+n_2=n-2.
\]
By this and (\ref{eqC_1_7}), we have 
\[
M_n\le qn=\frac{nJ}{J+1}.
\]
By induction,  the above holds for all $n\ge J+1$. The proof is finished.
\end{proof}

\noindent\emph{Proof of Proposition \ref{prop_C}:} 

\noindent 1.  Set $\delta=1/(J+1)$. By Lemma \ref{lemC_1},   $M_n\le (1-\delta)n$ for all $n\ge J+1$. 
Let $0<\epsilon<\delta/2$ be a fixed small number. 
Let $0<R_0<1$ be sufficiently small so that  $|\ln \rho|+1<\rho^{-\epsilon}$ for all $0<\rho\le R_0$. Let $L\ge 2$ be an integer, and $\beta\in \N^{4J+4}$ be a multi-index. We identify $\R^4\times \C^{2J}$ with $\R^{4J+4}$ and understand parameter derivatives with respect to the real coordinates. Let $U:=\{\lambda\in \R^4\times \C^{2J}\mid \dist (\lambda, K)<1\}$. 
Throughout the proof, %
let  $C>0$ denote a constant depending only on $K, J$ and $\epsilon$,  which may vary from line to line. %

 By the expressions of $(u_0, p_0)$ in (\ref{eqC_0_3}),   and using their homogeneous extension together with (\ref{eqE_0_4}) to estimate the $\partial_3$-derivatives, %
 there exists  a constant $C_0>0$, depending only on $L$ and $K$, such that for $\lambda\in \bar{U}$, $k, l\in\mathbb{N}$ with $k+l\le L$, $|\beta|\le L$, %
  and $x\in \Gamma_{R_0}$, 
  \begin{equation}\label{eqP_C_1}
    \begin{split}
     &  |\nabla_{x'}^k\partial_3^l\partial_{\lambda}^{\beta}u_0'|\le C_0\rho^{1-k}(|\ln\rho|+1)\textrm{ for }k=0, 1,  %
     \quad |\nabla_{x'}^k\partial_3^l\partial_{\lambda}^{\beta}u_0'|\le C_0\rho^{1-k}\textrm{ for }k\ge 2,\\
     & |\partial_3^l\partial_{\lambda}^{\beta}u_0^3|+|\partial_3^l\partial_{\lambda}^{\beta}p_0|\le C_0(|\ln\rho|+1), \quad |\nabla_{x'}^k\partial_3^l\partial_{\lambda}^{\beta}u_0^3|+ |\nabla_{x'}^k\partial_3^l\partial_{\lambda}^{\beta}p_0|\le C_0\rho^{-k}\textrm{ for }k\ge 1. 
     \end{split}
  \end{equation}
  Recall that $(u_n, p_n)$ are in the form (\ref{eqC_1_0}). %
   By Lemma \ref{lemC_1}, we have $M_n^j\le \frac{Jn}{J+1}$ for all $n\ge J+1$, $j=\rho, \phi, 3, p$. For each $n\ge 0$ and $m\in \Z$, set%
\[
  u_{mn}^j=\rho^{n+1}a_{mn}^j(t)e^{im\phi}, j=\rho, \phi, \quad u_{mn}^3=\rho^{n}a_{mn}^3(t)e^{im\phi}, \quad p_{mn}=\rho^nc_{mn}(t)e^{im\phi}, \quad \textrm{ on }\Gamma,
\]
where all coefficients are understood to be zero if $|m|>M_n$. Extend $u_{mn}^j$ to be $(-1)$-homogeneous and $p_{mn}$ to be $(-2)$-homogeneous in $\{x_3>0, x'\ne 0\}$. %
Set 
\[
  u_{mn}'=u_{mn}^{\rho}e_{\rho}+u_{mn}^{\phi}e_{\phi}, \quad u_{mn}=u_{mn}'+u_{mn}^3e_3, 
\]
and %
   \[
      W_{mn}=\sum_{\substack{n_1+n_2=n\\ n_1, n_2\ge 0}}\sum_{\substack{m_1+m_2=m, \\|m_i|\le M_{n_i}}}W_{m_1m_2n_1n_2}, \textrm{ where }W_{m_1m_2n_1n_2}=u_{m_1n_1}\cdot \nabla u_{m_2n_2}. %
   \] 
   Here and below, $\nabla_{x'}^ku_{mn}'$ denotes the ordinary Cartesian derivatives of the vector field $u_{mn}'=u_{mn}^{\rho}e_{\rho}+u_{mn}^{\phi}e_{\phi}$, %
   including the derivatives of $e_{\rho}$ and $e_{\phi}$. By (\ref{eqE_6}), the Fourier frequency of each component of $W_{m_1m_2n_1n_2}$ in cylindrical coordinates is $m_1+m_2$. 
   
   We decompose (\ref{eq1_3}) into, for $n\ge 0$ and $m\in\Z$, %
\be\label{eq4_M_E}
\left\{
\begin{split}
& -\Delta'p_{m(n+2)}=\partial_3^2p_{mn}+\dive W_{mn}=:f_{mn}^p,\\
  &  \Delta' u_{m(n+2)}'=-\partial_3^2u_{mn}'+W'_{mn}+\nabla'p_{m(n+2)}=:f_{mn}',\\
  & \Delta' u_{m(n+2)}^3=-\partial_3^2u_{mn}^3+W_{mn}^3+\partial_3p_{mn}=:f_{mn}^3. 
   \end{split}
   \right.
\ee
By the definition of $M_{n+2}$, we have $u_{m(n+2)}=0$ and $p_{m(n+2)}=0$ for $|m|>M_{n+2}$. In particular, %
\[
   f_n^p=\sum_{|m|\le M_{n+2}}f_{mn}^p, \quad f_n'=\sum_{|m|\le M_{n+2}}f_{mn}', \quad f_n^3=\sum_{|m|\le M_{n+2}}f_{mn}^3.%
\]

 \noindent 2.   \textbf{Claim 1.} There exists a constant  
  $M>0$,  depending only on   $K$,  $J$ and $\epsilon$, 
  such that for all $n\ge 1$, $|m|\le M_n$, 
  $0\le k\le 2$, $\lambda\in \bar{U}$, 
  and  $x\in \Gamma_{R_0}$, 
   \begin{equation}\label{eq4_M}
   \begin{split}
    & |\nabla_{x'}^ku_{mn}'|\le n^{k-1}M^n\rho^{(n+1)(1-\epsilon)-k}, \\ 
     &  |\nabla_{x'}^ku_{mn}^3|\le n^{k-1}M^n\rho^{n(1-\epsilon)-k},\\ 
       & |\nabla_{x'}^kp_{mn}|\le n^{k}M^n\rho^{n(1-\epsilon)-k}. 
    \end{split}
  \end{equation}
  \emph{Proof of Claim}: 
  Let $N_0\ge J+1\ge 2$ be a large fixed integer such that $n(1-\epsilon)-1>n/2$ for all $n\ge N_0$. %
  By Lemma \ref{lemC_degree}, 
  all coefficients of the polynomials $a_{mn}^j(t)$ and $c_{mn}(t)$ depend polynomially on $\lambda$.  By this, the form of $(u_{n}, p_{n})$ in (\ref{eq1_2}), the fact that $\rho^\eta(1+|\ln\rho|)^d\to 0$ as $\rho\to 0$   for every $\eta, d>0$  %
  and the compactness of $\bar{U}$, there exists a constant $\bar{M}>0$, depending only on $K, J, \epsilon$,   such that (\ref{eq4_M}) holds on $\Gamma_{R_0}$, uniformly for $\lambda\in \bar{U}$  and $1\le n\le N_0+1$, with $M$ replaced by $\bar{M}$.   Let $n\ge N_0$, and   let $M>\bar{M}$ be determined later. 
   Assume (\ref{eq4_M}) holds for all 
   $1\le n_1\le n+1$. We show it also holds for $n+2$.  Below we use the index numbers $k_1, k_2, k_3, n_1, n_2\in\mathbb{N}$, $m_1, m_2\in \Z$ satisfying $|m_i|\le M_{n_i}$ for $i=1, 2$.  
   
    We will estimate $f_{mn}^p, f_{mn}',  f_{mn}^3$ 
    using the induction hypothesis (\ref{eq4_M}), and then apply Lemma \ref{lem2_3} to obtain the %
    corresponding estimates of $(u_{m(n+2)}, p_{m(n+2)})$ for all $|m|\le M_{n+2}$. 
Note $u_{mn}$ is $(-1)$-homogeneous and $p_{mn}$ is $(-2)$-homogeneous for any $m, n$. By (\ref{eqE_0_4}) and the induction hypothesis (\ref{eq4_M}), %
we have,  for $1\le n_1\le n$, $|m_1|\le M_{n_1}$, $k, l\ge 0$ satisfying $k+l\le 2$ and $x\in \Gamma_{R_0}$, that
\begin{equation}\label{eq4_M_1}
\begin{split}
& |\nabla_{x'}^k\partial_3^lu_{m_1n_1}'|\le Cn_1^{k+l-1}M^{n_1}\rho^{(n_1+1)(1-\epsilon)-k},\\
&   |\nabla_{x'}^k\partial_3^lu_{m_1n_1}^3|\le Cn_1^{k+l-1}M^{n_1}\rho^{n_1(1-\epsilon)-k},\\
&  |\nabla_{x'}^k\partial_3^lp_{m_1n_1}|\le Cn_1^{k+l}M^{n_1}\rho^{n_1(1-\epsilon)-k}. 
\end{split}
\end{equation}

\medskip

\noindent Step 2-1. We first estimate the nonlinear term $W_n$ and its derivatives. %
For the fixed $n\ge N_0$, all $m\in\Z$, $\lambda\in \bar{U}$, $k=0, 1$ and $x\in\Gamma_{R_0}$, we show that
\be\label{eq4_W}
\begin{split}
&  |\nabla_{x'}^kW_{mn}'|  \le \sum_{\substack{n_1+n_2=n, n_i\ge 0\\ m_1+m_2=m, |m_i|\le M_{n_i}}} |\nabla_{x'}^kW_{m_1m_2n_1n_2}'| 
      \le Cn^{k+1}M^{n}\rho^{(n+2)(1-\epsilon)-1-k}, \\%
    & |\nabla_{x'}^kW_{mn}^3|\le \sum_{\substack{n_1+n_2=n, n_i\ge 0\\ m_1+m_2=m, |m_i|\le M_{n_i}}}|\nabla_{x'}^kW_{m_1m_2n_1n_2}^3|\le Cn^{k+1}M^{n}\rho^{(n+2)(1-\epsilon)-2-k}. 
    \end{split}
\ee
We only prove the estimates for $W'_{mn}$. The proof for $W_{mn}^3$ is similar. 
For each admissible $(m_1, m_2, n_1, n_2)$, 
    \[
     W_{m_1m_2n_1n_2}'=u_{m_1n_1}'\cdot \nabla_{x'}u_{m_2n_2}'+u_{m_1n_1}^3\partial_3u_{m_2n_2}'. 
        \]
    Leibniz's rule gives
    \[
    \begin{split}
         |\nabla_{x'}^kW_{m_1m_2n_1n_2}'|  & \le C\sum_{\substack{k_1+k_2=k}}(|\nabla_{x'}^{k_1} u_{m_1n_1}'||\nabla_{x'}^{k_2+1} u_{m_2n_2}'|
          +|\nabla_{x'}^{k_1}u_{m_1n_1}^3||\nabla_{x'}^{k_2} \partial_3u_{m_2n_2}'|).
         \end{split}
    \]
Since we take $k\le 1$, the order of each $(x', x_3)$-derivative above is at most $2$. Note $|\ln\rho|+1<\rho^{-\epsilon}$ for $0<\rho<R_0$. 
   Using (\ref{eq4_M_1}), and using (\ref{eqP_C_1}) with $\beta=0$ and $0\le k+l\le 2$ when $n_1=0$ or $n_2=0$, we have, for $x\in\Gamma_{R_0}$, that 
    \[
    \begin{split}
      |\nabla_{x'}^kW_{m_1m_2n_1n_2}'| & \le CM^n\rho^{(n+2)(1-\epsilon)-1-k}\sum_{k_1=0}^k (n_1+1)^{k_1-1}(n_2+1)^{k-k_1}\\
      & \le Cn^{k}(n_1+1)^{-1}M^n\rho^{(n+2)(1-\epsilon)-1-k}. %
      \end{split}
   \]
   For each fixed $n_1, n_2, m$, since  $|m_i|\le M_{n_i}\le n_i$, $i=1, 2$, by (\ref{eqC_1_8}), the number of admissible $m_1$ is at most $2n_1+1\le 2(n_1+1)$. So %
   \[
     \sum_{\substack{m_1+m_2=m\\ |m_i|\le M_{n_i}}}|\nabla_{x'}^kW_{m_1m_2n_1n_2}'|\le Cn^{k}M^n\rho^{(n+2)(1-\epsilon)-1-k}.
   \]
   Thus
   \[%
   \begin{split}
      |\nabla_{x'}^kW_{mn}'| & \le \sum_{\substack{n_1+n_2=n, n_i\ge 0\\ m_1+m_2=m, |m_i|\le M_{n_i}}}|\nabla_{x'}^kW_{m_1m_2n_1n_2}'| 
      \le Cn^{k+1}M^{n}\rho^{(n+2)(1-\epsilon)-1-k}. %
     \end{split}
   \]
By similar computation, using (\ref{eqE_6}), (\ref{eqP_C_1}) and (\ref{eq4_M_1}), we also have the estimates of $\nabla_{x'}^kW_{mn}^3$ in (\ref{eq4_W}).

 \medskip
   
   \noindent Step 2-2. We now estimate $f_{mn}^{p}$ and %
   $\nabla_{x'}^kp_{m(n+2)}$ for $0\le k\le 2$. 
   
   Note $W_{mn}$ is $(-3)$-homogeneous. By (\ref{eq4_W}) and (\ref{eqE_0_1}), we have, for $x\in\Gamma_{R_0}$, that  
   \[
   \begin{split}
     |\dive W_{mn}| & %
       \le C( |\nabla_{x'}W_{mn}'|+\rho |\nabla_{x'}W_{mn}^3|+|W_{mn}^3|) %
      \le Cn^{2}M^{n}\rho^{(n+2)(1-\epsilon)-2}
     \end{split}
   \]
 Combining the above with (\ref{eq4_M_1}),  we have 
   \[
    |f_{mn}^p|\le |\partial_3^2p_{mn}|+|\dive W_{mn}|\le %
    Cn^{2}M^{n}\rho^{(n+2)(1-\epsilon)-2}, 
    \textrm{ in }\Gamma_{R_0}.
  \]
 Let  $\mu=(n+2)(1-\epsilon)-2$. 
  By the construction in  Lemma \ref{lemC_0}, 
  $p_{m(n+2)}=\rho^{n+2}c_{m(n+2)}(t)e^{im\phi}$ on $\Gamma_{R_0}$, where $c_{m(n+2)}(t)$ is a polynomial. For $n+2\ge J+1$, we have 
  $|m|\le M_{n+2}\le (1-\delta)(n+2)$, 
  and $\lim_{\rho\to 0^+}\rho^{-|m|}p_{m(n+2)}=0$.  
        Recall $\delta=1/(J+1)$ and we choose  $\epsilon<\delta/2<1/2$, we have  
        \be\label{eq4_C_2}
         |m|<%
          |\mu+2|\le 2n,
          \quad (\mu+2)^2-m^2\ge (\delta-\epsilon)(2-\delta-\epsilon)(n+2)^2.
        \ee
       Apply Lemma \ref{lem2_3} (ii) with $C_0=Cn^2M^n$, $\epsilon_0=\delta/2$, and $L=0$ %
         to the first equation in (\ref{eq4_M_E}).  By (\ref{eq2_3_2}), we have 
    \begin{equation}\label{eq4_1_11}
   \begin{split}
    & |\nabla_{x'}^{k}p_{m(n+2)}| \le    C_pn^{k}M^{n}\rho^{(n+2)(1-\epsilon)-k},  \quad  0\le k\le 2, x\in \Gamma_{R_0}, 
           \end{split}
   \end{equation} 
   for some constant $C_p>0$ depending only on $K, J$ and $\epsilon$. %
   
   \medskip
   
    \noindent Step 2-3.  Next, we estimate $f_{mn}'$ and  
   $\nabla_{x'}^ku'_{m(n+2)}$ for all $|m|\le M_{n+2}$ and $0\le k\le 2$. 
   
   By  (\ref{eq4_M_1}) and (\ref{eq4_W}), and (\ref{eq4_1_11}), %
   for $x\in\Gamma_{R_0}$,  
   \be\label{eqC_1_a_1}
      |f_{mn}'|\le |\partial_3^2u_{mn}'|+|W_{mn}'|+|\nabla_{x'}p_{m(n+2)}|\le Cn M^{n}\rho^{(n+2)(1-\epsilon)-1}. %
   \ee
   We make estimates of $u_{m(n+2)}'$ in Cartesian coordinates. By (\ref{eqL_3_12}), we write 
    \[%
    (u'_{m(n+2)})^j= v_{m+1}^j+v_{m-1}^j, \quad (f'_{mn})^j=F_{m+1}^j+F_{m-1}^j, \quad j=1, 2, 
    \]
    where %
    \[
\begin{aligned}
&  v^1_{m\pm1}
:=\frac12\left(u^\rho_{m(n+2)}
 \pm i u^\phi_{m(n+2)}\right)e^{\pm i\phi}, \quad 
 v^2_{m\pm1}
:=\frac12\left(u^\phi_{m(n+2)}
 \mp i u^\rho_{m(n+2)}\right)e^{\pm i\phi},\\
 & F^1_{m\pm1}
:=\frac12\left(f^\rho_{mn}
 \pm i f^\phi_{mn}\right)e^{\pm i\phi}, \quad 
 F^2_{m\pm1}
:=\frac12\left(f^\phi_{mn}
 \mp i f^\rho_{mn}\right)e^{\pm i\phi}.
\end{aligned}
\]
By the equation $\Delta' u_{m(n+2)}'=f_{mn}'$, we have 
\be\label{eqC_1_a_2}
  \Delta' v_{q}^j=F_{q}^j, \quad q=m\pm 1, j=1, 2. 
\ee
Let $\mu=(n+2)(1-\epsilon)-1$. 
   By (\ref{eqC_1_a_1}), we have 
   \[
      |F^j_{q}|\le CnM^n\rho^{\mu}.
   \]
   By Lemma \ref{lemC_0}, each $v_{q}^j=\rho^{n+3}\tilde{a}_q^j(t)e^{iq\phi}$ with some polynomial $\tilde{a}^j_q(t)$. 
   For $n+2\ge J+1$ and $|m|\le M_{n+2}\le (1-\delta)(n+2)$, we have $|m|+1\le (1-\delta)(n+2)+1<n+3$, and $\lim_{\rho\to 0^+}\rho^{-|q|}v_{q}^j=0$ for $q=m\pm 1$. Similar as in step 2-2, we have 
   \[
     |m|+1\le (1-\delta)(n+2)+1< (1-\epsilon)(n+2)+1=|\mu+2|\le Cn, 
     \]
      and 
     \[
      (\mu+2)^2-(|m|+1)^2\ge (\delta-\epsilon)(2-\delta-\epsilon)(n+2)^2. 
   \] 
   Apply Lemma \ref{lem2_3}(ii) to (\ref{eqC_1_a_2}) with $C_0=CnM^n$, $L=0$,  and $\epsilon_0=\delta/2$. 
 By (\ref{eq2_3_2}), we have  %
   \begin{equation}\label{eq4_1_14}
   |\nabla_{x'}^{k}u'_{m(n+2)}|\le C'n^{k-1}M^{n}\rho^{(n+2)(1-\epsilon)+1-k}\le C'n^{k-1}M^{n}\rho^{(n+3)(1-\epsilon)-k},\quad 0\le k\le 2, x\in\Gamma_{R_0},
    \end{equation}
    for some $C'>0$ depending only on $K, J$ and $\epsilon$. 
    
      \medskip

\noindent Step 2-4. Now we estimate $f_{mn}^3$ and  
  $\nabla_{x'}^ku_{m(n+2)}^3$ for $|m|\le M_{n+2}$ and $0\le k\le 2$. 
  
   By  (\ref{eq4_M_1}) and the second line in (\ref{eq4_W}), %
   we have 
      \[%
     |f_{mn}^3|\le |\partial_3^2u_{mn}^3|+|W_{mn}^3|+|\partial_3p_{mn}|\le  CnM^{n}\rho^{(n+2)(1-\epsilon)-2},  \quad \textrm{ on }\Gamma_{R_0}. %
   \] 
   By the construction in  Lemma \ref{lemC_0}, %
    $u_{m(n+2)}^3=\rho^{n+2}a_{m(n+2)}^3(t)e^{im\phi}$ on $\Gamma_{R_0}$, where $a_{m(n+2)}^3(t)$ is a polynomial. For $n+2\ge J+1$ and $|m|\le M_{n+2}\le (1-\delta)(n+2)$, we have $\lim_{\rho\to 0^+}\rho^{-|m|}u_{m(n+2)}^3=0$.  
   Apply Lemma \ref{lem2_3} (ii) with $C_0=CnM^n$, $L=0$, $\epsilon_0=\delta/2$, and $\mu=(n+2)(1-\epsilon)-2$ %
    to the third equation in (\ref{eq4_M_E}). As in step 2-2, we also have (\ref{eq4_C_2}). 
      By (\ref{eq2_3_2}), we have
       \begin{equation}\label{eq4_1_9}
    |\nabla_{x'}^{k}u_{m(n+2)}^3|
   \le C_3n^{k-1}M^{n}\rho^{(n+2)(1-\epsilon)-k}
 \quad 0\le k\le 2, x\in\Gamma_{R_0}, 
   \end{equation}
   for some constant $C_3>0$ depending only on $K, J$ and $\epsilon$. 

 Choose $M>2\max\{\bar{M}, 1, C_3, C_p, C'\}$. Combining (\ref{eq4_1_9}), (\ref{eq4_1_11}) and (\ref{eq4_1_14}), we obtain (\ref{eq4_M}) for $(u_{m(n+2)}, p_{m(n+2)})$ for all $|m|\le M_{n+2}$. %
   Claim 1 is proved.

\medskip

\noindent 3. \textbf{Claim 2.} Let $L\ge 2$, $H$ be an open bounded set such that $K\subset H\subset\subset U$. There exists $C_{H, L}>0$, depending only on $K, J, \epsilon, H$ and $L$, such that for  every multi-index $\beta\in\mathbb{N}^{4J+4}$,  $k, l\in\mathbb{N}$ satisfying $|\beta|, k, l\le L$, $n\ge 1$, $\lambda\in H$, $|m|\le M_n$ and $x\in \Gamma_{R_0}$, 
\be\label{eq4_M_L}
   \begin{split}
& |\nabla_{x'}^k\partial_3^l\partial_{\lambda}^{\beta}u_{mn}'|\le C_{H, L}(n+1)^{3(k+l)+2|\beta|-1}M^{n}\rho^{(n+1)(1-\epsilon)-k},\\
&   |\nabla_{x'}^k\partial_3^l\partial_{\lambda}^{\beta}u_{mn}^3|\le C_{H, L}(n+1)^{3(k+l)+2|\beta|-1}M^{n}\rho^{n(1-\epsilon)-k},\\
&  |\nabla_{x'}^k\partial_3^l\partial_{\lambda}^{\beta}p_{mn}|\le C_{H, L}(n+1)^{3(k+l)+2|\beta|}M^{n}\rho^{n(1-\epsilon)-k}. 
\end{split}
\ee

\noindent\emph{Proof of Claim 2.} 
Let $D\ge 1$. For any polynomial $P(t)$ satisfying $\deg P(t)\le D$,  the Markov inequality says
\[
\max_{[-1,1]}|P'|\le D^2\max_{[-1,1]}|P|.
\]
On any finite interval $I\subset\R$, by scaling, for any $k\ge 0$,  %
\be\label{eq4_M_L_2}
\max_I |P^{(k)}|
\le C_k |I|^{-k}(D+1)^{2k}\max_I|P|.
\ee
We only prove the estimate for $u_{mn}^3$ in (\ref{eq4_M_L}). The proof for $p_{mn}$ is similar, and the proof for $u_{mn}'$ follows by the same argument in the Cartesian coordinates using (\ref{eqL_3_12}). 
Here we display the dependence of the coefficients in $\lambda$ and write 
$u_{mn}^3=\rho^{n}a_{mn}^3(t, \lambda)e^{im\phi}$. By (\ref{eq4_M}) with $k=0$ and $\beta=0$, using the fact that $n^{-1}\le 2(n+1)^{-1}$ for $n\ge 1$, we have 
\be\label{eq4_M_L_1}
  |a_{mn}^3(t, \lambda)|\le n^{-1}M^n\rho^{-\epsilon n}\le 2(n+1)^{-1}M^n\rho^{-\epsilon n}.
\ee
By Lemma \ref{lemC_degree}, we have $\deg_ta^3_{mn}\le 2(n+1)$ and $\deg_{\lambda}a^3_{mn}\le n+1$. Let $I_n=[t-(n+1)^{-1}, t]$. Choose $h>0$, such that 
\[
Q_\lambda:=\lambda+[-h,h]^{4J+4}\subset U
\qquad\text{for every }\lambda\in H.
\]
By (\ref{eq4_M_L_2}) and (\ref{eq4_M_L_1}), using the fact that $
\max_{\tau\in I_n}e^{-\epsilon n\tau}
\le e^\epsilon e^{-\epsilon nt}$, for any $0\le k\le 2L$ and $|\beta|\le L$, we have   
\be\label{eq4_M_L_3}
\begin{split}
   |\partial_t^{k}\partial_{\lambda}^{\beta}a_{mn}^3(t, \lambda)| & \le C_{H, L}|I_n|^{-k}(2n+2)^{2k}(n+1)^{2|\beta|}\max_{I_n\times Q_{\lambda}}|a_{mn}^3|\\
   & \le C_{H, L}(n+1)^{3k+2|\beta|-1}M^n\rho^{-\epsilon n}. 
   \end{split}%
\ee
Note $t=\ln\rho$, by computation, we have
\[
   \nabla_{x'}u_{mn}^3=\rho^{n-1}e^{im\phi}((\partial_ta_{mn}^3(t, \lambda)+na_{mn}^3(t, \lambda))e_{\rho}+ima_{mn}^3(t, \lambda)e_{\phi}).
\] 
Take $\partial_{\lambda}^{\beta}$ of the above, and repeated differentiation in $x'$, using the fact that $|m|\le M_n\le n$, (\ref{eqE_0_4}),  and (\ref{eq4_M_L_3}), 
we have, for any $x\in \Gamma_{R_0}$ and $\lambda\in H$, that
\[
\begin{split}
  |\nabla_{x'}^k\partial_3^l\partial_{\lambda}^{\beta}u_{mn}^3| & \le C_{H, L}\rho^{n-k}\sum_{k_1=0}^{k+l}(n+1)^{k+l-k_1}|\partial_t^{k_1}\partial_{\lambda}^{\beta}a^3_{mn}|\\
   & \le C_{H, L}(n+1)^{3(k+l)+2|\beta|-1}M^n\rho^{n(1-\epsilon)-k}.
  \end{split}
\]
Claim 2 is proved. 

Choose $0<R<R_0$, depending only on $K, J, \epsilon$, such that 
 \[
    MR^{1-\epsilon}<1.
 \]
 Let $L\ge 2$ and $K\subset H\subset\subset U$. 
  By (\ref{eqC_1_8}), we have $M_n\le n$ for all $n\ge 0$. 
  By (\ref{eq4_M_L}) and (\ref{eqP_C_1}), the series $\sum_{n=0}^{\infty}\sum_{|m|\le M_n}\partial_{\lambda}^{\beta}\nabla_{x'}^k\partial_3^lu_{mn}$ and $\sum_{n=0}^{\infty}\sum_{|m|\le M_n}\partial_{\lambda}^{\beta}\nabla_{x'}^k\partial_3^lp_{mn}$ are absolutely and uniformly convergent on %
  $H\times \Gamma_{R}$. Since $H$ is arbitrary, by homogeneity of $(u_{mn}, p_{mn})$, the convergence is locally uniform on $U\times(\Omega_{R}\setminus\{x'=0\})$. 
  Summing (\ref{eq4_M_L}) for $n\ge 1$ and $|m|\le M_n$, we have 
 \[
\begin{aligned}
& \sum_{n=1}^{\infty}\sum_{|m|\le M_n}
|\nabla_{x'}^k\partial_3^l\partial_\lambda^\beta u'_{mn}|
\le C_{H,L}\rho^{2(1-\epsilon)-k},\\
& \sum_{n=1}^{\infty}\sum_{|m|\le M_n}
\left(
|\nabla_{x'}^k\partial_3^l\partial_\lambda^\beta u^3_{mn}|
+|\nabla_{x'}^k\partial_3^l\partial_\lambda^\beta p_{mn}|
\right)
\le C_{H,L}\rho^{1-\epsilon-k}.
\end{aligned}
\]
By this and (\ref{eqP_C_1}), note $\epsilon<1/2$, we have (\ref{eqprop4_3}) and (\ref{eqprop4_2}) on $\Gamma_{R}$, uniformly for $\lambda\in K$. 
Termwise differentiation gives the convergence in $C^{\infty}_{loc}(U\times(\Omega_{R}\setminus\{x'=0\}))$. 
Since $\epsilon$ has been fixed throughout the proof, the constants $M$ and  $R$ depend only on $K, J$. 

\medskip

\noindent 4. Now we prove parts (i) and (ii) of Proposition \ref{prop_C}. Let $R$ be chosen as in Step 3. %
 By the argument in Step 3 with $\beta=0$, the series 
  \[
  u_{\lambda}:=\sum_{n=0}^{\infty}\sum_{|m|\le M_n}u_{mn}, \quad p_{\lambda}:=\sum_{n=0}^{\infty}\sum_{|m|\le M_n}p_{mn},
  \]
   are well-defined and  converge in $C^2(V)$ for any compact set $V\subset\subset \Omega_R\setminus\{x'=0\}$ uniformly  for $\lambda\in K$. %
   By the homogeneity of each $u_{mn}$ and $p_{mn}$, we have $u$ is $(-1)$-homogeneous and $p$ is $(-2)$-homogeneous. 
   
Next, we show $(u_{\lambda}, p_{\lambda})$ is a solution of (\ref{NS}) in $\Omega_{R}\setminus\{x'=0\}$. Let $(u_{-1}, p_{-1})=0$. By the definition of $(u_0, p_0)$,  we have %
\be\label{eq4_1_15}
-\Delta' p_0=0,\quad 
     \Delta'u_0^3=0, \quad 
     \Delta'u_0'=\nabla_{x'}p_0.
\ee
By the construction in Lemma \ref{lemC_0}, after homogeneous extension, %
the recursive system (\ref{eq1_3}) holds in $\Omega_{R}\setminus\{x'=0\}$ for all $n\ge -1$. 
Using (\ref{eqP_C_1}) and (\ref{eq4_M_1}) with $L=2$, $\beta=0$, for the terms with $0\le n< N_0$,
and (\ref{eq4_W})  with $k=0$ and $n\ge N_0$, %
we have
\[
\begin{split}
 \sum_{n=0}^{\infty}\sum_{n_1+n_2=n}|u_{n_1}\cdot\nabla u_{n_2}| & %
 \le  \sum_{n=0}^{\infty}\sum_{|m|\le n} \sum_{\substack{n_1+n_2=n, n_i\ge 0\\ m_1+m_2=m, |m_i|\le M_{n_i}}} 
 (|W_{m_1m_2n_1n_2}'|+|W_{m_1m_2n_1n_2}^3|)\\
& \le C\sum_{n=0}^{\infty}(n+1)^2M^n\rho^{(n+2)(1-\epsilon)-2}<\infty, %
\end{split}
\]
on $\Gamma_R$, and the series is absolutely and locally uniformly convergent in $K\times (\Omega_R\setminus\{x'=0\})$. So
\[
  \sum_{n=0}^{\infty}\sum_{n_1+n_2=n, n_1, n_2\ge 0}u_{n_1}\cdot\nabla u_{n_2}=\sum_{n_1=0}^{\infty}u_{n_1}\cdot \sum_{n_2=0}^{\infty}\nabla u_{n_2}=u_{\lambda}\cdot \nabla u_{\lambda}. 
\]
With $(u_{-1}, p_{-1})=0$, summing the last two equations in (\ref{eq4_1_15}) together with the last two equations in (\ref{eq1_3}) over all $n\ge -1$,   we obtain 
\[
  \Delta' u_{\lambda}=-\partial_3^2u_{\lambda}+u_{\lambda}\cdot\nabla u_{\lambda}+\nabla p_{\lambda}, \quad \textrm{ in }\Omega_{R}\setminus\{x'=0\}. %
\]
By Lemma \ref{lemC_0}, we have $\dive u_n=0$ for all $n\ge 0$. Thus $\dive u_{\lambda}=\sum_{n=0}^{\infty}\dive u_n=0$. %
So
$(u_{\lambda}, p_{\lambda})\in C^2(\Omega_R\setminus\{x'=0\})$ is a solution of (\ref{NS}) in $\Omega_R\setminus\{x'=0\}$. 
By Step 3, we have $(u_{\lambda}, p_{\lambda})\in C^{\infty}(\Omega_R\setminus\{x'=0\})$.
  So (i) is proved. Part (ii) follows from Step 3. 
 \qed

 \medskip
 
 \noindent\emph{Proof of Theorem \ref{thm1_S}.} The existence of the solution follows from Proposition \ref{prop_C} (i). In particular, if $c_0\ne 0$, then by %
 (\ref{eqS_1}) and (\ref{eq4_M}), %
 \[
    u_{\lambda}^3=c_0\ln\rho+2b_{00}^{\rho}-\frac{1}{2}c_0+o(1), \quad u_{\lambda}'=o(1), \quad \textrm{ as }\rho\to 0\textrm{ on }\Gamma_R.
 \]
 So $(u_{\lambda}, p_{\lambda})$ is of Type II. 
If $(\alpha,\gamma)\ne 0$, then there is some $(\alpha_n, \gamma_n)\ne 0$ for $n\ge 1$. Thus by (\ref{eqS_0}), $(u_n, p_n)$ is nonaxisymmetric. %
For each $N\ge 0$, let $h_N=u_{\lambda}-\sum_{n=0}^{N}u_n$ and $r_N=p_{\lambda}-\sum_{n=0}^{N}p_n$.  Let $\eta>0$ be an arbitrary fixed number and choose sufficiently small $\epsilon<\eta/(N+2)$. 
By the proof of Proposition \ref{prop_C},  (\ref{eq4_M_L}) holds with \(k=l=|\beta|=0\) and this $\epsilon$ on a possibly smaller cone. Summing (\ref{eq4_M_L}) over $n\ge N+1$ gives 
\[
  |h_N'|\le C\rho^{N+2-\eta}, \quad |r_N|\le C\rho^{N+1-\eta}, \quad |h_N^3|\le C\rho^{N+1-\eta}. 
\]
So (\ref{eqthm1_1_2}) holds with $k=l=0$ and $\epsilon$ replaced by $\eta$. 
Thus $(u_{\lambda}, p_{\lambda})$ satisfies the asymptotic expansion in Theorem \ref{thm1_1}. 
By the uniqueness of the asymptotic expansion in Theorem \ref{thm1_1} and (\ref{eqS_0}), we have that $(u_\lambda,p_\lambda)$ is nonaxisymmetric.
 \qed
 
 \medskip
 
 \noindent\emph{Proof of Proposition \ref{propS}}: It suffices to prove the result for $L\ge 2$, since the cases $L=0, 1$ follow from the case $L=2$.
By Proposition \ref{prop_C} (ii), $(u_{\lambda}, p_{\lambda})$ is smooth in $\lambda$. Together with (\ref{eqE_0_4}), we obtain  (\ref{eqpropS_1}) on $\Gamma_{R}$. Since $u_{\lambda}$ is $(-1)$-homogeneous and $p_{\lambda}$ is $(-2)$-homogeneous, we have (\ref{eqpropS_1}) in $\Omega_{R}\setminus\{x'=0\}$.

\section{Appendix}
\subsection{Details of iteration}\label{secA_1}%
We give the details of the recursive construction of the sequence $\{(u_n, p_n)\}_{n=-1}^{\infty}$ used in Sections \ref{sec_3} and \ref{sec_4}. Fix $R>0$. We work on the cross section $\Gamma_R$, 
identifying each $u_n$ and $p_n$ with their $(-1)$- and $(-2)$-homogeneous extension, respectively, to $\Omega_R\setminus\{x'=0\}$, as in Section \ref{sec_2}.

Let $n\ge -1$, and suppose that  $(u_k, p_k)$ have been constructed and satisfy \textbf{(P1)} for $-1\le k\le n+1$. %
Set
 \[
       W_j:=\sum_{\substack{k+l=j, -1\le k, l\le j+1}}u_{k}\cdot \nabla u_{l}, \quad -2\le j\le n, 
      \]
      We first solve the following three problems. %

 \medskip
 
 \noindent \textbf{(a)} Given $\gamma_{n+2}\in \C$, find a real-valued function $q_{n+2}=\rho^{n+2}\sum_{|m|\le n+4}c_{m(n+2)}(t)e^{im\phi}$ with polynomial coefficients $c_{m(n+2)}(t)$, satisfying %
\begin{equation}\label{eqA_I_1}
 -\Delta' q_{n+2}=f_n^p=\partial_3^2p_n+\dive W_n,\ \textrm{ on }\Gamma_R, \quad c_{(n+2)(n+2)}(0)=\gamma_{n+2}. %
\end{equation}
\textbf{(b)} Set $p_{n+2}=q_{n+2}$, where $q_{n+2}$ is obtained in (a). Given $\alpha^{j}_{n+2} \in \C$, $j=1, 2$, find real-valued functions 
\[
w_{n+2}^{j}=\rho^{n+3}\sum_{m=-n-5}^{n+5}a_{m(n+2)}^{j}(t)e^{im\phi}, \quad j=1, 2, \quad \textrm{ on }\Gamma_R
\]
 with polynomial coefficients  $a_{m(n+2)}^{j}(t)$, $j=1, 2$,   such that $w_{n+2}'=w_{n+2}^{1}e_{1}+w_{n+2}^{2}e_2$ satisfies %
\begin{equation}\label{eqA_I_3}
\left\{
\begin{split}
 & \Delta' w'_{n+2}=f_n'=-\partial^2_3u'_n+W_n'+\nabla'p_{n+2},  \quad \textrm{ on }\Gamma_R, \\ 
 &  a_{(n+3)(n+2)}^j(0)=\alpha_{n+2}^j, \quad j=1, 2. %
\end{split}
\right. 
\end{equation}
\textbf{(c)} Given $\alpha^3_{n+2}\in \C$, find a real-valued function $w_{n+2}^3=\rho^{n+2}\sum_{m=-n-2}^{n+2}a_{m(n+2)}^3(t)e^{im\phi}
   $ with polynomial coefficients  $a_{m(n+2)}^3(t)$, such that %
\begin{equation}\label{eqA_I_2}
\Delta' w^3_{n+2}=f_n^3=-\partial^2_3u^3_n+W_n^3+\partial_3p_n, \quad a^3_{(n+2)(n+2)}(0)=\alpha^3_{n+2}, \quad \textrm{ on }\Gamma_R. 
\end{equation}

\begin{lem}\label{lemC_2_1}
   Let $n\ge 1$ be an integer and $a_0, ..., a_n\in \C$ be constants that are not all zero. For every polynomial $P(t)$ %
   there exists a polynomial solution $g(t)$ of %
   \begin{equation}\label{eqC_2_1_1}
      a_0g(t)+a_1\partial_tg(t)+\cdots +a_n\partial_t^ng(t)=P(t). %
   \end{equation}
(i) If $a_0\ne 0$, then the polynomial solution $g(t)$ is unique. \\%
(ii) If $a_0=0$ and $a_1\ne 0$, then for every $\alpha\in \C$, there exists a unique polynomial $g$ satisfying (\ref{eqC_2_1_1}) and $g(0)=\alpha$. 
\end{lem}
Lemma \ref{lemC_2_1} follows directly by comparing coefficients of polynomials in (\ref{eqC_2_1_1}). 

\medskip

Let $d\ge 1$, $\lambda\in\R^d$ be parameters. 
On $\{x_3=1\}$, let $(\rho, \phi)$ be the standard polar coordinates for $x'\in\R^2$.   
Consider the Poisson equation %
\[%
\Delta'v(x')=f(x'), \quad x'\in\R^2\setminus\{0\},
\]
for scalar functions $v$ and $f$ in the form %
\[
   v(\rho, \phi)=\rho^{n+2}a_{m(n+2)}(t, \lambda) e^{im\phi},\quad f(\rho, \phi)=\rho^n A_{mn}(t, \lambda)e^{im\phi}, 
\]
where $m, n\in\mathbb{Z}$, %
 and $A_{mn}(t, \lambda)$ and $a_{m(n+2)}(t, \lambda)$ are polynomials of $t=\ln\rho$ and $\lambda\in\R^d$. %
 For any polynomial $P(t, \lambda)$ of $t, \lambda$, we use $\deg_tP$ to denote the degree in $t$ and use $\deg_{\lambda}P$ to denote its degree in $\lambda$.  We use the convention $\deg_t0=\deg_{\lambda}0=-\infty$. 

Define the differential operator
\[
  L_{mn}:=\partial_t^2+2n\partial_t+(n^2-m^2), \quad m, n\in\mathbb{Z}
\]
Then 
\[
\Delta' v=\rho^nL_{m(n+2)}[a_{m(n+2)}(t, \lambda)]e^{im\phi},
\]
 Thus $\Delta'v(x')=f(x')$ is equivalent to
\[
  L_{m(n+2)}[a_{m(n+2)}(t, \lambda)]=A_{mn}(t, \lambda). %
\]
By Lemma  \ref{lemC_2_1} and comparison of polynomial coefficients, the following holds. %

\begin{lem} \label{lemA_f_1}
Let $n\ge -1$, $m\in \mathbb{Z}$, $d\ge 1$, %
$A_{mn}(t, \lambda)$ be a polynomial of $t$ and $\lambda\in\R^d$, 
and $f=\rho^n A_{mn}(t, \lambda)e^{im\phi}$. %

\noindent (i) If $|m|\ne n+2$, then there exists a unique polynomial $a_{m(n+2)}(t, \lambda)$ such that $v=\rho^{n+2}a_{m(n+2)}(t, \lambda) e^{im\phi}$ satisfies $\Delta' v=f$. 
Moreover, if $A_{mn}\not\equiv 0$, then $\deg_t a_{m(n+2)}=\deg_t A_{mn}$ and  $\deg_{\lambda} a_{m(n+2)}\le \deg_{\lambda} A_{mn}$.  
In particular,  if $A_{mn}\equiv 0$, then $a_{m(n+2)}=0$.\\
(ii) If $|m|=n+2$, then for every polynomial $\alpha(\lambda)$, there exists a unique polynomial $a_{m(n+2)}(t, \lambda)$ such that $v=\rho^{n+2}a_{m(n+2)}(t, \lambda) e^{im\phi}$ satisfies $\Delta' v=f$ and  $a_{m(n+2)}(0, \lambda)=\alpha(\lambda)$. 
 Moreover,  %
  $\deg_{\lambda} a_{m(n+2)}\le \max\{\deg_{\lambda} A_{mn}, \deg_{\lambda}\alpha(\lambda)\}$; if $A_{mn}\not\equiv 0$, then 
  $
     \deg_t a_{m(n+2)}=\deg_t A_{mn}+1  %
  $.
In particular,  if $A_{mn}\equiv 0$, then $a_{m(n+2)}(t, \lambda)=\alpha(\lambda)$. 
    \end{lem}

To study (\ref{eqA_I_1})-(\ref{eqA_I_2}),  %
we first compute the nonlinear term in the equations. 
Let $n\ge -2$, and $\{(u_k, p_k)\}_{k=-1}^{n+1}$ be of the form (\ref{eq1_2}) with coefficients satisfying (\ref{eq1_5}). Throughout this subsection, coefficients outside the indicated summation ranges are understood to be zero, and empty sums are zero.

For $-1\le k\le n+1$ and $j=\rho, \phi, 3$, let $M_k^j$ denote the smallest integer $M\ge -1$ such that $a_{mk}^j=0$ for all $|m|>M$, and let $M_k^p$ denote the smallest integer $M\ge -1$ such that $c_{mk}=0$ for all $|m|>M$. Let $M_k'=\max\{M_k^{\rho}, M_k^{\phi}\}$ and $M_k=\max\{M_k', M_k^3, M_k^p\}$. Then on $\Gamma_R$, we write 
 \begin{equation}\label{eqW_u_1}
    \begin{split}
      & u^{j}_k=\rho^{k+1}\sum_{|m|\le M_k'}a^{j}_{mk}(t)e^{im\phi},  \quad j=\rho, \phi, \\
       & u^{3}_k=\rho^{k}\sum_{|m|\le M_k^3}a^3_{mk}(t)e^{im\phi},  \quad 
       p_k=\rho^{k}\sum_{|m|\le M_k^p} c_{mk}(t)e^{im\phi}.
    \end{split}
  \end{equation}
  If $M_k', M_k^3$ or $M_k^p$ is $-1$, the corresponding sum is empty. 
  By (\ref{eq1_2}), we have 
  \be\label{eqW_m_1}
    M_k^{\rho}, M_k^{\phi}, M_k^p\le k+2, \quad M_k^3\le k. 
  \ee
 Let 
 \[
 \begin{split}
    & N_n'=\max_{\substack{k+l=n, \\k, l\ge -1}}(M_k+M_l'), \ N_n^3=\max_{\substack{k+l=n, \\k, l\ge -1}}(M_k+M_l^3), \ N_n=\max\{N_n', N_n^3\}. %
 \end{split}
 \]
  By  (\ref{eqW_u_1}) and (\ref{eqE_7}), $\dive u_k=0$ is equivalent to %
  \begin{equation}\label{eqW_u_2}
   \begin{split}
   & \partial_t a_{mk}^{\rho}+(k+2)a_{mk}^{\rho}+ima_{mk}^{\phi}-\partial_ta_{mk}^{3}-(k+1)a_{mk}^{3}=0, \quad |m|\le k+2. 
   \end{split}
\end{equation}

\begin{lem}\label{lemW_1}
   Let $n\ge -2$, and $(u_k, p_k)$ be functions satisfying \textbf{(P1)} 
   for all $-1\le k\le n+1$. Then there exist polynomials $B_{mn}^j(t)$, $j=\rho, \phi, 3$, and $D_{mn}(t)$, such that 
   \[
   \begin{split}
    &  W_n^j=\rho^{n+1}\sum_{|m|\le N_n'}B_{mn}^j(t)e^{im\phi}\ (j=\rho, \phi), \quad 
      W_n^3=\rho^{n}\sum_{|m|\le N_n^3}B_{mn}^{3}(t)e^{im\phi}, \\
    &  \dive W_n=\rho^n\sum_{|m|\le N_n}D_{mn}(t)e^{im\phi},
     \end{split}
   \]
   where 
   $N_n'\le n+4$, $N_n^3\le n+2$,  and $N_n\le n+4$.   Moreover, \\
   (i) $B_{(-m)n}^j=\overline{B_{mn}^j}$, $j=\rho, \phi, 3$, $D_{(-m)n}=\overline{D_{mn}}$, and $B_{(n+3)n}^{\rho}=B_{(n+3)n}^{\phi}=D_{(n+3)n}=0$.\\ %
   (ii) %
   If  $a_{(k+2)k}^{\rho}=0$ for all $-1\le k\le n+1$, then 
   $%
   B_{(n+4)n}^{\rho}=B_{(n+4)n}^{\phi}=B_{(n+2)n}^3=D_{(n+4)n}=0.
   $
   
   \noindent (iii) Let $d\ge 1$. Suppose $a_{mk}^j(t, \lambda)$ are polynomials in $t$ and parameters $\lambda\in\R^d$, satisfying $\deg_t a_{mk}^j\le d_k$ and $\deg_{\lambda} a_{mk}^j\le e_k$ for $j=\rho, \phi, 3$, $-1\le k\le n+1$, $|m|\le M_k$, then $B_{mn}^j$ and $D_{mn}$ are also polynomials in $(t, \lambda)$, and 
   \[%
     \deg_tB_{mn}^j, \ \deg_tD_{mn}\le \max_{\substack{k+l=n\\ k, l\ge -1}}(d_k+d_l), \quad \deg_{\lambda}B_{mn}^j, \deg_{\lambda}D_{mn}\le \max_{\substack{k+l=n\\ k, l\ge -1}}(e_k+e_l).
   \]
\end{lem}
\begin{proof}
  By computation, using (\ref{eqE_6}) and expressions of $u_k, u_l$ in (\ref{eqW_u_1}), we have  
  \[
    \begin{split}
   & W_n^{\rho} 
    = \rho^{n+1}\sum_{|m|\le N_n'} B_{mn}^{\rho}e^{im\phi},\quad  W_n^{\phi}  =
     \rho^{n+1}\sum_{|m|\le N_n'} B_{mn}^{\phi}e^{im\phi},\quad  W^3_n  = \rho^{n}\sum_{|m|\le N_n^3} B_{mn}^{3}e^{im\phi},
       \end{split}
  \]%
where
   \begin{equation}\label{eqW_1_1}
   \begin{split}
   &   B_{mn}^{\rho}=\sum_{\substack{k+l=n, \\ k, l\ge -1}}\sum_{\substack{m_1+m_2=m\\ |m_1|\le M_k, \\|m_2|\le M_l'}} 
     \left((a_{m_1k}^{\rho}-a_{m_1k}^3)(\partial_ta_{m_2 l}^{\rho}+(l+2)a_{m_2 l}^{\rho})
   -a_{m_1k}^{\rho}a_{m_2l}^{\rho}+a_{m_1k}^{\phi}(im_2a_{m_2l}^{\rho}-a_{m_2l}^{\phi})\right),\\
   & B_{mn}^{\phi}=\sum_{\substack{k+l=n, \\ k, l\ge -1}}\sum_{\substack{m_1+m_2=m\\ |m_1|\le M_k, |m_2|\le M_l'}} \left((a_{m_1k}^{\rho}-a_{m_1k}^3)(\partial_ta_{m_2 l}^{\phi}+(l+2)a_{m_2 l}^{\phi})+im_2a_{m_1k}^{\phi}a_{m_2l}^{\phi}\right),\\
   & B_{mn}^3=\sum_{\substack{k+l=n, \\ k, l\ge -1}}\sum_{\substack{m_1+m_2=m\\ |m_1|\le M_k, |m_2|\le M_l^3}}%
      \left((a_{m_1k}^{\rho}-a_{m_1k}^3)(\partial_ta_{m_2 l}^{3}+(l+1)a_{m_2 l}^{3})+a_{m_2l}^3(-a_{m_1k}^{\rho}+im_2a_{m_1k}^{\phi})\right)
   \end{split}
   \end{equation}
  (i) By (\ref{eq1_5}) and (\ref{eqW_m_1}), we have $N_n'\le n+4$, $N_n^3\le n+2$,  and $B_{(-m)n}^{j}=\overline{B_{mn}^{j}}$ for $j=\rho, \phi, 3$.

   For $m=n+3$ and $B^{\rho}_{mn}$ and $B^{\phi}_{mn}$  in (\ref{eqW_1_1}),  the only possible pairs are $(m_1, m_2)=(k+2, l+1)$ or $(k+1, l+2)$ for each $(k, l)$. By (\ref{eq1_5}) and (\ref{eqW_m_1}), %
   we have $a_{(k+1)k}^{j}=0$ for all $-1\le k\le n+1$, $j=\rho, \phi, 3$. So $B_{(n+3)n}^{j}=0$ for $j=\rho, \phi$.

\medskip

Since $W_n$ is $(-3)$-homogeneous, by  (\ref{eqE_0_1}), we have %
\[
  \begin{split}
     \dive W_n & =\frac{1}{\rho}\partial_{\rho}(\rho W_n^{\rho})+\frac{1}{\rho}\partial_{\phi}W^{\phi}_n-\frac{1}{\rho^2}\partial_{\rho}(\rho^3W^3_n) =\rho^n\sum_{|m|\le N_n}D_{mn}e^{im\phi}, 
  \end{split}
\]
where
\begin{equation}\label{eqW_3_D}
   D_{mn}=\partial_tB_{mn}^{\rho}+(n+2)B_{mn}^{\rho}+imB_{mn}^{\phi}-\partial_tB^3_{mn}-(n+3)B^3_{mn}. 
\end{equation}
Note $N_n=\max\{N_n', N_n^{3}\}\le n+4$. 
Since $B_{(-m)n}^{j}=\overline{B_{mn}^{j}}$ , %
 we also have $D_{(-m)n}=\overline{D_{mn}}$. Note $N_n^3\le n+2$ and thus $B_{(n+3)n}^3=0$.  Since $B_{(n+3)n}^{j}=0$, $j=\rho, \phi, 3$, we also have $D_{(n+3)n}=0$.  So (i) holds. %

\medskip

\noindent  (ii)  Assume  $a_{(k+2)k}^{\rho}=0$ for all $-1\le k\le n+1$. 
   Since $a_{(k+2)k}^3=0$ for all $k$,   (\ref{eqW_u_2}) implies that $a_{(k+2)k}^{\phi}=0$ for all $-1\le k\le n+1$. %
In (\ref{eqW_1_1}), if $m=n+4$ in the expressions of $B_{mn}^{\rho}$ and $B_{mn}^{\phi}$, we must have $m_1=k+2$ and $m_2=l+2$  for each $(k, l)$, and the above implies $B_{(n+4)n}^{\rho}=B_{(n+4)n}^{\phi}=0$. 
Similarly, in the expression of $B_{mn}^3$,  if $m=n+2$, then we must have $m_1=k+2$ and $m_2=l$ for each $(k, l)$, and the above implies $B_{(n+2)n}^{3}=0$. 
 By (\ref{eqW_3_D}), note $B_{(n+4)n}^3=0$,  
 we also have $D_{(n+4)n}=0$. %
 
 \medskip
 
 \noindent (iii) %
 follows from (\ref{eqW_1_1}) and (\ref{eqW_3_D}). 
\end{proof}

 \begin{lem}\label{lemA_p}
    Let $n\ge -1$, and  $(u_k, p_k)$ satisfy \textbf{\textup{(P1)}} for $-1\le k\le n+1$. For any $\gamma_{n+2}\in \C$,  there exist an integer $L_{n+2}^p$, satisfying $-1\le L_{n+2}^p\le \max\{M_n^p, N_n\}\le n+4$, and unique polynomials $\tilde{c}_{m(n+2)}(t)$, $|m|\le L_{n+2}^p$, such that $\tilde{c}_{m(n+2)}(0)=0$ for $|m|=n+2$, and %
   \be\label{eqA_p_0}
   q_{n+2}=\rho^{n+2}\sum_{|m|\le L_{n+2}^p}\tilde{c}_{m(n+2)}(t)e^{im\phi}+\rho^{n+2}(\gamma_{n+2}e^{i(n+2)\phi}+\bar{\gamma}_{n+2}e^{-i(n+2)\phi})
   \ee
    satisfies (\ref{eqA_I_1}). Moreover, %
      \begin{equation*}%
  \tilde{c}_{(-m)(n+2)}=\overline{\tilde{c}_{m(n+2)}}, \quad  \tilde{c}_{(n+3)(n+2)}=0. %
   \end{equation*}
 In particular,  if %
 $a_{(k+2)k}^{\rho}=0$ for all $-1\le k\le n+1$, then $\tilde{c}_{(n+4)(n+2)}=0$. %
   \end{lem}
    \begin{proof}
    Since $p_n$ is $(-2)$-homogeneous, by  (\ref{eqE_0_1}), (\ref{eqW_u_1}) and Lemma \ref{lemW_1}, we have %
\[
  \begin{split}
     f_n^p & =\partial_3^2p_n+\dive W_n=\frac{1}{\rho^2}\partial_{\rho}(\rho^2\partial_{\rho}(\rho^2 p_n))+\rho^n\sum_{|m|\le N_n}D_{mn}e^{im\phi}
      =\rho^n\sum_{|m|\le L_{n+2}^p} C_{mn}e^{im\phi},
  \end{split}
\]
for some integer $-1\le L_{n+2}^p\le \max\{M_n^p, N_n\}\le n+4$, 
where 
\begin{equation}\label{eqA_p_1}
   C_{mn}(t)=\partial_t^2c_{mn}+(2n+5)\partial_tc_{mn}+(n+2)(n+3)c_{mn}+D_{mn}, \quad m\in \Z. %
\end{equation}
By (\ref{eq1_5}) and Lemma \ref{lemW_1} (i), %
 $C_{(-m)n}=\overline{C_{mn}}$. 
 Since $c_{(n+3)n}=0$ by (\ref{eq1_2}) and $D_{(n+3)n}=0$ by Lemma \ref{lemW_1} (i), we also have $C_{(n+3)n}=0$. 

For $|m|\le L_{n+2}^p$, let $f_{mn}^p:=\rho^nC_{mn}(t)e^{im\phi}$.  If $|m|\ne n+2$, then by Lemma \ref{lemA_f_1} (i), %
 there exists a unique polynomial $\tilde{c}_{m(n+2)}(t)$, such that $q_{m(n+2)}:=\rho^{n+2}\tilde{c}_{m(n+2)}(t)e^{im\phi}$ satisfies
   \be\label{eqA_p_4}
     -\Delta' q_{m(n+2)}=f_{mn}^p. %
   \ee
    Moreover, since $C_{(n+3)n}=0$, Lemma \ref{lemA_f_1} (i) implies $\tilde{c}_{(n+3)(n+2)}=0$. 
Taking the complex conjugate of the above, since  $C_{(-m)n}=\overline{C_{mn}}$, we have 
 \be\label{eqA_p_5}
   -\Delta' \overline{q_{m(n+2)}}=\overline{f_{mn}^p}=f_{(-m)n}^p. %
 \ee
 By the uniqueness of the solution of (\ref{eqA_p_4}) with $m$ replaced by $-m$, we have $q_{(-m)(n+2)}=\overline{q_{m(n+2)}}$, and hence $\overline{\tilde{c}_{m(n+2)}}=\tilde{c}_{(-m)(n+2)}$. 
 
  If $|m|=n+2$, by Lemma \ref{lemA_f_1} (ii), there exists a unique polynomial $\tilde{c}_{m(n+2)}(t)$, such that $q_{m(n+2)}:=\rho^{n+2}\tilde{c}_{m(n+2)}e^{im\phi}$ satisfies (\ref{eqA_p_4}) and $\tilde{c}_{m(n+2)}(0)=0$.  Note we also have (\ref{eqA_p_5}) for $|m|=n+2$, and $\overline{\tilde{c}_{m(n+2)}(0)}=\tilde{c}_{(-m)(n+2)}(0)=0$, %
   the uniqueness of the solution in Lemma \ref{lemA_f_1} (ii) gives $\overline{q_{m(n+2)}}=q_{(-m)(n+2)}$ and  $\tilde{c}_{(-m)(n+2)}=\overline{\tilde{c}_{m(n+2)}}$. %

   Let $q_{n+2}$ be defined by (\ref{eqA_p_0}). 
   Then the above implies $q_{n+2}$ is the unique solution of (\ref{eqA_I_1}) in the desired form. %
    
   Finally,  assume $a_{(k+2)k}^{\rho}=0$ %
   for all $-1\le k\le n+1$. By Lemma \ref{lemW_1} and (\ref{eqA_p_1}), we have $C_{(n+4)n}=D_{(n+4)n}=0$. By Lemma \ref{lemA_f_1} (i), we have $\tilde{c}_{(n+4)(n+2)}=0$. 
   \end{proof}

\begin{lem}\label{lemA_u'}
Let $n\ge -1$, $(u_k, p_k)$ satisfy \textbf{(P1)} for $-1\le k\le n+1$. Let $p_{n+2}$ be of the form (\ref{eq1_2}) satisfying (\ref{eq1_5}), and $M_{n+2}^p\le n+4$ be the smallest  integer $M\ge -1$ such that $c_{m(n+2)}=0$ for all $|m|>M$. 
Let $\alpha_{n+2}^{1}, \alpha_{n+2}^{2}  \in \C$ and $v_{n+2}^j=\rho^{n+3}(\alpha_{n+2}^je^{i(n+3)\phi}+\overline{\alpha_{n+2}^j}e^{-i(n+3)\phi})$, $j=1, 2$. Let $v_{n+2}'=v_{n+2}^1e_1+v_{n+2}^2e_2$ and $v_{n+2}^{\rho}, v_{n+2}^{\phi}$ be the corresponding cylindrical components. 

There exist an integer $-1\le L_{n+2}'\le \max\{M_n', M_{n+2}^p, N_n'\}\le n+4$, and unique polynomials %
 $\tilde{a}_{m(n+2)}^{\rho}(t)$, $\tilde{a}_{m(n+2)}^{\phi}(t)$, $|m|\le L_{n+2}'$, such that %
$w'_{n+2}=w^{\rho}_{n+2}e_{\rho}+w^{\phi}_{n+2}e_{\phi}$, with%
\[%
w^{j}_{n+2}=\rho^{n+3}\sum_{|m|\le L_{n+2}'}\tilde{a}^{j}_{m(n+2)}(t)e^{im\phi}+v_{n+2}^j, \quad j=\rho, \phi,
\]
satisfies  (\ref{eqA_I_3}).
Moreover, %
for $j=\rho, \phi$, 
    \begin{equation}\label{eqA_u'_0}
    \begin{split}
 & \tilde{a}^j_{(-m)(n+2)}=\overline{\tilde{a}^j_{m(n+2)}},\ |m|\le L_{n+2}', \quad  \tilde{a}^j_{(n+3)(n+2)}=0.  %
  \end{split} 
   \end{equation}
    In particular, if $a_{(k+2)k}^{\rho}=0$ for all $-1\le k\le n+1$ and $c_{(n+4)(n+2)}=0$, then $\tilde{a}^{\rho}_{(n+4)(n+2)}=\tilde{a}^{\phi}_{(n+4)(n+2)}=0$. 
\end{lem}
\begin{proof}
   Note that $u_n$ is $(-1)$-homogeneous and $p_{n+2}$ is $(-2)$-homogeneous. By (\ref{eqE_0_1}), Lemma \ref{lemW_1} and the expressions of $u_n, p_{n+2}$ in (\ref{eq1_2}), we have %
\[
  \begin{split}
     & f_n^{\rho} =-\frac{1}{\rho}\partial_{\rho}(\rho^2\partial_{\rho}(\rho u_n^{\rho}))+W_n^{\rho}+\partial_{\rho}p_{n+2}
      =\rho^{n+1}\sum_{|m|\le L_{n+2}'} A_{mn}^{\rho}(t)e^{im\phi}, \\
      & f_n^{\phi}=-\partial_3^2u_n^{\phi}+ W_n^{\phi}+\frac{1}{\rho}\partial_{\phi}p_{n+2}=\rho^{n+1}\sum_{|m|\le L_{n+2}'} A_{mn}^{\phi}(t)e^{im\phi}, 
  \end{split}
\]
for some integer $-1\le L_{n+2}'\le \max\{M_n', M_{n+2}^p, N_n'\}\le n+4$, 
where, for $m\in\Z$, %
\begin{equation}\label{eqA_u'_1}
\begin{split}
   & A_{mn}^{\rho}=
     B_{mn}^{\rho}+\partial_tc_{m(n+2)}+(n+2)c_{m(n+2)}-\partial_t^2a_{mn}^{\rho}-(2n+5)\partial_ta_{mn}^{\rho}-(n+2)(n+3)a_{mn}^{\rho}, \\%
   &  A_{mn}^{\phi}=B_{mn}^{\phi}+imc_{m(n+2)}-\partial_t^2a_{mn}^{\phi}-(2n+5)\partial_ta_{mn}^{\phi}-(n+2)(n+3)a_{mn}^{\phi}. 
   \end{split}
\end{equation}
Using (\ref{eqL_3_12}), we write $f_n'=f_n^1e_1+f_n^2e_2$, where $f_n^j=\rho^{n+1}\sum_{|m|\le L_{n+2}'+1}A_{mn}^j(t)e^{im\phi}$, $j=1, 2$, and the polynomial coefficients satisfy %
\be\label{eqA_u'_C}
   \begin{split}
     & A_{mn}^{\rho}+iA_{mn}^{\phi}=A_{(m+1)n}^{1}+iA_{(m+1)n}^{2}, \quad A_{mn}^{\rho}-iA_{mn}^{\phi}=A_{(m-1)n}^{1}-iA_{(m-1)n}^{2}. %
   \end{split}
\ee
For $m\in\Z$ and $j=1, 2$, set $f_{mn}^j=\rho^{n+1}A_{mn}^j(t)e^{im\phi}$. With $n$ replaced by $n+1$,  apply Lemma \ref{lemA_f_1}  (i) for $|m|\ne n+3$ and (ii) for $|m|=n+3$,  there exist  unique polynomials $\tilde{a}_{m(n+2)}^j(t)$, such that 
 $w^j_{m(n+2)}=\rho^{n+3}\tilde{a}_{m(n+2)}^j(t)e^{im\phi}$ satisfies 
 \[%
    \Delta' w_{m(n+2)}^j=f_{mn}^j, %
\]
and $\tilde{a}_{m(n+2)}^j(0)=0$ if $|m|=n+3$. For $|m|> L_{n+2}'+1$, we have $f_{mn}^j=0$ and $\tilde{a}_{m(n+2)}^j=0$, $j=1, 2$. Define 
\[
   w_{n+2}'=w_{n+2}^1e_1+w_{n+2}^2e_2, \quad \textrm{ where }w^{j}_{n+2}=\sum_{|m|\le L_{n+2}'+1}w^j_{m(n+2)}+v_{n+2}^j,\quad j=1, 2.%
\]
Then $w_{n+2}'$ satisfies (\ref{eqA_I_3}).
By (\ref{eqL_3_12}), the cylindrical components of $w_{n+2}'$ are %
\[
  w^{j}_{n+2}=\rho^{n+3}\sum_{|m|\le L_{n+2}'+2}\tilde{a}^{j}_{m(n+2)}(t)e^{im\phi}+v_{n+2}^j, \quad j=\rho, \phi,
\]
for some polynomials $\tilde{a}^{j}_{m(n+2)}(t)$ uniquely determined by $\tilde{a}_{m(n+2)}^{1}, \tilde{a}_{m(n+2)}^2$.
By (\ref{eq1_2})-(\ref{eq1_5}), $a_{(-m)n}^{j}=\overline{a_{mn}^{j}}$ and  $a_{mn}^j=0$ when $|m|\in\{n+3, n+4\}$ for $j=\rho, \phi$. By assumption, $p_{n+2}$ satisfies (\ref{eq1_5}), so $c_{(-m)(n+2)}=\overline{c_{m(n+2)}}$, and $c_{(n+3)(n+2)}=0$. By this, (\ref{eqA_u'_1}), (\ref{eqA_u'_C}) and Lemma \ref{lemW_1} (i), we have $A^{j}_{(-m)n}=\overline{A^{j}_{mn}}$ for $j=1, 2$, and $A_{(n+3)n}^{\rho}=A_{(n+3)n}^{\phi}=0$.

Note $\tilde{a}_{m(n+2)}^1(0)=\tilde{a}_{m(n+2)}^2(0)=0$ for $|m|=n+3$. By similar arguments as that in Lemma \ref{lemA_p},  we have $\tilde{a}^j_{(-m)(n+2)}=\overline{\tilde{a}^j_{m(n+2)}}$, for all $|m|\le L_{n+2}'+1$  and $j=1, 2$. This implies $\tilde{a}^j_{(-m)(n+2)}=\overline{\tilde{a}^j_{m(n+2)}}$, for all $|m|\le L_{n+2}'+2$  and $j=\rho, \phi$. 

Now we show that $\tilde{a}^{\rho}_{m(n+2)}=\tilde{a}^{\phi}_{m(n+2)}=0$ for $|m|\in \{L_{n+2}'+1, L_{n+2}'+2, n+3\}$. To see this, note we have $A_{mn}^{\rho}=A_{mn}^{\phi}=0$ for such $m$.  %
 Then by (\ref{eqA_u'_C}), 
\[%
   A_{(m+1)n}^{1}+iA_{(m+1)n}^{2}=A_{(m-1)n}^{1}-iA_{(m-1)n}^{2}=0.
\]
By Lemma \ref{lemA_f_1}, the solutions $\tilde{a}_{m(n+2)}^1, \tilde{a}_{m(n+2)}^2$   are unique. Thus the above implies
\[%
   \tilde{a}_{(m+1)(n+2)}^{1}+i\tilde{a}_{(m+1)(n+2)}^{2}=\tilde{a}_{(m-1)(n+2)}^{1}-i\tilde{a}_{(m-1)(n+2)}^{2}=0
\]
By (\ref{eqL_3_12}), we then have $\tilde{a}^{\rho}_{m(n+2)}=\tilde{a}^{\phi}_{m(n+2)}=0$. So $w^{\rho}_{n+2}, w^{\phi}_{n+2}$ satisfy (\ref{eqA_u'_0}).

Finally, assume $a_{(k+2)k}^{\rho}=0$ for all $-1\le k\le n+1$ and $c_{(n+4)(n+2)}=0$. By Lemma \ref{lemW_1} (ii),   $B_{mn}^{\rho}=B_{mn}^{\phi}=0$ for $|m|=n+4$. By (\ref{eqA_u'_1}), we have $A_{mn}^{\rho}=A_{mn}^{\phi}=0$  for $|m|=n+4$.  By similar arguments as above, using (\ref{eqA_u'_C}), we have %
$\tilde{a}_{m(n+2)}^{\rho}=\tilde{a}_{m(n+2)}^{\phi}=0$  for $|m|=n+4$. The proof is finished.  

\end{proof}

 \begin{lem}\label{lemA_u3}
   Let $n\ge -1$, $(u_k, p_k)$ be functions satisfying \textbf{\textup{(P1)}} for $-1\le k\le n+1$. Then
   for any $\alpha^3_{n+2}\in \C$,  there exist an integer $-1\le L_{n+2}^3\le \max\{M_n^3, M_n^p, N_n^3\}\le n+2$, and unique polynomials $\tilde{a}_{m(n+2)}^3(t)$, $|m|\le L_{n+2}^3$, such that $\tilde{a}_{m(n+2)}^3(0)=0$ for $|m|=n+2$, and 
   \be\label{eqA_u3_3}
   w^3_{n+2}=\rho^{n+2}\sum_{|m|\le L_{n+2}^3}\tilde{a}^3_{m(n+2)}(t)e^{im\phi}+\rho^{n+2}(\alpha_{n+2}^3e^{i(n+2)\phi}+\overline{\alpha_{n+2}^3}e^{-i(n+2)\phi})
   \ee
    satisfies (\ref{eqA_I_2}). Moreover,  $\tilde{a}^3_{(-m)(n+2)}=\overline{\tilde{a}^3_{m(n+2)}}$ for all $|m|\le L_{n+2}^3$. 
   \end{lem}
   \begin{proof}
   Note that $u_n$ is $(-1)$-homogeneous and $p_n$ is $(-2)$-homogeneous. By (\ref{eqE_0_1}), (\ref{eqW_u_1}), and Lemma \ref{lemW_1}, %
\[
  \begin{split}
     f_n^3 =-\frac{1}{\rho}\partial_{\rho}(\rho^2\partial_{\rho}(\rho u_n^3))+W_n^3-\frac{1}{\rho}\partial_{\rho}(\rho^2 p_n) 
     =\rho^n\sum_{|m|\le L_{n+2}^3} A_{mn}^3(t)e^{im\phi},%
  \end{split}
\]
for some integer $-1\le L_{n+2}^3\le \max\{M_n^3, M_n^p, N_n^3\}\le n+2$, 
where for $m\in\Z$, %
\begin{equation}\label{eqA_u3_1}
A_{mn}^3=B_{mn}^3-\partial_tc_{mn}-(n+2)c_{mn}-\partial_t^2a_{mn}^3-(2n+3)\partial_ta_{mn}^3-(n+2)(n+1)a_{mn}^3. 
\end{equation}
 By (\ref{eq1_5}) and Lemma \ref{lemW_1} (i), we have $A_{(-m)n}^3=\overline{A_{mn}^3}$. 
For  each $|m|\le L_{n+2}^3$, let $f_{mn}^3:=\rho^nA^3_{mn}e^{im\phi}$. If  $|m|\ne n+2$, by Lemma \ref{lemA_f_1} (i), there exists a unique polynomial $\tilde{a}^3_{m(n+2)}(t)$, such that $w_{m(n+2)}^3:=\rho^{n+2}\tilde{a}^3_{m(n+2)}(t)e^{im\phi}$ satisfies 
   \[
     \Delta' w_{m(n+2)}^3=f_{mn}^3. %
   \] 
   If $|m|=n+2$, by Lemma \ref{lemA_f_1} (ii), there exists a unique polynomial $\tilde{a}^3_{m(n+2)}(t)$, such that the above holds and $\tilde{a}^3_{m(n+2)}(0)=0$. 
   
   Since $A_{(-m)n}^3=\overline{A_{mn}^3}$ for all $|m|\le L_{n+2}^3$ and $\overline{\tilde{a}^3_{m(n+2)}(0)}=\tilde{a}^3_{(-m)(n+2)}(0)=0$ for $|m|=n+2$, by similar argument as that in Lemma \ref{lemA_p}, we have $\tilde{a}^3_{(-m)(n+2)}=\overline{\tilde{a}^3_{m(n+2)}}$ for all $|m|\le L_{n+2}^3$.
   The function $w_{n+2}^3$ defined by (\ref{eqA_u3_3}) satisfies (\ref{eqA_I_2}). The lemma is proved. 
\end{proof}

\begin{lem}\label{lemA_D}
Let $n\ge -1$, and $(u_k, p_k)$  satisfy \textbf{\textup{(P1)}} for $-1\le k\le n+1$. Let $\gamma_{n+2}$, $\alpha^1_{n+2}, \alpha^2_{n+2}, \alpha_{n+2}^3\in \C$, and let $q_{n+2}, w_{n+2}', w_{n+2}^3$ be the solutions of (\ref{eqA_I_1}), (\ref{eqA_I_3}) and (\ref{eqA_I_2}) respectively, where $p_{n+2}=q_{n+2}$ in (\ref{eqA_I_3}). Then there exists $\beta_{n+2}\in \C$, such that $w_{n+2}:=w_{n+2}'+w_{n+2}^3e_3$ satisfies 
   \begin{equation}\label{eqA_D_3}
     \dive w_{n+2}=\rho^{n+2}(\beta_{n+2}e^{i(n+2)\phi}+\bar{\beta}_{n+2}e^{-i(n+2)\phi}).
   \end{equation}
\end{lem}
\begin{proof}
Take $\dive _{x'}$ of the equation in (\ref{eqA_I_3}) and $\partial_3$ of the equation in (\ref{eqA_I_2}), and add them together. By (\ref{eqA_I_1}) and 
       $\dive u_n=0$, we have, %
   \[
   \begin{split}
      \Delta' \dive w_{n+2} & %
      =-\partial_3^2\dive u_n+\dive W_n +\partial^2_3p_n+\Delta'p_{n+2}
      =0, \quad x\in\Gamma_R. %
     \end{split}
   \]
   Thus $\dive w_{n+2}(x', 1)$ is harmonic in $D_R\setminus\{0\}\subset\R^2$. %
    By (\ref{eqE_7}) and the form of $w_{n+2}$, %
   \[%
   \begin{split}
   \dive w_{n+2} =\rho^{n+2}\sum_{|m|\le n+4} d_{m(n+2)}(t)e^{im\phi}, %
   \end{split}
  \]
  where 
  \[
  d_{m(n+2)}=(\partial_ta_{m(n+2)}^{\rho}+(n+4)a_{m(n+2)}^{\rho}+im a_{m(n+2)}^{\phi}-\partial_ta_{m(n+2)}^{3}-(n+3)a_{m(n+2)}^{3}). 
  \]
   Since $d_{m(n+2)}(t)$ are polynomials in $t=\ln\rho$, by Lemma \ref{lemA_f_1} with $f=0$, we have $d_{m(n+2)}=0$ if $|m|\ne n+2$ and $d_{m(n+2)}$ is a constant if $|m|=n+2$. 
   Since $\dive w_{n+2}$ is real-valued, we have $d_{(-n-2)(n+2)}=\overline{d_{(n+2)(n+2)}}$. Thus (\ref{eqA_D_3}) holds with $\beta_{n+2}=d_{(n+2)(n+2)}$. 
\end{proof}

\begin{lem}\label{lemC_degree}
Let $J\geq 1$ and let $\{(u_n,p_n)\}_{n=-1}^\infty$ be the sequence
constructed in Proposition~\ref{prop_C}, with
$
\lambda=(c_0,d_0,b_{00}^{\rho},b_{00}^{\phi},\alpha,\gamma)
\in\mathbb R^4\times\mathbb C^{2J}.
$ 
Then $a^j_{mn}$, $j=\rho,\phi,3$, and $c_{mn}$ are polynomials in $t$
and the real coordinates of $\lambda$. For every $n\geq0$ and $m\in\mathbb Z$,
\begin{equation}\label{eqC_d}
\begin{aligned}
\deg_t a^j_{mn},\ \deg_t c_{mn}&\leq 2(n+1),\\
\deg_\lambda a^j_{mn},\ \deg_\lambda c_{mn}&\leq n+1,
\qquad j=\rho,\phi,3.
\end{aligned}
\end{equation}
The same estimates hold for the Cartesian coefficients $a^1_{mn}$ and
$a^2_{mn}$. 
\end{lem}

\begin{proof}
By \eqref{eqC_0_3}, (\ref{eqC_d}) holds for $n=0$. %
For $n=1$, since $(u_{-1},p_{-1})=0$, by the construction in Lemma \ref{lemC_0}, $(u_1, p_1)$ is in the form (\ref{eq1_2}) satisfying  %
\[
\left\{
\begin{split}
 &  \Delta' p_1=0, \quad \Delta' u_1^3=0, \quad \Delta'u_1'=\nabla_{x'}p_1, \quad \dive u_1=0,\\
 & c_{11}(0)=\gamma_1, \quad a_{11}^{\rho}(0)=\alpha_{11}^{\rho}:=\frac{\alpha_1^1+i\alpha_1^2}{2}+\frac{\gamma_1}{4}, \quad a_{31}^{\rho}(0)=\frac{\alpha_1^1-i\alpha_1^2}{2}=0.
  \end{split}
  \right.
\]
By computation, for  $x\in\Gamma$, we have
\[
\begin{split}
   & p_{1}=\rho (\gamma_1e^{i\phi}+\bar{\gamma}_1e^{-i\phi}), \quad u_1^3=\rho(\alpha_1^3e^{i\phi}+\overline{\alpha_1^3}e^{-i\phi}), \\ %
   &  u_1^{\rho}=\rho^2 (\alpha_{11}^{\rho}e^{i\phi}+\overline{\alpha_{11}^{\rho}}e^{-i\phi}), \quad u_1^{\phi}=\rho^2 (\alpha_{11}^{\phi}e^{i\phi}+\overline{\alpha_{11}^{\phi}}e^{-i\phi})
  \end{split}
\]
where $\alpha_{11}^{\phi}=\frac{i}{2}\gamma_1-i\alpha_{11}^{\rho}$ and $\alpha_1^3=\frac{3\alpha_{11}^{\rho}+i\alpha_{11}^{\phi}}{2}$.
So  \eqref{eqC_d} holds for $n=0,1$.

Let $n\geq 0$. Suppose that \eqref{eqC_d} holds for 
$0,\ldots,n+1$. Since $u_{-1}=0$, only $k,l\geq0$ with $k+l=n$
contribute to $W_n$. By Lemma~\ref{lemW_1}(iii) 
we have
\begin{equation}\label{eqC_degree_W}
\deg_t B^j_{mn},\ \deg_t D_{mn}\leq 2(n+2),\qquad
\deg_\lambda B^j_{mn},\ \deg_\lambda D_{mn}\leq n+2,
\qquad j=\rho,\phi,3.
\end{equation}
By \eqref{eqA_p_1}, \eqref{eqC_degree_W}, and the induction hypothesis,
\[
\deg_t C_{mn}\leq 2(n+2),\qquad
\deg_\lambda C_{mn}\leq n+2.
\]
Applying Lemma~\ref{lemA_f_1} with the data $\gamma_{n+2}$ in
\eqref{eqC_0_1}, we obtain
\begin{equation}\label{eqC_degree_p}
\deg_t c_{m(n+2)}\leq 2(n+2)+1,\qquad
\deg_\lambda c_{m(n+2)}\leq n+2.
\end{equation}
Similarly, by (\ref{eqA_u'_1}), (\ref{eqA_u'_C}),\eqref{eqA_u3_1}, \eqref{eqC_degree_W}, and \eqref{eqC_degree_p}
we have %
\[
\deg_t A^1_{mn}, \deg_t A^2_{mn}\leq 2(n+2)+1,\  \deg_t A^3_{mn}\leq 2(n+2),
\ \deg_\lambda A^j_{mn}\leq n+2, \ j=1,2,3. 
\]
Let $a^{w,3}_{m(n+2)}$ be the coefficients of $w^3_{n+2}$ in the proof of Lemma~\ref{lemC_0}. By Lemma \ref{lemA_f_1}, we have
\[
\begin{split}
& \deg_t a^j_{m(n+2)}\leq 2(n+3),\
\deg_\lambda a^j_{m(n+2)}\leq n+2,\quad j=1,2,\\
&  \deg_t a^{w,3}_{m(n+2)}\leq 2(n+2)+1,\
\deg_\lambda a^{w,3}_{m(n+2)}\leq n+2.
\end{split}
\]
In \eqref{eqA_D_3}, $\beta_{n+2}$ is the coefficient of
$\rho^{n+2}e^{i(n+2)\phi}$ in $\operatorname{div}w_{n+2}$ on $\Gamma$.
By the formula for $d_{m(n+2)}$ in the proof of Lemma~\ref{lemA_D},
$\beta_{n+2}=d_{(n+2)(n+2)}(0)$ is linear in the coefficients of
$u'_{n+2}$ and $w^3_{n+2}$ and their first $t$-derivatives evaluated
at $t=0$. Hence $\deg_\lambda\beta_{n+2}\leq n+2$.
By the proof of Lemma \ref{lemC_0}, we have
$
\alpha^3_{n+2}=\frac{\beta_{n+2}}{n+3}. %
$ 
As $a_{m(n+2)}^3=a^{w,3}_{m(n+2)}$ for $|m|\ne n+2$, $a_{(n+2)(n+2)}^3=a^{w,3}_{(n+2)(n+2)}+\alpha^3_{n+2}$, we have 
\[
\deg_t a^3_{m(n+2)}\leq 2(n+2)+1,\qquad
\deg_\lambda a^3_{m(n+2)}\leq n+2.
\]
So \eqref{eqC_d} holds for $n+2$. The proof is finished.
\end{proof}

\subsection{Singular force of local Type II $(-1)$-homogeneous solutions of (\ref{NS})}\label{secA_2}%

In this section, we present the computation of the force for an arbitrary local Type II $(-1)$-homogeneous solution of (\ref{NS}) in $\Omega_R\setminus\{x'=0\}$ along $x_3$-axis. In \cite{Yan2026}, we computed the force for such solutions that are axisymmetric. Here we use the same framework and include details needed to treat the nonaxisymmetric solutions. 

\medskip

\noindent\emph{Proof of Proposition \ref{propF}}:

\noindent 1. %
Let $(u, p)$ be a $(-1)$-homogeneous solution of (\ref{NS}) in $\Omega_R\setminus\{x'=0\}$ satisfying $u=O(|x'|^{-\mu})$ for some $0<\mu<1$ as $x'\to 0$ for each fixed $x_3>0$. 
  For $1\le i, j\le 3$, let 
\[
   T_{ij}:=p\delta_{ij}+u_iu_j-\partial_ju_i-\partial_iu_j, %
   \]
   be the stress tensor. For $\varphi\in C_c^{\infty}(\Omega_R)$, set 
   \[
     F_j[\varphi]:=\int_{\Omega_R}T_{ij}\partial_i\varphi dx, \quad 1\le j\le 3
   \]
   with summation over $i$. 
Let $r=|x'|$, $\rho=r/x_3$. Choose $0<h_1<h_2$ and $\delta>0$, such that $\supp \varphi\subset \{|x'|<\delta, h_1<x_3<h_2\}$. For any $s>0$, set
\[
 V_{s}:=\{x\in \Omega_R\mid |x'|<s, h_1<x_3<h_2\}. %
\]
 By Proposition \ref{prop3_L} and homogeneity of $u$, 
 for $0<s<Rh_1/2$ and $x\in V_{s}\setminus\{x'=0\}$, %
        \be\label{eqF_1_1}
            |u|\le \frac{C_0(|\ln \rho|+1)}{x_3}, \quad |p|+ |\nabla u|+|T_{ij}|\le\frac{C_0}{x_3^2\rho}, %
            \ee
            for some constant $C_0>0$ depending only on $(u, p)$ and $R$. %
            Since $x_3\rho=r$ and $r^{-1}\in L_{loc}^{q}(\R^2)$ for $1\le q<2$, the above implies $u\in W^{1, q}_{loc}(\Omega_R)$, and $p, T_{ij}\in L^q_{loc}(\Omega_R)$ for any $1\le q<2$. %

  Let $C>0$ denote a constant depending on $(u, p)$, $\varphi$ and $R$, which may vary from line to line, and $O(1)$ be a quantity bounded by such a constant.
By the same arguments as \cite{Yan2026}, we have 
\be\label{eqF_2_0}
  \int_{\Omega_R}u  \cdot\nabla \varphi dx=0. 
\ee

\medskip

\noindent 2. Next, we study the first equation in (\ref{NS}) across $\{x'=0, x_3>0\}$.
 By (\ref{NS}), we have $\partial_iT_{ij}=0$ in $\Omega_R\setminus\{x'=0\}$, $1\le j\le 3$. Let $\nu$ denote the outward unit normal to $V_\epsilon$. 
 Using the fact that  $\varphi=0$ on $\partial V_{\delta}$, for $0<\epsilon<\delta$, %
  integration by parts gives
\begin{equation*}%
\begin{split}
F_j[\varphi] & %
 =\int_{V_{\delta}\setminus V_{\epsilon}}T_{ij}\partial_i\varphi dx+\int_{V_\epsilon}T_{ij}\partial_i\varphi dx=-L_j+\int_{V_\epsilon}T_{ij}\partial_i\varphi dx, %
          \end{split}
\end{equation*}
where
$
   L_j :=\int_{\partial V_{\epsilon}\cap\{|x'|=\epsilon\}}T_{ij}\nu_i \varphi d\sigma.
$
Since  $T_{ij}\in L^1_{loc}(\Omega_R)$, we have $\int_{V_\epsilon}T_{ij}\partial_i\varphi dx=o_{\epsilon}(1)$, and
\begin{equation}\label{eqF_4}
   -F_j[\varphi] %
    =L_j+o_{\epsilon}(1), \quad j=1, 2, 3,
\end{equation}
where $o_{\epsilon}(1)\to 0$ as $\epsilon\to 0$.
Write
$
  L_j=L_j^{(1)}+L_j^{(2)}$, 
where
\[
  L_j^{(1)}=\int_{\partial V_{\epsilon}\cap\{|x'|=\epsilon\}}T_{ij} \nu_i \varphi(0,0,x_3)d\sigma, \quad L_j^{(2)}=\int_{\partial V_{\epsilon}\cap\{|x'|=\epsilon\}}T_{ij} \nu_i (\varphi-\varphi(0,0,x_3))d\sigma.
\]
By the smoothness of $\varphi$, we have $\varphi(x)=\varphi(0, 0, x_3)+O(|x'|)$ on $\{|x'|=\epsilon\}$. By this, (\ref{eqF_1_1}), the fact that  $\rho=\epsilon/x_3$ on $\partial V_{\epsilon}\cap\{|x'|=\epsilon\}$, we have, for $j=1,2,3$, that
\begin{equation}\label{eqF_5}
    |L_j^{(2)}|\le C\epsilon \sum_{i=1}^{3}\int_{\partial V_{\epsilon}\cap\{|x'|=\epsilon\}}|T_{ij}|d\sigma\le C\epsilon\int_{h_1}^{h_2}\frac{1}{x_3}dx_3\le C\epsilon\to 0, %
    \textrm{ as } \epsilon\to 0. %
\end{equation}

\noindent Step 2-1. 
We show
\be\label{eqF_3_1}
\begin{split}
& \lim_{\epsilon\to0}L_1^{(1)}=-4\pi\operatorname{Re}c_{-1}\int_0^{h_2}\ln|x_3|\partial_3\varphi(0,0,x_3)\,dx_3, \\
& \lim_{\epsilon\to0}L_2^{(1)}=4\pi\operatorname{Im}c_{-1}\int_0^{h_2}\ln|x_3|\partial_3\varphi(0,0,x_3)\,dx_3.
\end{split}
\ee
  We only prove (\ref{eqF_3_1}) for $L_1^{(1)}$. The proof for $L_2^{(1)}$ is similar.

   In cylindrical coordinates $(r, \phi, x_3)$, the associated orthonormal basis vectors are
$e_r=e_{\rho}=(\cos\phi,\sin\phi,0)$, $e_{\phi}=(-\sin\phi, \cos\phi, 0)$,   $e_{3}=(0,0,1)$.
We write
  $x=r e_r+x_3e_3$, $x'=r e_r$, $u=u^re_r+u^{\phi}e_{\phi}+u^3e_3$, and $u'=u^re_r+u^{\phi}e_{\phi}$. By computation,
 \be\label{eqF_3_2}
\begin{split}
    & x'\cdot u'=r u^r,\quad
    \nabla (x'\cdot u')=%
    \partial_r (r u^r)e_r+\frac{1}{r}\partial_{\phi}(ru^r)e_{\phi}+\partial_3 (r u^r)e_3, \quad x'\cdot\nabla' u_i=r\partial_ru_i,
   \end{split}
\ee
where $i=1, 2, 3$.
On $\partial V_{\epsilon}\cap \{|x'|=\epsilon\}$, the outward unit normal to $V_{\epsilon}$ is $\nu=\frac{1}{r}(x_1,x_2, 0)$. Note
$u_1=u^r\cos\phi-u^{\phi}\sin\phi$. Using the above, we have
\be\label{eqF_u_2}
  \begin{split}
    T_{i1} \nu_i & =\frac{1}{r}\left(px_1+(x'\cdot u')u^1-x'\cdot\nabla' u^1-\partial_1(x'\cdot u')+u^1\right)\\
                    & =\bigl(p+(u^r)^2-2\partial_ru^r\bigr)\cos\phi
+\left(
\partial_ru^\phi
+\frac{\partial_\phi u^r-u^\phi}{r}
-u^ru^\phi
\right)\sin\phi.
  \end{split}
\ee
By Proposition \ref{prop3_L}, (\ref{eqpropL_0_2})-(\ref{eqpropL_3}), and homogeneity, recall $\rho=r/x_3$, we have%
\be\label{eqF_u_1}
\begin{split}
  & p=\frac{1}{x_3r}(c_{-1}e^{i\phi}+\bar{c}_{-1}e^{-i\phi})+\frac{O(1)}{x_3^2}(1+|\ln \rho|), \ 
    |u^r|+|u^{\phi}|=\frac{1}{x_3}O(1+|\ln \rho|), \\
  &  \partial_ru^r%
  =-\frac{1}{2x_3r}(c_{-1}e^{i\phi}+\bar{c}_{-1}e^{-i\phi})+\frac{O(1)}{x_3^2}(1+|\ln \rho|)^2, \\ 
    & \partial_ru^{\phi}%
  =-\frac{i}{2x_3r}(c_{-1}e^{i\phi}-\bar{c}_{-1}e^{-i\phi})+\frac{O(1)}{x_3^2}(1+|\ln \rho|)^2\\
  & \frac{\partial_\phi u^r-u^\phi}{r}=\frac{i}{2x_3r}
\left(c_{-1}e^{i\phi}-\overline{c_{-1}}e^{-i\phi}\right)+\frac{O(1)}{x_3^2}(1+|\ln \rho|)^2.
  \end{split}
\ee
By (\ref{eqF_u_2}) and (\ref{eqF_u_1}), we have  
\[%
  T_{i1} \nu_i %
  =\frac{2}{x_3r}(c_{-1}e^{i\phi}+\bar{c}_{-1}e^{-i\phi})\cos\phi+G_1(x), \quad \textrm{ where }G_1=\frac{O(1)}{x_3^2}(1+|\ln \rho|)^2. 
\]
So 
\[
\begin{split}
  L_1^{(1)} %
  & =\int_{h_1}^{h_2}\int_0^{2\pi}\frac{2}{x_3}(c_{-1}e^{i\phi}+\bar{c}_{-1}e^{-i\phi})\cos\phi\varphi(0,0,x_3)d\phi dx_3+\int_{\partial V_{\epsilon}\cap\{|x'|=\epsilon\}}G_1(x)\varphi(0, 0, x_3)d\sigma\\
  & =:A_1+B_1. %
  \end{split}
\]
Using the fact that $\varphi(0, 0, h_2)=\varphi(0, 0, h_1)=0$ and $\varphi(0, 0, x_3)=O(x_3)$, we have
\[
   \begin{split}
     A_1 & =4\pi\operatorname{Re}c_{-1}\int_{h_1}^{h_2}\frac{\varphi(0,0,x_3)}{x_3}dx_3
      =-4\pi\operatorname{Re}c_{-1}\int_{h_1}^{h_2}\ln |x_3| \partial_3\varphi(0, 0, x_3)dx_3.
   \end{split}
\]
Since $0<h_1\le x_3\le h_2$,  by the facts that $G_1=\frac{O(1)}{x_3^2}(1+|\ln \rho|)^2$ and $\varphi(0,0,x_3)=O(x_3)$, we have
\[
  |B_1|\le C\epsilon\int_{h_1}^{h_2}\frac{1}{x_3^2}(|\ln \frac{\epsilon}{x_3}|+1)^2\cdot x_3dx_3\le C\epsilon (|\ln\epsilon|+1)^2.
\]
 So (\ref{eqF_3_1}) holds for $L_1^{(1)}$. %
 For $L_2^{(1)}$, by the same computation as above, with $u^2=u^r\sin\phi+u^{\phi}\cos\phi$, we obtain 
 \[
   T_{i2} \nu_i
  =\frac{2}{x_3r}(c_{-1}e^{i\phi}+\bar{c}_{-1}e^{-i\phi})\sin\phi+G_2(x), \quad \textrm{ where }G_2=\frac{O(1)}{x_3^2}(1+|\ln \rho|)^2. 
 \]
Then the same computation gives the second line in (\ref{eqF_3_1}). 

\medskip

\noindent Step 2-2. We show
\be\label{eqF_4_1}
  \lim_{\epsilon \to 0}L^{(1)}_3=2\pi \alpha^3_0\int_{0}^{h_2}\ln |x_3|\partial_3\varphi(0,0,x_3)dx_3.
\ee
 Recall $T_{i3}=u^iu^3-\partial_3u^i-\partial_iu^3$, $i=1, 2$. Using (\ref{eqF_3_2}), we obtain
 \be\label{eqF_4_2}
   \begin{split}
   & T_{i3} \nu_i =\frac{1}{r}(x'\cdot u'u^3-x'\cdot\nabla' u^3-\partial_3(x'\cdot u'))
    =u^ru^3-\partial_r u^3-\partial_3u^r.
   \end{split}
 \ee
 By Proposition \ref{prop3_L}, (\ref{eqpropL_0_2}) with $\epsilon=1/2$, (\ref{eqpropL_2})-(\ref{eqpropL_3}), and (\ref{eqE_0_1}),  we have
   \[
  u^3=\frac{O(1)}{x_3}(|\ln \rho |+1),\quad  
  \partial_r u^3=\frac{\alpha^3_0}{x_3r}+\frac{O(1)}{x_3^2}\rho^{-1/2},
  \quad 
   \partial_3u^r
    =\frac{O(1)}{x_3^2}(|\ln\rho|+1)^2.
 \]
By (\ref{eqF_u_1}), (\ref{eqF_4_2}) and the above, we have
  \[%
   T_{i3} \nu_i=-\frac{\alpha^3_0}{x_3r}+G_3(x), \quad \textrm{ where }G_3=\frac{O(1)}{x_3^2}\rho^{-1/2}. %
 \]
  Then
 \[
 \begin{split}
   L_3^{(1)} %
   & =-\alpha^3_0\int_{\partial V_{\epsilon}\cap\{|x'|=\epsilon\}}\frac{\varphi(0,0,x_3)}{x_3r}d\sigma+\int_{\partial V_{\epsilon}\cap\{|x'|=\epsilon\}}G_3(x)\varphi(0,0,x_3)d\sigma
    =:A_3+B_3.
   \end{split}
 \]
By similar computation as in Step 2-1, we have
\[
   \begin{split}
     A_3 &
     =-2\pi \alpha_0^3\int_{h_1}^{h_2}\frac{\varphi(0, 0, x_3)}{x_3}dx_3
      =
     2\pi \alpha_0^3\int_{h_1}^{h_2}\ln |x_3| \partial_3\varphi(0, 0, x_3)dx_3, 
   \end{split}
\]
and %
\[
|B_3|\le \int_{\partial V_{\epsilon}\cap\{|x'|=\epsilon\}}|G_3(x)\varphi(0,0,x_3)|d\sigma
\le C\epsilon\int_{h_1}^{h_2}\frac{1}{x_3^2}\left(\frac{\epsilon}{x_3}\right)^{-1/2}dx_3\le C\sqrt{\epsilon}\to 0,
\]
as $\epsilon\to 0$. 
Note %
 $\varphi(0, 0, x_3)=0$ for $0<x_3\le h_1$,  we have  (\ref{eqF_4_1}).

By (\ref{eqF_2_0}), we have $\dive u=0$ in the sense of distributions. Moreover, applying (\ref{eqF_2_0}) with $\partial_j\varphi$ in place of $\varphi$, we obtain
\[
   \int_{\Omega_R}\partial_ju^i\partial_i\varphi dx=-\int_{\Omega_R} u^i\partial_i\partial_j\varphi dx=0.
\]
It follows from the definition of $T_{ij}$ that
\[
   -F_j[\varphi]=\int_{\Omega_R}(\nabla u^j\cdot \nabla \varphi-u^iu^j\partial_i\varphi-p\partial_j\varphi) dx.
\]
Combining this with %
 (\ref{eqF_4}), (\ref{eqF_5}), (\ref{eqF_3_1}) and (\ref{eqF_4_1}), we have (\ref{eqF_1}). 
 For the solutions in Theorem \ref{thm1_S}, we have $c_{-1}=0$ and $\alpha_0^3=c_0$ by (\ref{eqpropL_4}). By this and (\ref{eqF_1}), we have (\ref{eqF_3}). 
 Proposition \ref{propF} is proved.
\qed

 \FloatBarrier

\bibliographystyle{plain}
\bibliography{refs.bib}

\end{document}